\documentclass[a4paper]{amsart}
\usepackage{a4}
\usepackage{amsmath}
\usepackage{amssymb}
\usepackage[utf8]{inputenc}
\usepackage[T1]{fontenc}
\usepackage[english]{babel}
\usepackage{graphicx}
\usepackage{mathtools}
\usepackage{subcaption}
\usepackage{enumerate}
\usepackage{tikz}
\usetikzlibrary{arrows.meta}
\usepackage{float}
\usepackage{booktabs}
\usepackage{multirow}
\definecolor{deepblue}{RGB}{31,75,122}
\definecolor{softblue}{RGB}{235,242,249}
\definecolor{deepred}{RGB}{145,42,42}
\definecolor{softgray}{RGB}{246,247,249}

\newcommand{\M}{{\mathbb M}}

\newtheorem{remark}{\textbf{Remark}}[section]
\newtheorem{example}{\textbf{Example}}[section]
\newtheorem{lemma}{\textbf{Lemma}}[section]
\newtheorem{theorem}{\textbf{Theorem}}[section]
\newtheorem{corollary}{\textbf{Corollary}}[section]
\newtheorem{proposition}{\textbf{Proposition}}[section]

\newtheorem{definition}{\textbf{Definition}}[section]
\newtheorem{problem}{\textbf{Problem}}[section]

\numberwithin{equation}{section}

\title[Approximation of MFGs with state constraints]
{Approximation of deterministic mean field games with state constraints}

\author[J. Gianatti]{Justina Gianatti}
\address[J. Gianatti]
{CIFASIS-CONICET-UNR, Bv. 27 de Febrero 210 bis, S2000EZP, Rosario, Argentina}
\email[J. Gianatti]{gianatti@cifasis-conicet.gov.ar}

\author[F. Mierez]{Federico Mierez}
\address[F. Mierez]{Facult\'e des Sciences et Techniques,
Universit\'e de Limoges, 123 avenue Albert Thomas,
87060 Limoges, France. Facultad de Ciencias Exactas, Ingeniería y Agrimensura, Universidad Nacional de Rosario, Av. Pellegrini 250, S2000EZP, Rosario, Argentina}
\email[F. Mierez]{federico.mierez@etu.unilim.fr}

\author[F. J. Silva \'Alvarez]{Francisco J. Silva \'Alvarez}
\address[F. J. Silva \'Alvarez]
{Institut de recherche XLIM-DMI, UMR CNRS 7252, Facult\'e des Sciences et Techniques,
Universit\'e de Limoges, 87060 Limoges, France}
\email[F. J. Silva]{francisco.silva@unilim.fr}


\def\dd{{\rm d}}
\newcommand{\ov}[1]{\overline{#1}}
\def\B{\mathcal{B}}
\def\C{\mathcal{C}}
\def\J{\mathcal{J}}
\def\K{\mathcal{K}}
\def\L{\mathcal{L}}
\def\M{\mathcal{M}}
\def\P{\mathcal{P}}
\def\SS{\mathcal{S}}
\def\V{\mathcal{V}}
\def\eps{\varepsilon}
\def\dist{\mathop{\rm dist}}
\newcommand{\NN}{\mathbb{N}}
\newcommand{\RR}{\mathbb{R}}

\begin{document}

\begin{abstract}
We develop a convergent, fully discrete scheme for time-dependent
deterministic mean field games with state constraints. The scheme
requires no structured spatial grid and applies to bounded domains
with quasiconvex closures, including nonconvex domains with nonsmooth
boundaries. By working directly with admissible trajectories, we
prove uniform convergence of the discrete value functions and
subsequential convergence of optimal trajectories without relying
on a comparison principle for the constrained Hamilton--Jacobi
equation. The entropy-regularized finite games admit equilibria,
which are unique for separable costs under Lasry--Lions monotonicity.
As the grids are refined and the entropy regularization vanishes at
a suitable rate, the discrete equilibrium laws are relatively compact,
and every limit is a constrained Lagrangian equilibrium. This also
establishes existence for the continuous game. On convex domains,
we prove uniqueness under a displacement monotonicity condition
that allows for nonseparable running costs. The numerical tests
include optimal motion along a cusp and an explicit equilibrium
in which mass concentrates at the boundary.
\end{abstract}

\maketitle
\thispagestyle{empty}

\section{Introduction}
Mean field games (MFGs) describe equilibria in differential games with a large number of interacting agents. Each agent has a negligible influence on the population, but its cost depends on the distribution of the other agents. The theory was introduced independently by Lasry and Lions~\cite{LasryLions06i,LasryLions06ii,LasryLions07} and by Huang, Malham\'e, and Caines~\cite{HMC06,HCM07}. In the deterministic setting, an equilibrium is often described by a Hamilton--Jacobi--Bellman equation for the value function coupled with a continuity equation for the distribution of the agents.

State constraints arise naturally in applications. In the experiments
discussed in~\cite{BonnemainEtAl2023}, pedestrians mostly stepped aside
as a moving cylinder crossed a standing crowd, leaving low-density
regions both ahead of and behind it. The authors' mean field game
model captures this collective response to a moving obstacle.
Another example is the borrowing constraint on individual wealth
in continuous-time heterogeneous-agent models; see~\cite{AchdouEtAl2022Income}.
These constraints are imposed on individual trajectories and should
be distinguished from constraints on the density of the whole population,
as studied, for instance, in~\cite{cardaliaguet_meszaros_santambrogio_2018}.

For deterministic mean field games, the Lagrangian formulation provides
an alternative to the system of partial differential equations (PDEs) for proving existence of equilibria;
see, e.g.,~\cite{CH17,MR3644590}. In this formulation, an equilibrium is
a probability measure on admissible trajectories. Almost every trajectory
is optimal for the individual control problem when the distribution of the
population is given by the time marginals of this measure. For a class of
first-order games without state constraints, Fischer and Silva~\cite{FischerSilva}
show that limits of symmetric finite-player Nash equilibria in distributed
open-loop strategies are Lagrangian equilibria, and relate this formulation
to the PDE system. Pozza and Siconolfi~\cite{PozzaSiconolfi2025} prove
existence of Lagrangian equilibria on the torus for a class of possibly
nonseparable Hamiltonians. When the Hamiltonian is differentiable in the
momentum variable, they also derive a continuity equation for the marginal
flow without requiring differentiability of the value function. For
state-constrained games, Cannarsa and Capuani~\cite{cannarsa_capuani_2018}
established existence of Lagrangian equilibria on smooth bounded domains.
Cannarsa, Capuani, and Cardaliaguet~\cite{CannarsaCapuaniCardaliaguet2018,CannarsaCapuaniCardaliaguet2021}
subsequently proved regularity of the optimal trajectories and, under
additional assumptions, characterized the equilibria by a constrained
Hamilton--Jacobi equation and a continuity equation. Related formulations
have been developed for games with control on the acceleration and state
constraints~\cite{AchdouMannucciMarchiTchou2022}, for deterministic games
on networks~\cite{AchdouMannucciMarchiTchou2024}, and for constrained
minimal-time games~\cite{SadeghiArjmandMazanti2022}.

In the absence of state constraints, uniqueness can be studied using
Lasry--Lions monotonicity~\cite{LasryLions07} or displacement
monotonicity~\cite{GangboMeszarosMouZhang2022,MeszarosMou2024};
see~\cite{GraberMeszaros2023} for a comparison. For state-constrained
games on smooth bounded domains, Cannarsa and
Capuani~\cite[Remark~4.1]{cannarsa_capuani_2018} prove uniqueness of the
marginal flow when the running coupling is strictly Lasry--Lions monotone
and the terminal coupling is monotone. Related uniqueness results
concern mild solutions on networks~\cite[Remark~3.15]{AchdouMannucciMarchiTchou2024}
and aggregative mean field games of controls with mixed state--control
and terminal constraints~\cite[Section~5]{BonnansGianattiPfeiffer2023}.
For separable costs, the criterion of Gianatti and
Silva~\cite[Theorem~2.2]{GS2022} carries over directly to the
state-constrained setting: Lasry--Lions monotonicity yields uniqueness
of the equilibrium law if, for every prescribed flow, the individual
problem has a unique minimizer for $m_0$-almost every initial point.

One of our contributions in this paper is a new uniqueness criterion for constrained
Lagrangian equilibria on convex domains. We allow for nonseparable
running costs satisfying a phase-space displacement monotonicity
condition with a quadratic lower bound in the velocity difference,
and assume that the terminal cost is displacement monotone. The proof
is related to that of M\'esz\'aros and Mou~\cite{MeszarosMou2024},
but compares equilibria directly in the Lagrangian formulation,
without invoking a Pontryagin system or assuming differentiability
of the value function.

We now recall a few numerical methods for mean field games without
state constraints. For a broader survey and further references,
see~\cite{MR4214777}. For second-order systems, finite difference
schemes were proposed in~\cite{AchdouCapuzzo10,MR3097034}, while a
semi-Lagrangian scheme was developed in~\cite{CS15};
see also~\cite{MR3828859} for a semi-Lagrangian discretization of
nonlinear Fokker--Planck--Kolmogorov equations with applications to
mean field games. Finite element approximations for stationary and
time-dependent systems were studied in~\cite{OsborneSmears2024,OsborneSmears2025};
see also~\cite{OsborneSmearsQuasi2026} for a priori error estimates in
the stationary case. Variational formulations of the discrete
problems lead to proximal and primal--dual
methods~\cite{BricenoAriasKaliseSilva2018,BricenoAriasEtAl2019}.
Monotone operator methods have also been used to compute MFG
equilibria. In the stationary setting, these include a monotone
flow~\cite{MR3698446} and Bregman-projected mirror iterations
applied to a regularized system~\cite{AlAbdulazizEtAl2026}.
For a class of time-dependent second-order non-potential MFGs,
Nurbekyan, Liu, and Chow~\cite{NurbekyanLiuChow2024} reformulate
the finite-difference system as a pair of primal--dual monotone
inclusions and solve it by a splitting method. We also refer
to~\cite{MR4522347,LinFungLiNurbekyanOsher2021} for neural-network methods
in the stochastic setting. For first-order systems, a fully discrete
semi-Lagrangian scheme was introduced in~\cite{MR3148086}.
In~\cite{CarliniSilvaZorkot2024}, a semi-Lagrangian discretization of
the Hamilton--Jacobi--Bellman equation is coupled with a
Lagrange--Galerkin discretization of the continuity equation. Another
approach, developed in~\cite{MR4030259,GS2022,GianattiSilvaZorkot2024},
approximates Lagrangian equilibria by equilibria of discrete-time,
finite-state mean field games~\cite{gomes10}. Under displacement monotonicity,
M\'esz\'aros and Osborne~\cite{MeszarosOsborne2026} prove convergence
of a particle method for first-order games on $\RR^d$ with nonseparable
Hamiltonians, based on a discretization of the associated characteristic
system. We also mention Fourier methods for nonlocal
couplings~\cite{MR3962816} and neural-network methods for
high-dimensional problems~\cite{RuthottoEtAl2020,AssouliGianattiMissaouiSilva2025}.

We study the numerical approximation of deterministic mean field games
with state constraints. For a macroeconomic model with a borrowing
constraint, Camilli, Tang, and Zhou~\cite{CamilliTangZhou2026} prove
convergence of a semi-Lagrangian scheme for the constrained
Hamilton--Jacobi--Bellman system at a prescribed interest rate and
propose a dual scheme for the population equation, without establishing
convergence for the coupled problem. Hinterm\"uller, Surowiec, and
Thei{\ss}~\cite{HintermullerSurowiecTheiss2024} derive a constrained
mean field game as the limit of $N$-player linear--quadratic differential
games with nonnegative states and box constraints on the controls.
Our contribution is to construct a fully discrete approximation of the
time-dependent constrained problem and prove subsequential convergence
of its discrete equilibria to Lagrangian equilibria of the continuous
game. To the best of our knowledge, this is the first convergence result for
a fully discrete approximation of equilibria of time-dependent
deterministic MFGs with state constraints.
Moreover, the result holds on bounded domains with quasiconvex closures,
including domains that are nonconvex and have nonsmooth boundaries.

More precisely, we consider trajectories that remain in $\ov\Omega\subset\RR^d$ and whose velocities belong to a compact convex set $A\subset\RR^d$. We assume that $\Omega$ is bounded and that $\ov\Omega$ is quasiconvex: any two points in $\ov\Omega$ can be joined in this set by a rectifiable curve of length bounded by a fixed multiple of their Euclidean distance. This assumption includes connected bounded Lipschitz domains, connected bounded domains with uniformly prox-regular closures, and some cusp domains in neither class.
Our discretization follows the finite mean field game approach developed in~\cite{MR4030259} and~\cite{GS2022} for unconstrained problems. The first work treats velocity control with a separable cost and a polynomial growth assumption in the velocity, using entropic regularization and fictitious play. The second allows for more general costs and control-affine dynamics. In particular, it covers games in which agents control their
acceleration, as in~\cite{AchdouMannucciMarchiTchou2020}.

We first fix a flow of measures and discretize the associated
constrained calculus of variations problem in time and space. We
choose a finite set $X_n\subset\ov\Omega$ such that every point of
$\ov\Omega$ is within $\Delta x_n$ of a node in $X_n$, with
$\Delta x_n/\Delta t_n\to0$, where $\Delta t_n$ is the time step.
This gives an optimization problem over a finite set of admissible
discrete trajectories. Each transition from $x$ to $y$ in $X_n$
must have an admissible discrete velocity, that is,
$(y-x)/\Delta t_n\in A$. Dynamic programming thus minimizes over
admissible successor nodes. Written in this form, the scheme can
be viewed as a variant of the semi-Lagrangian discretizations of
Hamilton--Jacobi--Bellman equations used in optimal
control~\cite{FalconeFerretti2014}. Since successors are grid nodes,
the scheme requires no interpolation of the value function and no
regularity of the spatial grid beyond the approximation condition
stated above.

The classical convergence argument for monotone schemes~\cite{MR1115933}
requires consistency at the constrained boundary and a comparison
principle for the limiting equation. Camilli and
Falcone~\cite{CamilliFalcone1996} follow this approach for an
infinite-horizon state-constrained problem, using Soner's comparison
principle~\cite{Soner1986I}. We are not aware of a comparison principle
for the associated state-constrained equation on general bounded
domains with quasiconvex closures. We therefore work directly with
the optimization problems. We first establish a common modulus of
continuity for the discrete value functions up to a vanishing grid
error. Quasiconvexity provides short connections between nearby points,
which are used both in this estimate and to handle changes in the
initial point when approximating admissible continuous trajectories
by admissible discrete ones. Compactness, lower semicontinuity, and
this recovery construction yield uniform convergence of the discrete
values and subsequential convergence of discrete optimal trajectories
to continuous optimal trajectories. The limiting value function
inherits the modulus of continuity.

We then discretize the Lagrangian formulation of the mean field game
and add an entropy term to the individual discrete cost. This
regularization ensures that the best response to a prescribed flow of
marginals is unique and depends continuously on that flow. We show
that finding a discrete Lagrangian equilibrium is equivalent to
finding a fixed point of the best-response map of the corresponding
discrete-time, finite-state game. We prove existence of discrete
equilibria and, for separable costs, uniqueness under Lasry--Lions
monotonicity.

Our main convergence result is obtained by letting the discretization
parameters tend to zero and choosing the entropy coefficient
$\varepsilon_n$ so that $\varepsilon_n\log|X_n|/\Delta t_n\to0$.
The associated laws on trajectories are relatively compact, and the
convergence of the individual value functions allows us to identify
every limit as a constrained Lagrangian equilibrium. Along each
convergent subsequence, the marginals converge uniformly over the
grid times in the $1$-Wasserstein distance, and the discrete value
functions converge uniformly on the reachable space-time nodes.
This also proves existence of an equilibrium for the continuous game.
When the equilibrium law on trajectories is unique, as under our
displacement monotonicity assumptions on convex domains, the whole
sequence of trajectory laws converges. If only the marginal flow is
unique, as is the case for separable costs with a strictly
Lasry--Lions monotone running coupling and a monotone terminal
coupling, the marginals and values still converge along the whole
sequence. Finally, whenever the limiting equilibrium admits a PDE
characterization, as in~\cite{CannarsaCapuaniCardaliaguet2021} under
their assumptions, the scheme approximates its solutions.

We first test the individual control scheme on a power cusp whose
boundary is not Lipschitz and whose closure is not uniformly
prox-regular. The explicit solution lets us measure the uniform
error in the value function and compare a discrete optimal trajectory
with the exact trajectory that follows the curved boundary to the
tip. For Lasry--Lions monotone couplings, we compute discrete
equilibria by fictitious play with warm restarts. In a one-dimensional
test with an explicit equilibrium, agents reach the boundary and
remain there, so an initially absolutely continuous distribution
develops a boundary atom. We compare the computed values and
marginals with the exact ones and examine how the discretization
captures this atom. In a two-dimensional example with an obstacle
and two destinations, we study how the running and terminal
crowding penalties affect the distribution of mass around the
obstacle and near the destinations. Finally, for a class of
displacement-monotone couplings describing quadratic attraction
to the barycenter, the best-response iteration reduces to an
iteration on the vector of means at the grid times. This reduction
allows us to prove convergence of both Picard iteration and
fictitious play at fixed discretization. We compare their residuals
in a disk example where the explicit continuous equilibrium
contracts the initial distribution about its barycenter. We also give an example in which the number of discrete equilibria grows with $n$, although the continuous equilibrium is unique.

The paper is organized as follows. Section~\ref{sec:lagrangian_formulation} introduces the constrained equilibrium and discusses its well-posedness and the geometric assumptions. Section~\ref{sec:control_approximation} studies the discrete optimal control problem. Section~\ref{sec:finite_MFG_approximation} introduces the finite mean field game and proves convergence. Section~\ref{sec:numerical_results} presents the numerical results. The appendix contains the proof of uniqueness under displacement monotonicity and the proof of multiplicity for the last numerical example.

Throughout the paper, $|\cdot|$ denotes the Euclidean norm, $x\cdot y$ the Euclidean scalar product, and $|F|$ the cardinality of a finite set $F$. We write $\NN^*:=\{1,2,\hdots\}$, $r_+:=\max\{r,0\}$, and $r\wedge s:=\min\{r,s\}$ for $r,s\in\RR$. $\P(E)$ denotes the set of Borel probability measures on a metric space $E$, and $F_{\#}\mu$ denotes the image of $\mu$ under a Borel map $F$, i.e., $(F_{\#}\mu)(B)=\mu(F^{-1}(B))$ for every Borel set $B$ in the target space. We write $\delta_x$ for the Dirac mass at $x$ and $\operatorname{supp}(\mu)$ for the support of $\mu$. On a compact subset of $\RR^d$, we use the $1$-Wasserstein distance $\dd_1$. The notation $\operatorname{Lip}(\gamma)$ denotes the Lipschitz constant of a map $\gamma$, and $\operatorname{int}(A)$ denotes the interior of $A$. We denote by $\operatorname{Lip}(I;E)$ the set of Lipschitz maps from an interval $I$ into $E$, and by $\|\cdot\|_\infty$ the supremum norm for continuous functions and the essential supremum norm for measurable functions.

\section{Lagrangian formulation of mean field games with state constraints}\label{sec:lagrangian_formulation}

We first recall the notion of quasiconvexity used for the state constraint and fix some notation for probability measures. We then introduce the Lagrangian formulation of the constrained MFG and discuss existence and uniqueness.

Given $E\subseteq\RR^{d}$, recall that a continuous curve $\gamma\colon [0,1]\to E$ is {\it rectifiable} if its length
$$
\operatorname{length}(\gamma):=\sup\left\{\sum_{i=1}^{N}\left|\gamma(t_i)-\gamma(t_{i-1})\right|\;\Big|\;\;0=t_0<t_1<\hdots<t_N=1,\; N\in\mathbb{N}\right\}
$$
is finite. Following~\cite{MR1654771,Heinonen2001}, given $C>0$, we say that $E\subset\RR^{d}$ is $C$-{\it quasiconvex} if for every $x$, $y\in E$ there exists a rectifiable curve $\gamma\colon[0,1]\to E$ such that
$\gamma(0)=x$, $\gamma(1)=y$, and
\begin{equation}
    \operatorname{length}(\gamma)\leq C|x-y|.
\label{eq:quasiconvex_inequality}
\end{equation}
We say that $E$ is quasiconvex if it is $C$-quasiconvex for some $C>0$. In other words, since one always has $|x-y|\leq \operatorname{length}(\gamma)$ for every curve $\gamma$ in $E$ joining $x$ to $y$, $E$ is quasiconvex if and only if the Euclidean distance is equivalent to the intrinsic distance on $E$ (see, e.g.,~\cite{MR1835418}) given by
\begin{equation}
d_E(x,y):=\inf\left\{\operatorname{length}(\gamma)\;|\;\text{$\gamma$ is a rectifiable curve in $E$ joining $x$ to $y$}\right\}.
\label{eq:intrinsic_distance}
\end{equation}
Another useful characterization is given by the following result.
\begin{lemma} A set $E$ is $C$-quasiconvex if and only if for every $x$, $y\in E$ there exists a Lipschitz curve $\gamma\colon[0,1]\to E$ such that $\gamma(0)=x$, $\gamma(1)=y$, and $\|\dot{\gamma}\|_{\infty}\leq C|x-y|$.
\label{lem:quasi_convexity_Lipschitz_curve}
\end{lemma}
\begin{proof}
Suppose that $E$ is $C$-quasiconvex and let $x$, $y\in E$. If
$x=y$, one can take the constant curve. Otherwise, there exists a
rectifiable curve joining $x$ to $y$ in $E$, whose length $L$ satisfies $L\leq C|x-y|$. Let $\eta\colon[0,L]\to E$ be its arc-length parametrization, which satisfies $|\eta(l_1)-\eta(l_2)|\leq|l_1-l_2|$ for all $l_1,\,l_2\in [0,L]$ (see, e.g.,~\cite[Proposition 2.5.9]{MR1835418}),  and define $[0,1]\ni t\mapsto\gamma(t):=\eta(Lt)\in E$. Then $\gamma(0)=x$, $\gamma(1)=y$, and $|\dot\gamma(t)|=L|\dot\eta(Lt)|\leq L$ for a.e. $t\in[0,1]$. Consequently, $\|\dot\gamma\|_\infty\leq L\leq C|x-y|$.

Conversely, if $\gamma\colon[0,1]\to E$ is Lipschitz, $\gamma(0)=x$, $\gamma(1)=y$, and $\|\dot{\gamma}\|_{\infty}\leq C|x-y|$, then $\operatorname{length}(\gamma)=\int_0^1|\dot\gamma(t)|\dd t
\leq \|\dot\gamma\|_\infty\leq C|x-y|$. In particular, $E$ is $C$-quasiconvex.
\end{proof}

Let $E$ be a metric space and recall that $\P(E)$ denotes the set of Borel probability measures on $E$.
If $E$ is compact, all the Wasserstein metrics $\dd_p$,
$1\leq p<+\infty$ (see, e.g.,~\cite{Ambrosiogiglisav}), induce the
topology of weak (or narrow) convergence, under which $\P(E)$ is
compact. We therefore endow $\P(E)$ with the $1$-Wasserstein metric
$\dd_1$, given, for $E\subset\RR^d$, by
\begin{equation}
\dd_1(\mu_1,\mu_2)
=\inf_{\gamma\in\C(\mu_1,\mu_2)}
\int_{E\times E}|x-y|\dd\gamma(x,y),
\label{eq:1_Wasserstein_distance_original}
\end{equation}
where $\C(\mu_1,\mu_2)$ denotes the set of probability measures on $E\times E$ with marginals $\mu_1$ and $\mu_2$, i.e., the couplings
between $\mu_1$ and $\mu_2$. By the Kantorovich--Rubinstein duality
(see, e.g.,~\cite{Villani03}),
\begin{equation}
\dd_1(\mu,\nu)
=\sup_{\operatorname{Lip}(\varphi)\leq 1}
\left|\int_E\varphi(x)\dd(\mu-\nu)(x)\right|
\quad\text{for all }\mu,\,\nu\in\P(E),
\label{eq:1_Wasserstein_distance}
\end{equation}
where $\operatorname{Lip}(\varphi)$ denotes the Lipschitz constant
of $\varphi\colon E\to\RR$. For a general compact metric space $E$, one replaces $|x-y|$ in~\eqref{eq:1_Wasserstein_distance_original} by the distance in $E$.

In the convergence analysis below, we will consider integrals in which
the measures converge narrowly and the integrands also vary. We record
for later use the following lower bound, which is a direct consequence
of Fatou's lemma for weakly converging probabilities;
see~\cite[Theorem~1.1]{FKZ14}.

\begin{lemma}
\label{lem:Portmanteau}
Let $K$ be a compact metric space and let $\mu_n,\mu\in\P(K)$
be such that $\mu_n\to\mu$ narrowly. Let
$F_n,F\colon K\to\RR\cup\{+\infty\}$ be Borel functions with a
common finite lower bound. Assume that, for every $z\in K$ and every
sequence $(z_n)_n$ in $K$ converging to $z$,
\begin{equation}
F(z)\leq\liminf_{n\to\infty}F_n(z_n).
\label{eq:gamma-liminf}
\end{equation}
Then
$$
\int_K F(z)\,\dd\mu(z)
\leq\liminf_{n\to\infty}\int_K F_n(z)\,\dd\mu_n(z).
$$
\end{lemma}

\subsection{Problem statement and well-posedness results}
Let us now introduce the data of the problem. We are given a time horizon $T>0$, a state domain $\Omega\subset\RR^{d}$, and a set of admissible velocities $A\subset\RR^{d}$. Denoting by $\overline{\Omega}$ the closure of $\Omega$, we consider a running cost $\ell\colon [0,T]\times \overline{\Omega}\times A\times\P(\overline{\Omega}) \to \RR$ and a terminal cost $g\colon \overline{\Omega}\times\P(\overline{\Omega})\to\RR$.

We will assume:
\vspace{0.2cm}
\begin{enumerate}
    \item[\textbf{(H)}\textup{(i)}] {\rm (State constraint set)}
    $\Omega$ is nonempty, open, and bounded, and $\ov\Omega$ is $C_\Omega$-quasiconvex for some $C_{\Omega}>0$.
\vspace{0.2cm}
    \item[\textup{(ii)}] {\rm (Admissible velocities)}
    $A$ is convex and compact, with $0\in\operatorname{int}(A)$.
    \vspace{0.2cm}
    \item[\textup{(iii)}] {\rm (Cost functionals)} $\ell$ and $g$ are continuous. Moreover, for every $(t,x,\mu)\in [0,T]\times\overline{\Omega}\times\P(\overline{\Omega})$, the function $A\ni a\mapsto\ell(t,x,a,\mu)\in\RR$ is convex.
\end{enumerate}
\vspace{0.2cm}

Assumptions {\bf(H)}(i)--(ii) will be discussed in more detail in Subsection~\ref{subsec:geometric_assumptions}. For the time being, let us mention that {\bf(H)}(i) rules out cusps and bottlenecks that force close points to make disproportionately long detours, while allowing many nonsmooth geometries. It holds with $C_\Omega=1$ when $\Omega$ is convex, and it also holds for bounded connected domains with Lipschitz boundary or with uniformly prox-regular closure; see Lemma~\ref{lem:Lipschitz_is_quasiconvex} and Lemma~\ref{prop:prox-local}, respectively.

The convexity of $A$ in {\bf(H)}(ii) and of $\ell$ with respect to the velocity in {\bf(H)}(iii) will be used to establish the existence of optimal trajectories. The condition $0\in\operatorname{int}(A)$ provides an interior margin for the velocity constraint in the approximation below; see also Lemma~\ref{lem:prox_regular_is_quasi_convex} for its relation with an inward-pointing condition. Setting $r_A:=\max_{a\in A}|a|$, note that {\bf(H)}(ii) implies that
\begin{equation}
(\exists\,\delta_{A}\in (0,\infty))\quad \ov B(0,\delta_{A})\subset\operatorname{int}(A)\subset A\subset \ov B(0,r_{A}),
\label{eq:hipotesis_delta_A_r_A}
\end{equation}
where, for $x\in\RR^{d}$ and $\delta>0$, $B(x,\delta)$ denotes the open ball centered at $x$ and of radius $\delta$, and $\ov{B}(x,\delta)$ denotes its closure.  For later use, note that, by convexity of $A$, for every $\theta\in(0,1)$,
\begin{equation}
(1-\theta)A+B(0,\theta\delta_A)\subset\operatorname{int}(A).
\label{eq:interior-control-buffer}
\end{equation}
Indeed, if $a\in A$ and $b\in B(0,\delta_A)$, choose $\rho>0$ such that $B(b,\rho)\subset A$. By convexity, $B((1-\theta)a+\theta b,\theta\rho)\subset A$.
Finally, note that the compactness of $\overline{\Omega}$, $\P(\overline{\Omega})$, and $A$, together with the continuity of $\ell$ and $g$ in {\bf(H)}(iii) yield the existence of moduli of continuity $\omega_{\ell}$, $\omega_g\colon [0,+\infty) \to [0,+\infty)$ and constants $M_{\ell},M_g\geq 0$ such that, for every $(t,x,a,\mu),(t',x',a',\mu')\in [0,T]\times\overline{\Omega}\times A\times\mathcal{P}(\overline{\Omega})$, one has
\begin{align}
&|\ell(t,x,a,\mu)-\ell(t',x',a',\mu')|
\leq\omega_{\ell}\big(|t-t'|+|x-x'|+|a-a'|+\dd_1(\mu,\mu')\big),
\label{eq:ell-continuity}
\\
&|g(x,\mu)-g(x',\mu')|\leq\omega_g\big(|x-x'|+\dd_1(\mu,\mu')\big),
\label{eq:g-continuity}
\\
&|\ell(t,x,a,\mu)|\leq M_{\ell},\qquad |g(x,\mu)|\leq M_g.
\label{eq:cost-bounds}
\end{align} Here and below, a modulus of continuity is a continuous nondecreasing function $\omega\colon[0,+\infty)\to[0,+\infty)$ satisfying $\omega(0)=0$.

We next formulate the individual optimization problem for a prescribed flow of measures. For $(t,x)\in[0,T]\times\ov\Omega$, define
\begin{equation}
\Gamma_{t,x}:=\left\{\gamma\in W^{1,\infty}([t,T];\RR^d):
\gamma(t)=x,\ \gamma([t,T])\subset\ov\Omega,\
\dot\gamma(s)\in A\ \text{for a.e. }s\in[t,T]\right\}.
\label{eq:continuous_admissible_curves}
\end{equation}
At $t=T$, we take $\Gamma_{T,x}$ to consist only of the constant curve at $x$. Given $m\in C([0,T];\P(\ov\Omega))$, for $\gamma\in\Gamma_{t,x}$ set
\[
J_{t,m}(\gamma):=\int_t^T\ell(s,\gamma(s),\dot\gamma(s),m(s))\dd s
+g(\gamma(T),m(T)).
\]
A player starting from $x$ at time $0$ solves
\begin{equation}
\min_{\gamma\in\Gamma_{0,x}}J_{0,m}(\gamma).
\tag{${\rm CV}_{x,m}$}
\label{eq:typical_oc_problem}
\end{equation}

Since $0\in A$, the constant curve $\gamma\equiv x$ is feasible for every initial condition $(t,x)$. By~\eqref{eq:cost-bounds}, the infimum of $J_{t,m}$ on $\Gamma_{t,x}$ is finite. Moreover, under {\bf(H)}, the direct method in the calculus of variations gives a minimizer of $J_{t,m}$ on $\Gamma_{t,x}$. In particular, problem~\eqref{eq:typical_oc_problem} admits at least one optimal trajectory.

To formulate the equilibrium condition, let us set $\Gamma_{\overline{\Omega}}:= C([0,T];\overline{\Omega})$, endowed with the distance induced by the supremum norm $\|\cdot\|_{\infty}$, and define
$$
\Gamma_{\operatorname{Lip},A}:=\Gamma_{\overline{\Omega}}\cap \{\gamma\in W^{1,\infty}([0,T];\RR^{d})\,|\,\dot{\gamma}(t)\in A\;\,\text{for a.e. }t\in [0,T]\}.
$$
By~\eqref{eq:hipotesis_delta_A_r_A}, every curve $\gamma\in \Gamma_{\operatorname{Lip},A}$ satisfies $\|\dot{\gamma}\|_{\infty}\leq r_{A}$. Thus, since $\overline{\Omega}$ is compact, $\Gamma_{\operatorname{Lip},A}$ is compact by the Arzel\`a--Ascoli theorem and, by Prokhorov's theorem, $\P(\Gamma_{\operatorname{Lip},A})$ is a compact subset of $\P(\Gamma_{\overline{\Omega}})$.

For $t\in[0,T]$, let $e_t\colon C([0,T];\RR^d)\to\RR^d$ be the evaluation map $e_t(\gamma):=\gamma(t)$. Given $\xi\in \P(\Gamma_{\operatorname{Lip},A})$, we denote by $m^\xi(t):=(e_t)_{\#}\xi$ its time marginal, i.e., denoting by $\B(\overline{\Omega})$ the Borel $\sigma$-algebra on $\overline{\Omega}$,
$$
(\forall\, B\in\B(\overline{\Omega}))\quad m^{\xi}(t)(B):=\xi\left(\left\{\gamma\in \Gamma_{\operatorname{Lip},A}\,|\, \gamma(t)\in B \right\}\right).
$$
Note that, by~\eqref{eq:1_Wasserstein_distance} and~\eqref{eq:hipotesis_delta_A_r_A}, one has $m^{\xi}\in C([0,T];\P(\ov\Omega))$ and
$$
\dd_1(m^{\xi}(t),m^{\xi}(s))\leq r_{A}|t-s|\quad\text{for all }s,\,t\in [0,T].
$$

\begin{definition} Given an initial distribution $m_0\in\P(\overline{\Omega})$, we say that $\xi^{*}\in\P(\Gamma_{\operatorname{Lip},A})$ is a constrained {\rm MFG} equilibrium with initial distribution $m_0$ if $m^{\xi^*}(0)=m_0$ and $\xi^*$-a.e. $\gamma^*$ solves $\left({\rm CV}_{x,m}\right)$ with $x=\gamma^*(0)$ and $m=m^{\xi^*}$.
\end{definition}

The above definition is a slight reformulation of the one introduced in~\cite{cannarsa_capuani_2018} for the problem without velocity constraints. We establish the following existence result, which extends~\cite[Theorem~3.1]{cannarsa_capuani_2018} in several directions. In addition to incorporating velocity constraints, our framework allows for more general cost functionals and applies to a broader class of domains. Indeed, while~\cite{cannarsa_capuani_2018} assumes that $\partial\Omega$ is of class $C^{2}$, our analysis only requires $\ov\Omega$ to be quasiconvex, thereby covering, in particular, the domains considered therein.

\begin{theorem}
Assume that {\bf(H)} holds. Then, for every $m_0\in\P(\ov\Omega)$, there exists at least one constrained {\rm MFG} equilibrium with initial distribution $m_0$.
\label{th:exitence_of_eq}
\end{theorem}
\begin{proof}
This follows from Theorem~\ref{teo 4.2} below.
\end{proof}

Let us now discuss the uniqueness of constrained MFG equilibria. We will consider problems with the following separable structure. There exist continuous functions $\ell_0\colon[0,T]\times\overline{\Omega}\times A\to\RR$ and $f\colon[0,T]\times\overline{\Omega}\times\P(\ov\Omega)\to\RR$ such that
\begin{equation}
\ell(t,x,a,\mu)=\ell_{0}(t,x,a)+f(t,x,\mu)\quad\text{for all }(t,x,a,\mu)\in[0,T]\times\ov\Omega\times A\times\P(\ov\Omega).
\label{eq:ell_separable}
\end{equation}
Typically, uniqueness results are valid under small data assumptions or monotonicity properties of the cost functionals. In this work, we will focus on the latter and we now recall them.
\begin{definition}
Let $\Phi\colon\ov\Omega\times\P(\ov\Omega)\to\RR$ be continuous.
\begin{enumerate}[{\rm(i)}]
\item We say that $\Phi$ is monotone, in the sense of Lasry--Lions, if
\begin{equation}
\int_{\ov\Omega}\left(\Phi(x,\mu_1)-\Phi(x,\mu_2)\right)\dd\left(\mu_1-\mu_2\right)(x)\geq 0\quad\text{for all }\mu_1,\,\mu_2\in\P(\ov\Omega).
\label{eq:Lasry_Lions_monotonicity}
\end{equation}
The function $\Phi$ is strictly monotone, in the sense of Lasry--Lions, if equality holds in~\eqref{eq:Lasry_Lions_monotonicity} if and only if $\mu_1=\mu_2$.
\item Suppose that, for every $\mu\in\P(\ov\Omega)$, $\Phi(\cdot,\mu)$ admits a $C^1$ extension to an open neighborhood of $\ov\Omega$. We say that $\Phi$ is displacement
monotone if, for every $\mu_1,\mu_2\in\P(\ov\Omega)$ and $\pi\in\C(\mu_1,\mu_2)$,
\begin{equation}
\int_{\ov\Omega\times\ov\Omega}
\bigl(D_x\Phi(x_1,\mu_1)-D_x\Phi(x_2,\mu_2)\bigr)
\cdot(x_1-x_2)\dd\pi(x_1,x_2)\geq0.
\label{eq:displacement_monotonicity_plans}
\end{equation}
\end{enumerate}
\end{definition}

In the unconstrained case, the Lasry--Lions monotonicity assumption was introduced at the beginning of the theory~\cite{LasryLions06i,LasryLions06ii,LasryLions07} and has proved to be an important tool for establishing the uniqueness of equilibria also for second-order, or stochastic, MFGs. The notion of displacement monotonicity was introduced under this terminology in~\cite[Definition~2.2]{GangboMeszarosMouZhang2022}. We also refer to~\cite{GraberMeszaros2023} for a detailed comparison with
the Lasry--Lions monotonicity condition and other monotonicity assumptions used in mean field games.

We have the following uniqueness results. The first two assertions follow by the same arguments as in~\cite[Theorem 4.1 and Remark 4.1]{cannarsa_capuani_2018} and~\cite[Theorem 2.2]{GS2022}. In the appendix we prove a more general version of the third assertion which does not require the separable structure~\eqref{eq:ell_separable}. We refer to Remark~\ref{rem:comparison_approach_Meszaros_Mou} for a comparison with the approach of~\cite{MeszarosMou2024}.
\begin{theorem} Assume {\bf(H)} and~\eqref{eq:ell_separable}, and fix $m_0\in\P(\ov\Omega)$. Then the following hold for constrained {\rm MFG} equilibria with initial distribution $m_0$:
\begin{enumerate}[{\rm(i)}]
\item Suppose that, in the sense of Lasry--Lions, for every $t\in [0,T]$, the function $f(t,\cdot,\cdot)$ is strictly monotone and that $g$ is monotone. Then, if $\xi_1^*$ and $\xi_2^*$ are two constrained {\rm MFG} equilibria, we have
\begin{equation}
m^{\xi^*_1}(t)=m^{\xi^*_2}(t)\quad\text{for all }t\in[0,T].
\label{eq:uniqueness_marginal_laws}
\end{equation}
\item Suppose that $f(t,\cdot,\cdot)$ and $g$ are monotone in the sense of Lasry--Lions for every $t\in[0,T]$. If, for every $m\in C([0,T];\P(\ov\Omega))$ and $m_0$-a.e. $x\in\ov\Omega$, problem~\eqref{eq:typical_oc_problem} admits a unique solution, then there exists a unique constrained {\rm MFG} equilibrium.
\item Suppose that $\Omega$ is convex. Assume that, for every $(t,\mu)\in[0,T]\times\P(\ov\Omega)$, $\ell_0(t,\cdot,\cdot)$, $f(t,\cdot,\mu)$, and $g(\cdot,\mu)$ admit $C^1$ extensions to open neighborhoods of $\ov\Omega\times A$, $\ov\Omega$, and $\ov\Omega$, respectively. Assume also that $D_x\ell_0$, $D_a\ell_0$, $D_xf$, and $D_xg$ are jointly continuous on their respective domains. Moreover, assume the existence of $c_{\ell}>0$ such that, for every $t\in [0,T]$,
\begin{equation}
\ov\Omega\times A\ni (x,a)\mapsto \ell_0(t,x,a)-\frac{c_{\ell}}{2}|a|^2\in\RR\quad\text{is convex}.
\label{eq:l_0_strongly_convex}
\end{equation}
Then, if $f(t,\cdot,\cdot)$ is displacement monotone for every $t\in[0,T]$ and $g$ is displacement monotone, there exists a unique constrained {\rm MFG} equilibrium.
\end{enumerate}
\label{prop:uniqueness}
\end{theorem}
In the following example, we discuss some of the settings where Theorem~\ref{prop:uniqueness} can be applied.

\begin{example}   \label{ex:2.1}
\begin{enumerate}[{\rm(i)}]
\item Following~\cite[Example 4.1]{cannarsa_capuani_2018}, a class of monotone couplings, in the Lasry--Lions sense, can be defined as follows. Let $h\colon[0,\infty)\to\RR$ be a continuous strictly increasing function and let $\phi\colon\RR^{d}\to[0,\infty)$ be a smooth, even, bounded, and integrable kernel. For every $\mu\in\P(\ov{\Omega})$ and $y\in\RR^{d}$, set $(\phi\ast\mu)(y):=\int_{\ov{\Omega}}\phi(y-z)\dd\mu(z)$ and define
$$
f(t,x,\mu):=\int_{\RR^{d}}h\bigl((\phi\ast\mu)(y)\bigr)\phi(y-x)\dd y\quad\text{for all }(t,x,\mu)\in[0,T]\times\ov{\Omega}\times\P(\ov{\Omega}).
$$
For every $\mu_{1},\mu_{2}\in\P(\ov{\Omega})$, Fubini's theorem, the fact that $\phi$ is even, and that $h$ is increasing imply
$$
\begin{aligned}
&\int_{\ov{\Omega}}
\bigl(f(t,x,\mu_{1})-f(t,x,\mu_{2})\bigr)
\dd(\mu_{1}-\mu_{2})(x)
\\
&\quad=
\int_{\RR^{d}}
\Bigl[
h\bigl((\phi\ast\mu_{1})(y)\bigr)
-
h\bigl((\phi\ast\mu_{2})(y)\bigr)
\Bigr]
\Bigl[
(\phi\ast\mu_{1})(y)
-
(\phi\ast\mu_{2})(y)
\Bigr]
\dd y
\geq0,
\end{aligned}
$$
i.e. $f(t,\cdot,\cdot)$ is monotone for all $t\in[0,T]$.  Moreover, if equality holds, then the nonnegative integrand in the second expression vanishes for almost every $y\in\RR^{d}$. Since $h$ is strictly increasing, this implies $(\phi\ast\mu_{1})(y)=(\phi\ast\mu_{2})(y)$ for a.e. $y\in\RR^{d}$ and, by continuity, equality holds for all $y\in\RR^{d}$. Thus, the coupling is strictly monotone if the map $\P(\ov{\Omega})\ni\mu
\longmapsto\phi\ast\mu\in C(\RR^{d})$ is injective, which holds, for instance, for the Gaussian kernel $\RR^{d}\ni z\mapsto \phi_{\eps}(z):=
\exp\left(-|z|^{2}/(2\eps^{2})\right)\in\RR$, where $\eps>0$. Indeed, the Fourier transform $\widehat{\phi_{\eps}}$ of $\phi_{\eps}$ is strictly positive on $\RR^{d}$. Hence, if
$\phi_{\eps}\ast\mu_{1}=\phi_{\eps}\ast\mu_{2}$, then $\widehat{\phi_{\eps}}(\xi)\bigl(\widehat{\mu_{1}}(\xi)-\widehat{\mu_{2}}(\xi)\bigr)=0$ for every $\xi\in\RR^{d}$, which implies $\widehat{\mu_{1}}=\widehat{\mu_{2}}$ and therefore
$\mu_{1}=\mu_{2}$.

One can define $g$ in a similar manner, guaranteeing its monotonicity.
\medskip
\item Suppose that $\ov\Omega$ is convex, that~\eqref{eq:l_0_strongly_convex} holds, and that $f(t,\cdot,\cdot)$ and $g$ are monotone in the sense of Lasry--Lions for every $t\in[0,T]$. Assume also that $f(t,\cdot,\mu)$ and $g(\cdot,\mu)$ are convex for every $(t,\mu)\in[0,T]\times\P(\ov\Omega)$. Then, for every $m\in C([0,T];\P(\ov\Omega))$ and $x\in\ov\Omega$, problem~\eqref{eq:typical_oc_problem} admits a unique solution. Indeed, distinct admissible trajectories starting from $x$ have different velocities on a set of positive measure, so~\eqref{eq:l_0_strongly_convex} gives strict convexity of $J_{0,m}$ on $\Gamma_{0,x}$. A typical example is
$$
\begin{aligned}
[0,T]\times\ov\Omega\times A\ni (t,x,a)\mapsto\ell_0(t,x,a)=\frac{\alpha}{2}|a|^{2}+\frac{\lambda}{2}|x-\hat{x}(t)|^{2}\in\RR,\\
[0,T]\times\ov\Omega\times\P(\ov\Omega)\ni (t,x,\mu)\mapsto f(t,x,\mu)=\sum_{i=1}^{N}(a_i\cdot x +b_i)h_{i}\left(\int_{\ov\Omega}(a_i\cdot y +b_i)\dd \mu(y)\right)\in\RR,
\end{aligned}
$$
where $\alpha>0$, $\lambda\geq 0$, $\hat{x}\colon [0,T]\to\RR^{d}$ is a continuous desired trajectory and, for every $i=1,\hdots,N$, $a_i\in\RR^{d}$, $b_i\in\RR$, and $h_i\colon\RR\to\RR$ is continuous and nondecreasing. One may take
\[
g(x,\mu)=g_0(x)+\sum_{i=1}^N(a_i\cdot x+b_i)
h_i^T\left(\int_{\ov\Omega}(a_i\cdot y+b_i)\dd\mu(y)\right),
\]
where $g_0$ is continuous and convex and each $h_i^T$ is continuous and nondecreasing. The couplings are Lasry--Lions monotone, and their dependence on $x$ is affine apart from the individual convex costs.
\item Assume that $\Omega$ is convex. Let $[0,T]\times\ov\Omega\ni (t,x)\mapsto U(t,x)\in\RR$ be continuous and such that, for every $t\in[0,T]$, $U(t,\cdot)$ is convex and admits a $C^1$ extension to an open neighborhood of $\ov\Omega$, with $D_xU$ continuous in $(t,x)$. Assume that $\ell_0$ satisfies the regularity assumptions of Theorem~\ref{prop:uniqueness}{\rm(iii)} and~\eqref{eq:l_0_strongly_convex}, and set
$$
f(t,x,\mu)=U(t,x)+\int_{\ov\Omega}K(x-y)\dd\mu(y)\quad\text{for all }(t,x,\mu)\in[0,T]\times\ov{\Omega}\times\P(\ov{\Omega}),
$$
where $K\colon\RR^{d}\to\RR$ is even, convex, and continuously differentiable. From the definition, $f(t,\cdot,\cdot)$ is displacement monotone if $(x,\mu)\mapsto f_{0}(x,\mu):=\int_{\ov\Omega}K(x-y)\dd\mu(y)$ is. Let $\mu_1,\mu_2\in\P(\ov\Omega)$ and $\pi\in\C(\mu_1,\mu_2)$. Then
\begin{align*}
I
:={}&\int_{\ov\Omega^2}\bigl( D_x f_0(x_1,\mu_1) -D_x f_0(x_2,\mu_2)\bigr)\cdot(x_1-x_2)\,\dd\pi(x_1,x_2)\\
={}&\int_{\ov\Omega^4}\bigl( DK(x_1-y_1)-DK(x_2-y_2)\bigr)\cdot(x_1-x_2)\,\dd\pi(x_1,x_2)\dd\pi(y_1,y_2).
\end{align*}
Since $K$ is even, $DK$ is odd. Thus, exchanging $(x_1,x_2)$ and $(y_1,y_2)$ in the last integral yields
\[
I=-\int_{\ov\Omega^4}\bigl(DK(x_1-y_1)-DK(x_2-y_2)\bigr)\cdot(y_1-y_2)\,\dd\pi(x_1,x_2)\dd\pi(y_1,y_2),
\]
which implies that
$$
I=\frac12\int_{\ov\Omega^4}\bigl(DK(x_1-y_1)-DK(x_2-y_2)\bigr)\cdot\bigl( (x_1-y_1)-(x_2-y_2)\bigr)\dd\pi(x_1,x_2)\dd\pi(y_1,y_2).
$$
Since $I\geq 0$ by the convexity of $K$, we deduce that $f_0$ is displacement monotone. One can define $g$ in a similar manner to obtain a displacement monotone terminal cost.

Notice that, in general, $f_0$ is not monotone in the Lasry--Lions sense. For instance, one can easily check that in the quadratic case $\mathbb{R}^{d}\ni x\mapsto K(x):=|x|^{2}\in\RR$, the reverse of~\eqref{eq:Lasry_Lions_monotonicity} holds and is strict whenever $\mu_1$ and $\mu_2$ do not have the same barycenter.

An example in which a nonconvex interaction is compensated
by a sufficiently convex individual cost can be found
in~\cite[Remark~2.1]{MeszarosMou2024}.
\end{enumerate}
\end{example}

Let us now discuss the relation with the PDE formulation. Given $m\in C([0,T];\P(\ov\Omega))$, the associated value function is
\begin{equation}
v^m(t,x):=\min_{\gamma\in\Gamma_{t,x}}J_{t,m}(\gamma),
\qquad v^m(T,x)=g(x,m(T)).
\label{eq:continuous-value-function}
\end{equation}
Let us point out that the proof of Theorem~\ref{teo 3.1} below also establishes the continuity of $v^m$ on $[0,T]\times\ov\Omega$. The dynamic programming principle takes the form
\begin{equation}
v^m(t,x)=\min_{\substack{\gamma\in W^{1,\infty}([t,t+h];\RR^d)\\
\gamma(t)=x,\ \gamma([t,t+h])\subset\ov\Omega,\ \dot\gamma\in A\ {\rm a.e.}}}
\left\{\int_t^{t+h}\ell(s,\gamma(s),\dot\gamma(s),m(s))\dd s
+v^m(t+h,\gamma(t+h))\right\}
\label{eq:continuous_DPP}
\end{equation}
for $0\leq t<t+h\leq T$. Define the Hamiltonian
\begin{equation}
H(t,x,p,\mu):=\sup_{a\in A}\{-p\cdot a-\ell(t,x,a,\mu)\}.
\label{eq:Hamiltonian}
\end{equation}
The dynamic programming principle yields the constrained Hamilton--Jacobi--Bellman (HJB) equation
\begin{equation}
\begin{cases}
-\partial_t v^m+H(t,x,D_xv^m,m(t))=0 &\text{in }(0,T)\times\Omega,\\
v^m(T,x)=g(x,m(T)) &\text{for }x\in\ov\Omega.
\end{cases}
\label{eq:constained_HJB}
\end{equation}
Here the state constraint is understood in the viscosity sense: the subsolution inequality is tested in $\Omega$, while the supersolution inequality is tested on $\ov\Omega$. No boundary value is prescribed on $\partial\Omega$; see~\cite{Soner1986I,CapuzzoDolcettaLions1990}.

Under stronger assumptions, a Lagrangian equilibrium can be described by a coupled system of PDEs. In the unconstrained case, we refer, for instance, to~\cite{FischerSilva}. In the constrained case, Cannarsa, Capuani, and Cardaliaguet~\cite{CannarsaCapuaniCardaliaguet2018,CannarsaCapuaniCardaliaguet2021} consider a $C^2$ boundary, separable smooth costs, and no a priori velocity constraint. Using necessary optimality conditions of Pontryagin type, they prove a uniform bound on the optimal velocities. Thus, for a flow and an optimal control problem covered by their estimates, there exists $L_0>0$ such that every optimal trajectory satisfies
\[
\|\dot\gamma\|_{L^\infty(t,T)}\leq L_0.
\]
Taking $A=\ov B(0,L_0)$ therefore preserves the value function and all optimal trajectories of that problem. In particular, the Lipschitz constrained equilibria constructed in those works are included in our framework. Our assumptions on the boundary and the costs are weaker, while our dynamics remains $\dot\gamma\in A$.

For $\xi\in\P(\Gamma_{\operatorname{Lip},A})$, we write $v^\xi:=v^{m^\xi}$. For an equilibrium $\xi^*$ covered by their results, the constrained HJB equation describes $v^{\xi^*}$, and $m^{\xi^*}$ satisfies
\begin{equation}
\partial_t m^{\xi^*}+\operatorname{div}(V m^{\xi^*})=0,
\qquad m^{\xi^*}(0)=m_0,
\label{eq:continuity_equation}
\end{equation}
in the distributional sense, with a suitable bounded continuous velocity field $V$ on the support of the population. In the interior, the field agrees with the optimal feedback $-D_pH(t,x,D_xv^{\xi^*},m^{\xi^*}(t))$ whenever this expression is defined. On the part of the support lying on $\partial\Omega$, the construction uses tangential derivatives and a suitable normal component of a supergradient; the resulting velocity is tangent to the boundary. In particular, one should not assume that the full spatial gradient of the value function exists on the whole boundary; see~\cite[Theorems~4.1--4.4]{CannarsaCapuaniCardaliaguet2021}.

\begin{remark}
\label{rem:tipo_de_convergencia}
We do not establish a PDE characterization of the equilibrium under the general assumptions {\bf(H)}. Such a characterization requires additional regularity, both in the unconstrained and in the constrained cases. Nevertheless, when it is available, convergence of the discrete value functions and of the time marginals gives an approximation of the associated HJB and continuity equations; see Remark~\ref{rm:convergence_Cardaliaguet_et_al_equilibria}.
\end{remark}

\subsection{Comments on the main assumptions}\label{subsec:geometric_assumptions}
We first discuss two classes of domains satisfying {\bf(H)}{\rm(i)}. Recall that $\Omega$ has a Lipschitz boundary if near every boundary point, it coincides in suitable orthogonal coordinates with the strict epigraph of a Lipschitz function. It is well known that every bounded connected domain with Lipschitz boundary is a uniform domain, in the sense of~\cite{BuckleyHerron2007}, and hence it is quasiconvex. For the sake of completeness, let us give a direct proof of quasiconvexity for $\ov\Omega$.
\begin{lemma}
\label{lem:Lipschitz_is_quasiconvex}
Suppose that $\Omega\subset\mathbb{R}^{d}$ is nonempty, open, bounded, connected, and has
Lipschitz boundary. Then $\overline{\Omega}$ is $C_{\Omega}$-quasiconvex for some $C_{\Omega}>0$, i.e. Assumption {\bf(H)}{\rm(i)} holds.
\end{lemma}
\begin{proof}
We first establish the following local property.
\\
\emph{Claim.} For every $z\in\overline{\Omega}$, there exist $\delta_z>0$ and $C_z>0$ such that, for every $x,y\in\mathcal{V}_{z,\delta_z}:=\overline{\Omega}\cap B(z,\delta_z)$, there exists a rectifiable curve $\gamma\colon[0,1]\to \overline{\Omega} $ such that
$\gamma(0)=x$, $\gamma(1)=y$, and $\operatorname{length}(\gamma)\leq C_z|x-y|$.

Let us show the claim. If $z\in\Omega$, we may choose $\delta_z>0$ such that $B(z,\delta_z)\subset\Omega$. Then, for every
$x,y\in\mathcal{V}_{z,\delta_z}=B(z,\delta_z)$, the curve $[0,1]\ni\tau\mapsto\gamma(\tau):=(1-\tau)x+\tau y$ is contained in $\mathcal{V}_{z,\delta_z}$ and satisfies $\operatorname{length}(\gamma)=|x-y|$. Suppose now that $z\in\partial\Omega$. Since $\Omega$ has Lipschitz boundary, in an orthogonal coordinate system centered at $z$, including a reflection if necessary, there exist $a_z,b_z>0$, $L_z\geq0$, and an
$L_z$-Lipschitz function $\varphi_z\colon B_{d-1}(0,a_z)\subset \mathbb{R}^{d-1}\to\mathbb{R}$ such that, setting $Q_z:=B_{d-1}(0,a_z)\times(-b_z,b_z)$, one has
$$
\overline{\Omega}\cap Q_z=\bigl\{(w',w_d)\in Q_z:w_d\geq\varphi_z(w')\bigr\}.
$$
Here and below, we identify points of $\Omega$ near $z$ with their coordinates in this local coordinate system, so that $z$ corresponds
to the origin. Choose $\delta_z\in\left(0,\min\left\{a_z,b_z/(1+2L_z)\right\}\right)$, let $x=(x',x_d)$ and $y=(y',y_d)$ belong to
$\mathcal{V}_{z,\delta_z}$, and set $h:=\max\{x_d,y_d\}+L_z|x'-y'|$. Consider the polygonal curve $\Gamma$ joining successively
$P_1=x$, $P_2=(x',h)$, $P_3=(y',h)$, and $P_4=y$. Our choice of $\delta_z$ implies that $-b_z<h<(1+2L_z)\delta_z<b_z$. Moreover, the segment joining $x'$ and $y'$ is contained in $B_{d-1}(0,a_z)$. Therefore, $\Gamma\subset Q_z$. Let us now check that we also have $\Gamma\subset\overline{\Omega}$. Indeed, the two vertical segments are contained in $\overline{\Omega}$ because $h\geq x_d\geq\varphi_z(x')$ and $h\geq y_d\geq\varphi_z(y')$. Furthermore, for every $\tau\in[0,1]$,
$$
\varphi_z\bigl((1-\tau)x'+\tau y'\bigr)
\leq\varphi_z(x')+L_z\tau|x'-y'|
\leq x_d+L_z|x'-y'|
\leq h.
$$
Thus, the horizontal segment $[P_2,P_3]$ is also contained in
$\overline{\Omega}$, and hence
$\Gamma\subset\overline{\Omega}\cap Q_z$. Setting
$C_z:=2(1+L_z)$, the length of $\Gamma$ satisfies
\begin{multline*}
|P_2-P_1|+|P_3-P_2|+|P_4-P_3|=(h-x_d)+|x'-y'|+(h-y_d)\\
=|x_d-y_d|+(1+2L_z)|x'-y'|
\leq C_z|x-y|.
\end{multline*}
Parametrizing $\Gamma$ proportionally to arclength on $[0,1]$ proves
the claim.

We now globalize this local property. By compactness of $\overline{\Omega}$, there exist $z_1,\hdots,z_N\in\overline{\Omega}$ such that $\overline{\Omega}\subset\bigcup_{i=1}^{N}\mathcal{V}_{z_i,\delta_{z_i}}$. Set $C_*:=\max_{1\leq i\leq N}C_{z_i}$. Since the sets $\mathcal{V}_{z_i,\delta_{z_i}}$ are relatively open in $\overline{\Omega}$, the Lebesgue number lemma yields $\rho>0$ such that every subset of $\overline{\Omega}$ of diameter less than $\rho$ is contained in one of these sets. In particular, if $x,y\in\overline{\Omega}$ satisfy $|x-y|<\rho$, then they can be joined in $\overline{\Omega}$ by a rectifiable curve of length at most $C_*|x-y|$. Consider the intersection graph of this finite covering: its vertices are the indices $1,\hdots,N$, and two vertices $i$ and $j$ are joined whenever $\mathcal{V}_{z_i,\delta_{z_i}}\cap\mathcal{V}_{z_j,\delta_{z_j}}\neq\varnothing$. This graph is connected. Indeed, otherwise its vertices could be partitioned into two nonempty families $I$ and $J$ with no edge between them. Then $\overline{\Omega}=\left(\bigcup_{i\in I}\mathcal{V}_{z_i,\delta_{z_i}}\right)
\cup\left(\bigcup_{j\in J}\mathcal{V}_{z_j,\delta_{z_j}}\right)$ would be a decomposition of $\overline{\Omega}$ into two disjoint,
nonempty, relatively open sets, contradicting the connectedness of $\overline{\Omega}$.

Let $x,y\in\overline{\Omega}$. Choose $\mathcal{V}_{z_{i_0},\delta_{z_{i_0}}}$ containing $x$ and $\mathcal{V}_{z_{i_m},\delta_{z_{i_m}}}$ containing $y$, and let $i_0,\hdots,i_m$ ($m\leq N-1$) be a simple path in the intersection graph joining these two vertices. For every $j=1,\hdots,m$, choose $q_j\in\mathcal{V}_{z_{i_{j-1}},\delta_{z_{i_{j-1}}}}\cap\mathcal{V}_{z_{i_j},\delta_{z_{i_j}}}$, and set $q_0:=x$ and $q_{m+1}:=y$. Then $q_j$, $q_{j+1}\in\mathcal{V}_{z_{i_j},\delta_{z_{i_j}}}$ for all $j=0,\hdots,m$. Applying the claim to each consecutive pair and concatenating the resulting curves, we obtain a rectifiable curve $\Gamma\subset\overline{\Omega}$ joining $x$ to $y$ with $\operatorname{length}(\Gamma)\leq \sum_{j=0}^{m}C_{z_{i_j}}|q_{j+1}-q_j|\leq NC_*\operatorname{diam}(\overline{\Omega})$. If $|x-y|<\rho$, we use the local estimate obtained above. If $|x-y|\geq\rho$, the preceding estimate gives $\operatorname{length}(\Gamma)
\leq\left(NC_*\operatorname{diam}(\overline{\Omega})/\rho\right)|x-y|$. Consequently, taking $C_\Omega:=\max\left\{C_*, NC_*\operatorname{diam}(\overline{\Omega})/\rho\right\}$ and parametrizing the connecting curve proportionally to arclength on $[0,1]$, we deduce that $\overline{\Omega}$ is $C_\Omega$-quasiconvex.
\end{proof}

We next consider domains with uniformly prox-regular closures. Let $C\subset\RR^d$ be nonempty and closed, and denote by
$P_C(z):=\operatorname*{argmin}_{w\in C}|z-w|$ the metric projection onto $C$, which may in general be set-valued. Set $\dist(z,C):=\inf_{w\in C}|z-w|$. Given $r>0$, the set $C$ is said to be \emph{uniformly $r$-prox-regular} if $P_C(z)$ consists of a single point whenever $\dist(z,C)<r$.  If $C$ is uniformly $r$-prox-regular, then, for every $s\in(0,r)$, the projection $P_C$ is Lipschitz continuous on $U_s(C):=\bigl\{z\in\RR^d:\dist(z,C)<s\bigr\}$ and satisfies
\begin{equation}
|P_C(z_1)-P_C(z_2)|\leq\frac{r}{r-s}|z_1-z_2|.
\label{eq:local_Lipschitz_property_projection}
\end{equation}
We refer to~\cite{PoliquinRockafellarThibault2000} for these projection properties and equivalent characterizations of
prox-regularity. Let us point out that this class of sets has been used to model time-dependent state constraints in optimal control theory via controlled {\it sweeping processes} (see~\cite{MR4485991,MR4788729} and the references therein).

\begin{lemma}
\label{prop:prox-local}
Suppose that $\Omega\subset\mathbb{R}^{d}$ is nonempty, open, bounded, connected, and there exists $r>0$ such that $\overline{\Omega}$ is uniformly $r$-prox-regular.  Then $\overline{\Omega}$ is $C_{\Omega}$-quasiconvex for some $C_{\Omega}>0$, i.e. Assumption {\bf(H)}{\rm(i)} holds.
\end{lemma}
\begin{proof} As in the proof of Lemma~\ref{lem:Lipschitz_is_quasiconvex}, we first show a local property. Namely, for every $x$, $y\in\ov\Omega$ such that $|x-y|<r$, there exists a rectifiable curve $\gamma\colon[0,1]\to\ov\Omega$ such that $\gamma(0)=x$, $\gamma(1)=y$, and $\operatorname{length}(\gamma)\leq 2|x-y|$. Indeed, consider the segment $[0,1]\ni t\mapsto z(t):=(1-t)x+ty\in\RR^{d}$. Since $x,y\in\ov\Omega$,
$$
\dist(z(t),\ov\Omega)
\leq\min\bigl\{|z(t)-x|,|z(t)-y|\bigr\}
\leq\frac{|x-y|}{2}<\frac r2.
$$
Consequently, the curve $[0,1]\ni t\mapsto \gamma(t):=P_{\ov\Omega}(z(t))\in\ov\Omega$ is well defined and joins $x$ to $y$. Estimate~\eqref{eq:local_Lipschitz_property_projection} on $U_{r/2}(\ov\Omega)$ then yields
$$
|\gamma(t)-\gamma(s)|
\leq2|z(t)-z(s)|
=2|x-y||t-s|.
$$
Therefore $\|\dot\gamma\|_{L^\infty(0,1)}\leq2|x-y|$ and, hence, $\operatorname{length}(\gamma)\leq 2|x-y|$. Arguing as in the second part of the proof of Lemma~\ref{lem:Lipschitz_is_quasiconvex} then shows that $\overline{\Omega}$ is $C_{\Omega}$-quasiconvex for some $C_{\Omega}>0$.
\end{proof}

Every bounded convex domain has a Lipschitz boundary, and its closure is uniformly $r$-prox-regular for every $r>0$. Let us provide some additional examples on the previously discussed notions.
\begin{example}
\label{ex:examples_of_domains}
Fix $\alpha\in(0,+\infty)$.
\begin{enumerate}[{\rm(i)}]
\item Define
$$
\Omega_\alpha:=\bigl\{(s,t)\in\RR^2:0<s<1,\ |t|<s^\alpha\bigr\}.
$$
The set $\Omega_\alpha$ is nonempty, open, bounded, and connected. In addition, $\ov\Omega_\alpha$ is quasiconvex: let $(s,t),(s',t')\in\ov\Omega_\alpha$ with $s\le s'$. Join $(s,t)$ horizontally to $(s',t)$ and then vertically to $(s',t')$. Both segments stay in $\ov\Omega_\alpha$, and their total length is at most $\sqrt2|(s,t)-(s',t')|$. Moreover:
\begin{enumerate}[{\rm(a)}]
\item If $\alpha\in (0,1]$, the set $\Omega_{\alpha}$ is convex and hence has a Lipschitz boundary and $\ov\Omega_{\alpha}$ is uniformly $r$-prox-regular for all $r>0$.
\item If $\alpha\in(1,2)$, the set $\Omega_{\alpha}$ does not have a Lipschitz boundary and $\ov\Omega_{\alpha}$ is not uniformly prox-regular.
\item If $\alpha\in[2,\infty)$, the set $\Omega_{\alpha}$ does not have a Lipschitz boundary and $\ov\Omega_{\alpha}$ is uniformly $\frac{1}{\alpha(\alpha-1)}$-prox-regular.
\end{enumerate}
\item Define $\V_{\alpha}:=(-1,1)^2\setminus\ov\Omega_\alpha$. The set $\V_{\alpha}$ is nonempty, open, bounded, and connected. Moreover:
\begin{enumerate}[{\rm(a)}]
\item If $\alpha\in (0,1/2]$, the set $\V_{\alpha}$ has a Lipschitz boundary and $\overline{\V}_{\alpha}$ is uniformly $\frac{\alpha^2}{1-\alpha}$-prox-regular.
\item If $\alpha\in (1/2,1]$, the set $\V_{\alpha}$ has a Lipschitz boundary and $\overline{\V}_{\alpha}$ is not uniformly prox-regular.
\item If $\alpha\in (1,+\infty)$, neither $\V_{\alpha}$ nor its closure is quasiconvex. Indeed, for $s>0$ small enough, the points $(s,2s^\alpha)$ and $(s,-2s^\alpha)$ belong to $\V_{\alpha}$. Any curve in $\overline{\V}_{\alpha}$ joining them must reach the half-line $\{(u,0):u\leq0\}$ and has length at least $2s$, while the distance between the endpoints is $4s^\alpha$.
\end{enumerate}
\end{enumerate}
\end{example}

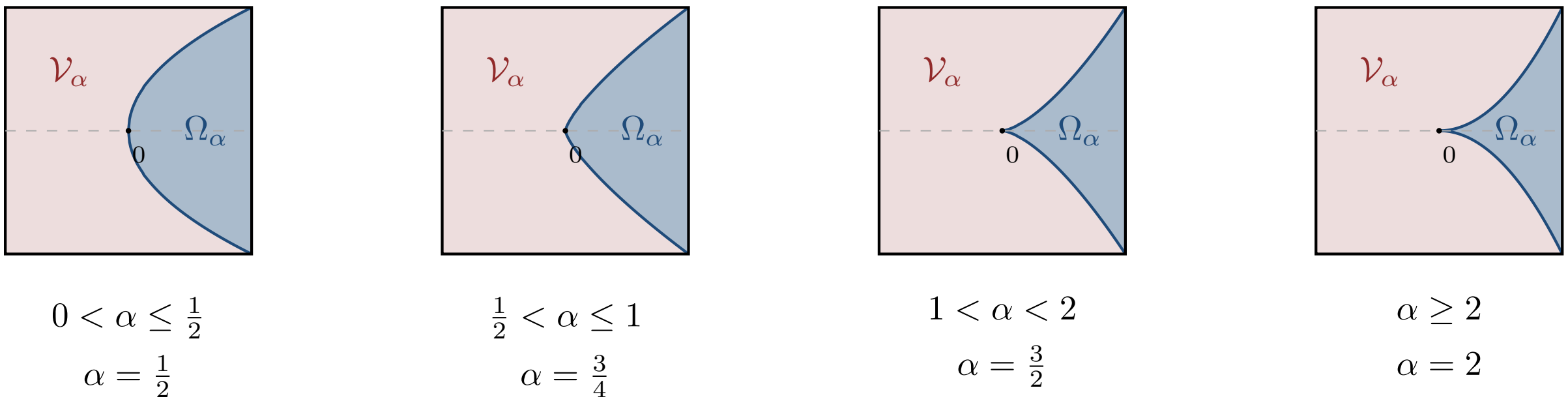
\begin{figure}[ht]
\centering
\newcommand{\powercusppanel}[3]{%
\begin{tikzpicture}[x=1.25cm,y=1.25cm]
  \path[use as bounding box] (-1.08,-1.95) rectangle (1.08,1.08);
  \fill[deepred!16] (-1,-1) rectangle (1,1);
  \fill[deepblue!38]
  plot[domain=0:1,samples=120] (\x,{pow(\x,#1)})
  -- plot[domain=1:0,samples=120] (\x,{-pow(\x,#1)}) -- cycle;
  \draw[deepblue,thick]
  plot[domain=0:1,samples=120] (\x,{pow(\x,#1)});
  \draw[deepblue,thick]
  plot[domain=0:1,samples=120] (\x,{-pow(\x,#1)});
  \draw[black,thick] (-1,-1) rectangle (1,1);
  \draw[gray!65,dashed] (-1,0)--(1,0);
  \fill[black] (0,0) circle (0.8pt);
  \node[black,below,xshift=3pt,yshift=-1pt] at (0,0) {\scriptsize $0$};
  \node[deepblue] at (0.63,0) {$\Omega_\alpha$};
  \node[deepred] at (-0.48,0.48) {$\mathcal V_\alpha$};
  \node[align=center,anchor=north] at (0,-1.25) {#2\\[4pt]#3};
\end{tikzpicture}}
\powercusppanel{0.5}{$0<\alpha\leq\frac12$}{$\alpha=\frac12$}
\hfill
\powercusppanel{0.75}{$\frac12<\alpha\leq1$}{$\alpha=\frac34$}
\hfill
\powercusppanel{1.5}{$1<\alpha<2$}{$\alpha=\frac32$}
\hfill
\powercusppanel{2}{$\alpha\geq2$}{$\alpha=2$}
\caption{The power cusp $\Omega_\alpha$ and its complementary domain $\mathcal V_\alpha$ in the four regimes determined by the thresholds
$\alpha=1/2$, $\alpha=1$, and $\alpha=2$. The displayed exponents are representative values for the corresponding ranges.}
\label{fig:power-cusp-complements}
\end{figure}
\begin{remark}
The compactness and variational convergence arguments in this work can also be extended to the more general case where in {\bf(H)}{\rm(i)} one replaces the quasiconvexity assumption by  the existence of a modulus of continuity $\omega_{\Omega}\colon[0,+\infty)\to [0,+\infty)$, nondecreasing and continuous at $0$, with $\omega_{\Omega}(0)=0$, such that for every $x$, $y\in\ov\Omega$ there exists a rectifiable curve $\gamma\colon[0,1]\to\overline{\Omega}$ satisfying
$\gamma(0)=x$, $\gamma(1)=y$, and
\begin{equation}
    \operatorname{length}(\gamma)\leq \omega_{\Omega}(|x-y|).
\label{eq:quasiconvex_inequality_extension}
\end{equation}
In particular, this implies that the intrinsic distance $d_{\ov\Omega}$ in $\ov\Omega$, defined in~\eqref{eq:intrinsic_distance}, is uniformly continuous. One can check that this assumption holds, for instance, for the closure of $\V_{\alpha}$ in Example~\ref{ex:examples_of_domains}, with $\alpha>1$, by taking $\omega_{\Omega}(t)=c t^{\frac{1}{\alpha}}$ for a well-chosen $c>0$. However, since the class of quasiconvex sets is already rather general and also well-studied in the literature, we have chosen to present our results in the quasiconvex framework.
\label{rem:assumption_extension}
\end{remark}

Regarding Assumption {\bf(H)}{\rm(ii)} on the velocity set $A$, suppose, for simplicity, that $\Omega$ has a smooth boundary and denote by $\nu(x)$ the unit outward normal at $x\in\partial\Omega$. A standard inward-pointing condition for state-constrained problems (see~\cite{Soner1986I}) is
\begin{equation}
(\forall\,x\in\partial\Omega)(\exists\,a\in A)\quad a\cdot\nu(x)<0.
\label{eq:soner_condition}
\end{equation}
The next result relates this condition to the requirement $0\in\operatorname{int}(A)$ in {\bf(H)}{\rm(ii)}.
\begin{lemma}
\label{lem:prox_regular_is_quasi_convex}
Let $\Omega\subset\RR^{d}$ be nonempty, bounded, open, and suppose that $\partial\Omega$ is of class $C^{1}$. In addition, let $A\subset\RR^{d}$ be nonempty, convex, and compact and such that~\eqref{eq:soner_condition} holds. Then $0\in\operatorname{int}(A)$.
\end{lemma}
\begin{proof}
Suppose, by contradiction, that $0\notin\operatorname{int}(A)$. Since $A$ is closed and convex, the separation theorem yields $p\in\RR^{d}\setminus\{0\}$ such that
\begin{equation}
 p\cdot a\geq0\qquad\text{for all }a\in A.
 \label{eq:separation}
\end{equation}
Since $\ov\Omega$ is compact, there exists $x_p\in \ov\Omega$ such that
\begin{equation}
 p\cdot x_p=\max_{x\in \ov\Omega}\:p\cdot x.
 \label{eq:maximizer}
\end{equation}
Necessarily, $x_p\in\partial\Omega$. Indeed, if $x_p\in\Omega$, then $x_p+\varepsilon p/|p|\in\Omega$ for every sufficiently small
$\varepsilon>0$, contradicting \eqref{eq:maximizer}. Moreover, the hyperplane $\left\{x\in\RR^{d}\,|\, p\cdot x=p\cdot x_p\right\}$ supports $\ov\Omega$ at $x_p$ and, hence, it follows that $p=|p|\nu(x_p)$. By~\eqref{eq:soner_condition}, there exists $a_p\in A$ such that $p\cdot a_p=|p|\nu(x_p)\cdot a_p<0$, which contradicts \eqref{eq:separation}.
\end{proof}

\section{Numerical approximation of the constrained calculus of variations problem}
\label{sec:control_approximation}
In this section, we fix $m\in C([0,T];\P(\ov\Omega))$ and introduce a fully discrete approximation of the
state-constrained calculus of variations problem with value function given by $v^{m}$, defined in~\eqref{eq:continuous-value-function}. We first establish uniform
regularity estimates for the discrete value functions and then prove their convergence to $v^m$. We also study the convergence of the associated optimal discrete trajectories.

Since $m$ is fixed, we omit it from the notation and write
\begin{equation}
\ell(t,x,a):=\ell(t,x,a,m(t)),\qquad g(x):=g(x,m(T)),\qquad v:=v^m.
\label{eq:reduced_costs_ell_g}
\end{equation}
The admissible trajectories and the continuous value function are those defined in~\eqref{eq:continuous_admissible_curves} and~\eqref{eq:continuous-value-function}, respectively. We set
$$
J_{t,x}(\gamma):=J_{t,m}(\gamma)\quad\text{for all }\gamma\in\Gamma_{t,x}.
$$
By uniform continuity of $m$, the reduced running cost is uniformly continuous. We keep the notation $\omega_\ell$ for the modulus introduced in~\eqref{eq:ell-continuity} enlarged, if necessary, to account for the time dependence of $m$.

For $n\in\NN^*$, we consider a time step $\Delta t_n=\frac{T}{n}$, grid times $t_k:=k\Delta t_n$ for $k=0,\hdots,n$, a space discretization parameter $\Delta x_n\in (0,\Delta t_n]$, with $\Delta x_n/\Delta t_n \to 0$, and a finite set $X_n\subset \overline{\Omega}$ satisfying:

\begin{equation}
(\forall \; y\in \overline{\Omega})(\exists \; x\in X_n) \quad |y-x|\le\Delta x_n.
\label{eq:3.5}
\end{equation}
Since $\Delta x_n/\Delta t_n\to0$, by omitting finitely many indices we may and will suppose that
\begin{equation}
2\frac{\Delta x_n}{\Delta t_n}\leq\frac{\delta_A}{4}
\quad\text{for all }n\in\NN^*.
\label{eq:mesh-interior-control}
\end{equation}

\noindent
For every point $x\in X_n $, we consider the set of its admissible {\it successors}
\begin{equation}
\label{eq:3.6}
\SS^n(x) = \left\{y \in X_n \, \Big|\, \frac{y-x}{\Delta t_n}\in A\right\}.
\end{equation}
Given $k=0,\hdots,n$ and $x\in X_n$, the set of admissible curves of the discretized problem is defined by
\begin{equation}
\Gamma_{k, x}^n = \lbrace \gamma = (\gamma_k , \gamma_{k+1}, \cdots, \gamma_n)\,|\, \gamma_k = x, \; \gamma_{i+1} \in \SS^n(\gamma_i) \; \text{for all } \; i=k,\hdots, n-1 \rbrace.
    \label{eq:3.7}
\end{equation}
For $k=n$, we use the convention $\Gamma_{n,x}^n=\{x\}$. Notice that, by~{\bf(H)}(ii), one has $x\in \SS^n(x)$. In particular, both $\SS^n(x)$ and $\Gamma_{k, x}^n$ are nonempty. Moreover, in view of~\eqref{eq:hipotesis_delta_A_r_A}, for every $\gamma\in \Gamma_{k, x}^n $ the following estimate holds
\begin{equation}
|\gamma_{j}-\gamma_{i}|\leq r_{A}|t_{j}-t_{i}|\quad\text{for all }i,\, j=k,\hdots, n.
\label{eq:lipschitz_gamma_discret}
\end{equation}
The discrete cost of $\gamma = (\gamma_k, \gamma_{k+1}, \cdots, \gamma_n) \in \Gamma_{k, x}^n$ is defined by:
$$
J^n_{k,x}(\gamma) = \Delta t_n \sum_{i=k}^{n-1} \ell\left(t_i, \gamma_i, \frac{\gamma_{i+1} - \gamma_i}{\Delta t_n}\right) + g(\gamma_n).
$$
We define the discrete value function $V_k^n\colon X_n \to \mathbb{R}$ as
\begin{equation}
V^n_k(x) = \displaystyle \min \lbrace J^n_{k,x}(\gamma) \mid \gamma \in \Gamma^n_{k, x}\rbrace
\label{eq:discrete_value_function}
\end{equation}
so that $V^n_{n}(x) = g(x)$ for all $x \in X_n$. Standard arguments show that $V^n_k$ satisfies a dynamic programming principle (DPP) of the form:
\begin{equation}
\label{eq:3.8}
\begin{cases}
V^n_k(x) = \displaystyle \min_{y \in \SS^n(x)}
\left\{ \Delta t_n  \ell\left(t_k, x, \frac{y-x}{\Delta t_n}\right)
+ V^n_{k+1}(y) \right\} & \text{for all } \; k=0,\hdots, n-1, \; x \in X_n, \\[3pt]
V^n_{n}(x) = g(x) & \text{for all } \; x \in X_n,
\end{cases}
\end{equation}
which can be seen as a fully discrete version of~\eqref{eq:continuous_DPP}.

\subsection{Regularity and convergence of the discretization}
We begin by showing that the discrete value functions are asymptotically equicontinuous on the discrete space-time grids, uniformly with respect to the discretization parameter: their oscillations are controlled by a common modulus of continuity, up to the vanishing mesh size $\Delta t_n$.
\begin{proposition}
\label{prop 3.1}
Suppose that~{\bf(H)} holds. Then there exists a modulus of continuity $\omega\colon[0,+\infty)\to[0,+\infty)$, nondecreasing, continuous, with $\omega(0)=0$,
independent of $n$ large enough and such that, for every $k_1,\,k_2\in\{0,\hdots,n\}$ and $x,\,y \in X_n$, one has
\begin{equation}
|V_{k_1}^n(x)-V_{k_2}^n(y)|\leq\omega(|x-y|+|t_{k_1}-t_{k_2}|+\Delta t_n).
\label{eq:prop_3_1}
\end{equation}
\end{proposition}
\begin{proof}
Let us first show that there exists a modulus of continuity $\omega_{1}\colon[0,+\infty)\to[0,+\infty)$, nondecreasing, continuous, with $\omega_{1}(0)=0$,
independent of $n$ and such that, for every $k\in\{0,\hdots,n\}$ and $x$, $y\in X_n$, one has
\begin{equation}
|V_k^n(x)-V^n_k(y)|\leq\omega_{1}(|x-y| + \Delta t_n).
\label{eq:prop_3_1_a}
\end{equation}
Fix $k\in\{0,\hdots,n\}$ and $x,\,y\in X_n$ with $x\neq y$. By {\bf(H)}(i) and Lemma~\ref{lem:quasi_convexity_Lipschitz_curve}, there exists $\gamma\in\operatorname{Lip}([0,1];\overline\Omega)$ such that $\gamma(0)=x$, $\gamma(1)=y$, and $\operatorname{Lip}(\gamma)\leq C_{\Omega}|x-y|$. Recalling $\delta_A$ from~\eqref{eq:hipotesis_delta_A_r_A}, set $N:=\left\lceil\frac{4C_{\Omega}|x-y|}{\delta_A\Delta t_n}\right\rceil$, $u_i:=i/N$ for all $i=0,\hdots,N$, and notice that
\begin{equation}
N\Delta t_n\leq\frac{4C_{\Omega}}{\delta_A}|x-y|+\Delta t_n.
\label{eq:connector-time}
\end{equation}
For $i=1,\hdots,N-1$,~\eqref{eq:3.5} yields the existence of $z_i\in X_n$ such that $|z_i-\gamma(u_i)|\leq\Delta x_n$. Set $z_0:=x$, $z_N:=y$. Then, for every $i=0,\hdots,N-1$, the definition of $N$ and \eqref{eq:mesh-interior-control} yield
$$
\left|\frac{z_{i+1}-z_i}{\Delta t_n}\right|\leq\left|\frac{\gamma(u_{i+1})-\gamma(u_{i})}{\Delta t_n}\right|+\left|\frac{z_{i+1}-\gamma(u_{i+1})}{\Delta t_n}\right|+\left|\frac{z_{i}-\gamma(u_{i})}{\Delta t_n}\right|\leq \frac{C_{\Omega}|x-y|}{N\Delta t_n}+2\frac{\Delta x_n}{\Delta t_n}\leq\frac{\delta_A}{4}+\frac{\delta_A}{4}=\frac{\delta_A}{2}.
$$
Therefore,
$$
\frac{z_{i+1}-z_i}{\Delta t_n}
\in B(0,\delta_A)\subset\operatorname{int}(A),
$$
and hence $z_{i+1}\in \SS^n(z_i)$. Thus, $(z_0,\hdots,z_N)$ is an admissible discrete curve connecting $x$ to $y$ using only discrete velocities in $\operatorname{int}(A)$. Let $\eta=(\eta_k,\hdots,\eta_n)$ be an optimal discrete curve for $V_k^n(y)$. We first suppose that $N\leq n-k$. Define $\bar\eta\in\Gamma_{k,x}^n$ by $\bar\eta_{k+i}:=z_i$ for $i=0,\hdots,N$ and $\bar\eta_i:=\eta_{i-N}$ for $i=k+N,\hdots,n$. It follows from the definition of $\bar\eta$,~\eqref{eq:ell-continuity}-\eqref{eq:cost-bounds}, \eqref{eq:lipschitz_gamma_discret}, and~\eqref{eq:connector-time} that
\begin{equation}
\begin{aligned}
V_k^n(x)-V_k^n(y)&\leq  J_{k,x}^{n}(\bar{\eta})-J_{k,y}^{n}(\eta)\\
&=\Delta t_{n}\sum_{i=k}^{k+N-1}\ell\left(t_i,z_{i-k},\frac{z_{i-k+1}-z_{i-k}}{\Delta t_n}\right)-\Delta t_{n}\sum_{i=n-N}^{n-1}\ell\left(t_i,\eta_i,\frac{\eta_{i+1}-\eta_{i}}{\Delta t_n}\right)
\\
&\quad +\Delta t_n\sum_{i=k+N}^{n-1}\ell\left(t_{i},\eta_{i-N},\frac{\eta_{i-N+1}-\eta_{i-N}}{\Delta t_n}\right)-\Delta t_{n}\sum_{i=k}^{n-N-1}\ell\left(t_i,\eta_i,\frac{\eta_{i+1}-\eta_{i}}{\Delta t_n}\right)\\
&\quad+g(\eta_{n-N})-g(\eta_n)\\[3pt]
&\leq 2M_{\ell}N\Delta t_n+T\omega_{\ell}(N\Delta t_n)+\omega_g(r_AN\Delta t_n)\\[3pt]
&\leq \tilde{\omega}(|x-y|+\Delta t_n),
\end{aligned}
\label{eq:lips_uno}
\end{equation}
for a modulus of continuity $\tilde{\omega}$ independent of $n$. Suppose now that $N>n-k$. In this case, we use the admissible curve $(z_0,\hdots,z_{n-k})$ starting from $x$. Since
$$
V_k^n(x)\leq J_{k,x}^{n}((z_0,\hdots,z_{n-k}))\leq (n-k)\Delta t_n M_{\ell}+g(z_{n-k})\quad\text{and}\quad V_k^n(y)\geq-(n-k)\Delta t_n M_{\ell}+g(\eta_n),
$$
and
$$
|z_{n-k}-y|\leq|z_{n-k}-\gamma(u_{n-k})|+|\gamma(u_{n-k})-\gamma(1)|\leq\Delta x_n+C_{\Omega}|x-y|\quad\text{and}\quad |\eta_n-y|\leq (n-k)r_A\Delta t_n,
$$
it follows from~\eqref{eq:connector-time} and~\eqref{eq:mesh-interior-control} that
\begin{multline}
V_k^n(x)-V_k^n(y)
\leq2M_{\ell}(n-k)\Delta t_n
+\omega_g\big(\Delta x_n+C_{\Omega}|x-y|+r_A(n-k)\Delta t_n\big)\\
\leq 2M_{\ell}N\Delta t_n+\omega_g\left(\frac{\delta_{A}}{8}\Delta t_n+C_{\Omega}|x-y|+r_AN\Delta t_n\right)\leq \widehat{\omega}(|x-y|+\Delta t_n),
\label{eq:space-estimate-short-horizon}
\end{multline}
for a modulus of continuity $\widehat{\omega}$ independent of $n$. Setting $\omega_{1}=\max\{\tilde{\omega},\widehat{\omega}\}$ and interchanging $x$ and $y$ yields~\eqref{eq:prop_3_1_a}.

Let us now show the existence of a modulus of continuity $\omega_{2}\colon[0,+\infty)\to[0,+\infty)$, nondecreasing, continuous, with $\omega_{2}(0)=0$,
independent of $n$ and such that
\begin{equation}
|V_{k_1}^n(x)-V_{k_2}^n(x)|\leq\omega_2(|t_{k_1} - t_{k_2}|+ \Delta t_n)\quad\text{for all }k_{1},\,k_{2}=0,\hdots,n,\; x\in X_n.
\label{eq:prop_3_1_b}
\end{equation}
Let $x\in X_n$, $k_1$, $k_2\in\{0,\hdots,n\}$ and suppose, without loss of generality, that $k_1<k_2$. By keeping the state equal to $x$ between $k_{1}$ and $k_{2}$ and then following an optimal curve for $V_{k_2}^n(x)$,~\eqref{eq:discrete_value_function} and~\eqref{eq:cost-bounds} imply
\begin{equation}
V_{k_1}^n(x)-V_{k_2}^n(x)\leq M_{\ell}|t_{k_1}-t_{k_2}|.
\label{eq:prop_3_1_aux_1}
\end{equation}
Now let $\gamma$ be an optimal curve for $V_{k_{1}}^n(x)$. By~\eqref{eq:3.8}, we have
\begin{equation}
V_{k_2}^n(x)-V_{k_{1}}^n(x)\leq M_{\ell}|t_{k_1}-t_{k_2}|+|V_{k_2}^n(x)-V_{k_2}^n(\gamma_{k_2})|.
\label{eq:prop_3_1_aux_2}
\end{equation}
Since $\gamma_{k_2}\in X_n$, inequalities~\eqref{eq:prop_3_1_aux_1},~\eqref{eq:prop_3_1_aux_2}, and~\eqref{eq:prop_3_1_a} imply
$$
|V_{k_1}^n(x) - V_{k_2}^n(x)| \leq  M_{\ell} |t_{k_1} - t_{k_2}| + \omega_{1}(|\gamma_{k_2} - x| + \Delta t_n) \leq M_{\ell} |t_{k_1} -t_{k_2}| + \omega_1(r_A |t_{k_1} -t_{k_2}| + \Delta t_n),
$$
which shows~\eqref{eq:prop_3_1_b}.

Finally,~\eqref{eq:prop_3_1} follows from~\eqref{eq:prop_3_1_a},~\eqref{eq:prop_3_1_b}, and the triangle inequality.
\end{proof}
Having established uniform regularity estimates for the discrete value functions, we now prove the main convergence result of this section. It gives
both the uniform convergence of the discrete value functions to the continuous one and the subsequential convergence of the associated optimal trajectories.

\begin{theorem}
Assume that {\bf(H)} holds. Then the following assertions hold.

\begin{enumerate}[{\rm(i)}]
\item {\rm(Uniform convergence of the discrete value functions)} As $n\to\infty$ one has
\begin{equation}
\max_{0\leq k\leq n}\ \max_{y\in X_n}\left|V_k^n(y)-v(t_k,y)\right|\to 0.
\label{eq:uniform_grid_convergence}
\end{equation}
\item {\rm(Subsequential convergence of optimal discrete trajectories)} Let $k_n\in\{0,\hdots,n\}$ and $x_n\in X_n$ be such that $(t_{k_n},x_n)\to (t,x)\in [0,T]\times\ov\Omega$. For every $n$, let $\gamma^n=(\gamma_{k_n}^n,\hdots,\gamma_n^n)\in\Gamma_{k_n,x_n}^n$ be an optimal discrete trajectory, and let $\widetilde\gamma^n$ be its
piecewise affine interpolation on $[t_{k_n},T]$. We regard $\widetilde\gamma^n$ as a curve defined on $[t,T]$ by extending it constantly on $[t,t_{k_n}]$ when $t_{k_n}>t$, and by restricting it to $[t,T]$ when $t_{k_n}<t$.

Then there exist a subsequence $n_j\to\infty$ and an optimal trajectory $\gamma^\star\in\Gamma_{t,x}$ for \eqref{eq:continuous-value-function} such that
$$
\widetilde\gamma^{n_j}\to\gamma^\star\quad\text{uniformly on }[t,T]\quad\text{and}\quad \dot{\widetilde\gamma}^{n_j}\rightharpoonup^*\dot\gamma^\star\quad\text{in }L^\infty([t,T];\RR^d).
$$

\end{enumerate}
\label{teo 3.1}
\end{theorem}
\begin{proof}
{\rm(i)} Fix $(t,x)\in[0,T]\times\ov\Omega$ and let $k_n\in\{0,\hdots,n\}$ and $x_n\in X_n$ be such that $(t_{k_n},x_n)\to (t,x)$. If $t=T$, then $|V_{k_n}^n(x_n)-g(x)|\leq M_\ell(T-t_{k_n})+\omega_g(|x_n-x|+r_A(T-t_{k_n}))$ by~\eqref{eq:lipschitz_gamma_discret}. Thus $V_{k_n}^n(x_n)\to v(T,x)$, and we may suppose that $t<T$ in Steps 1 and 2.
\medskip\\
{\it Step 1}. Let us first show that
\begin{equation}
v(t,x)\leq \liminf_{n\to\infty}V_{k_n}^n(x_n).
\label{eq:liminf_inequality}
\end{equation}
Choose a subsequence $n_j\to\infty$ such that $V_{k_{n_j}}^{n_j}(x_{n_j})\to\liminf_{n\to\infty}V_{k_n}^n(x_n)$. For every $j$, let $\gamma^j
=(\gamma_{k_{n_j}}^j,\hdots,\gamma_{n_j}^j)\in\Gamma_{k_{n_j},x_{n_j}}^{n_j}$ be an optimal discrete curve. For $s\in[t_l,t_{l+1})$, with $l=k_{n_j},\hdots,n_j-1$, set $\tau^j(s):=t_l$, $\overline\gamma^j(s):=\gamma_l^j$, and $a^j(s):=\frac{\gamma_{l+1}^j-\gamma_l^j}{\Delta t_{n_j}}$. At $s=T$, we set $\tau^j(T):=T$, $\overline\gamma^j(T):=\gamma_{n_j}^j$, and $a^j(T):=0$. Thus, $\overline\gamma^j(s)\in\ov\Omega$, $a^j(s)\in A$ for a.e. $s\in[t_{k_{n_j}},T]$, and
\begin{equation}
V_{k_{n_j}}^{n_j}(x_{n_j})=\int_{t_{k_{n_j}}}^T\ell\bigl(\tau^j(s),\overline\gamma^j(s),a^j(s)\bigr)\dd s+g(\overline\gamma^j(T)).
\label{eq:discrete-cost-interpolants}
\end{equation}
Let $\widetilde\gamma^j$ be the piecewise affine interpolation of the discrete curve $\gamma^j$. Then $\dot{\widetilde\gamma}^j(s)=a^j(s)\in A$ for a.e. $s\in[t_{k_{n_j}},T]$. We now define the interpolants $\tau^j$, $\overline\gamma^j$, $a^j$, and $\widetilde\gamma^j$ on the common interval $[t,T]$. If $t_{k_{n_j}}>t$, we extend them to $[t,t_{k_{n_j}})$ by setting $\overline\gamma^j(s)=\widetilde\gamma^j(s):=x_{n_j}$, $a^j(s):=0$, and $\tau^j(s):=t_{k_{n_j}}$. If $t_{k_{n_j}}<t$, we restrict all the interpolants to $[t,T]$. It follows from~\eqref{eq:discrete-cost-interpolants} and~\eqref{eq:cost-bounds} that
\begin{equation}
V_{k_{n_j}}^{n_j}(x_{n_j})=\int_t^T\ell\bigl(\tau^j(s),\overline\gamma^j(s),a^j(s)\bigr)\dd s+g(\overline\gamma^j(T))+O\left(M_{\ell}|t_{k_{n_j}}-t|\right).
\label{eq:discrete-cost-common-interval}
\end{equation}

Since the curves $\widetilde\gamma^j$ are $r_A$-Lipschitz, by the Arzel\`a--Ascoli theorem and the weak$^*$ sequential compactness of bounded closed balls of $L^\infty$, up to some subsequence, there exists $\gamma\in W^{1,\infty}([t,T];\RR^d)$ such that
\begin{equation}
\widetilde\gamma^j\to\gamma\quad\text{uniformly on }[t,T]\quad\text{and}\quad a^j\rightharpoonup^*\dot\gamma\quad\text{in }L^\infty([t,T];\RR^d).
\label{eq:proof_3_1_convergences}
\end{equation}
Since $\|\widetilde\gamma^j-\overline\gamma^j\|_\infty\leq r_A\Delta t_{n_j}$, we deduce that $\overline\gamma^j\to\gamma$ uniformly on $[t,T]$. For every $j$ and $s\in [t,T]$ we have $\overline\gamma^j(s)\in\ov\Omega$ and, since $\ov\Omega$ is closed, we have $\gamma(s)\in\ov\Omega$. Furthermore, $|\widetilde\gamma^j(t)-x|\leq r_A|t_{k_{n_j}}-t|+|x_{n_j}-x|\to 0$, and therefore $\gamma(t)=x$. Since $A$ is convex and closed, the set of $A$-valued functions in
$L^\infty([t,T];\RR^d)$ is weakly$^*$ closed, from which we deduce $\dot\gamma(s)\in A$ for a.e. $s\in[t,T]$, and hence $\gamma\in\Gamma_{t,x}$. We also have
$$
\|\tau^j-\operatorname{id}\|_\infty\leq\Delta t_{n_j}+|t_{k_{n_j}}-t|\to 0,
$$
and hence, by~\eqref{eq:ell-continuity} and~\eqref{eq:proof_3_1_convergences},
$$
\int_t^T\left|\ell\bigl(\tau^j(s),\overline\gamma^j(s),a^j(s)\bigr)-\ell\bigl(s,\gamma(s),a^j(s)\bigr)\right|\dd s\leq
T\omega_{\ell}\left(\|\tau^j-\operatorname{id}\|_\infty+\|\overline\gamma^j-\gamma\|_\infty\right)\to 0.
$$
The convexity of $\ell$ with respect to $a$, assumed in {\bf(H)}{\rm(iii)}, and the weak$^*$ convergence of $a^j$ imply
$$
\int_t^T
\ell\bigl(s,\gamma(s),\dot\gamma(s)\bigr)\dd s
\leq
\liminf_{j\to\infty}
\int_t^T
\ell\bigl(s,\gamma(s),a^j(s)\bigr)\dd s.
$$
Moreover, $\overline\gamma^j(T)\to \gamma(T)$. In turn, the continuity of $g$ and
\eqref{eq:discrete-cost-common-interval} imply
$$
\int_t^T\ell\bigl(s,\gamma(s),\dot\gamma(s)\bigr)\dd s+g(\gamma(T))\leq\liminf_{j\to\infty}V_{k_{n_j}}^{n_j}(x_{n_j})=\liminf_{n\to\infty}
V_{k_n}^n(x_n).
$$
Since $\gamma\in\Gamma_{t,x}$, this shows~\eqref{eq:liminf_inequality}.
\medskip\\
{\it Step 2}.  Let us show that
\begin{equation}
\limsup_{n\to\infty}V_{k_n}^n(x_n)\leq v(t,x).
\label{eq:limsup_inequality}
\end{equation}
Let
$\gamma^\star\in\Gamma_{t,x}$ be an optimal trajectory for
\eqref{eq:continuous-value-function}, set $\widehat k_n:=\left\lceil t/\Delta t_n\right\rceil$, and choose $\theta_n\in(0,1)$ such that $\theta_n\to 0$ and $2\Delta x_n/\Delta t_n<\theta_n\delta_A$. Define the modified trajectory $[t,T]\ni s\mapsto \gamma^{\star,\theta_n}(s):=\gamma^\star\bigl(
t+(1-\theta_n)(s-t)\bigr)\in\RR^{d}$. Note that $\gamma^{\star,\theta_n}(s)\in\overline\Omega$ for all $s\in [t,T]$ and, setting $\lambda_{n}=1-\theta_n\in (0,1)$,
\begin{equation}
\dot\gamma^{\star,\theta_n}(s)=\lambda_n\dot\gamma^\star\bigl(t+\lambda_{n}(s-t)\bigr)\in \lambda_{n}A\quad\text{for a.e. }s\in [t,T].
\label{derivative:slowest_trajectory}
\end{equation}
In particular, $\gamma^{\star,\theta_n}\in\Gamma_{t,x}$. For every $i=\widehat k_n,\hdots,n$, choose $\widehat x_i^n\in X_n$ such that $\left|\widehat x_i^n-\gamma^{\star,\theta_n}(t_i)\right|\leq\Delta x_n$. For $i=\widehat k_n,\hdots,n-1$, set
$$
a_i^n
:=\frac{\gamma^{\star,\theta_n}(t_{i+1})-\gamma^{\star,\theta_n}(t_{i})}{\Delta t_n}=\frac{1}{\Delta t_n}
\int_{t_i}^{t_{i+1}}
\dot\gamma^{\star,\theta_n}(s)\dd s\quad\text{and}\quad \widehat{a}_i^n
:=
\frac{\widehat x_{i+1}^n-\widehat x_i^n}{\Delta t_n}.
$$
In turn, since $\lambda_n A$ is convex and closed,~\eqref{derivative:slowest_trajectory} implies that $a_i^n\in\lambda_n A$. Using that $|\widehat{a}_i^n-a_i^n|\leq 2\Delta x_n/\Delta t_n<\theta_n\delta_A$, it follows from~\eqref{eq:interior-control-buffer} that $\widehat{a}_i^n\in\operatorname{int}(A)$. In particular, $(\widehat x_{\widehat k_n}^n,\hdots,\widehat x_n^n)\in\Gamma_{\widehat k_n,\widehat x_{\widehat k_n}^n}^n$ and, hence,
\begin{equation}
V_{\widehat k_n}^n(\widehat x_{\widehat k_n}^n)
\leq
\Delta t_n
\sum_{i=\widehat k_n}^{n-1}
\ell(t_i,\widehat x_i^n,\widehat{a}_i^n)
+
g(\widehat x_n^n).
\label{eq:recovery-discrete-cost}
\end{equation}
 Since $\ell$ is convex with respect to the velocity, Jensen's inequality gives
$$
\ell(t_i,\widehat x^n_i,a^n_i)\le \frac{1}{\Delta t_n}\int_{t_i}^{t_{i+1}}\ell\big(t_i,\widehat x^n_i,\dot\gamma^{\star,\theta_n}(s)\big)\,\mathrm{d}s .
$$
Combining this inequality with~\eqref{eq:ell-continuity} and~\eqref{eq:cost-bounds}, and using $|\widehat x_i^n-\gamma^{\star,\theta_n}(s)|\leq\Delta x_n+r_A\Delta t_n$ for $s\in[t_i,t_{i+1}]$, $|\widehat a_i^n-a_i^n|\leq2\Delta x_n/\Delta t_n$, and $0\leq t_{\widehat k_n}-t\leq\Delta t_n$, we obtain
\begin{multline}
\Delta t_n\sum_{i=\widehat k_n}^{n-1}\ell(t_i,\widehat x_i^n,\widehat{a}_i^n)\leq\int_{t_{\widehat k_n}}^T\ell\bigl(s,\gamma^{\star,\theta_n}(s),\dot\gamma^{\star,\theta_n}(s)\bigr)\dd s+T\left(\omega_{\ell}\left(2\Delta x_n/\Delta t_n\right)+\omega_{\ell}\bigl(\Delta x_n+(1+r_A)\Delta t_n\bigr)\right)\\
\leq \int_t^T\ell\bigl(s,\gamma^{\star,\theta_n}(s),\dot\gamma^{\star,\theta_n}(s)\bigr)\dd s+M_\ell\Delta t_n+ T\left(\omega_{\ell}\left(2\Delta x_n/\Delta t_n\right)+\omega_{\ell}\bigl(\Delta x_n+(1+r_A)\Delta t_n\bigr)\right).
\label{eq:proof_3_1_step_2_ell}
\end{multline}
We next pass to the limit in the cost of the modified trajectory $\gamma^{\star,\theta_n}$. First, $\|\gamma^{\star,\theta_n}-\gamma^\star\|_\infty\leq r_A\theta_n(T-t)
\to 0$. Let $h\in C([t,T];\RR^d)$. A change of variables gives $\left\|\lambda_n(\dot\gamma^\star-h)\bigl(t+\lambda_n(\cdot-t)\bigr)\right\|_{L^1}\leq\|\dot\gamma^\star-h\|_{L^1}$ and, hence, by the triangle inequality,
$$
\left\|\lambda_n\dot\gamma^\star\bigl(t+\lambda_n(\cdot-t)\bigr)-\dot\gamma^\star\right\|_{L^1}\leq 2\|\dot\gamma^\star-h\|_{L^1}+\left\|
\lambda_nh\bigl(t+\lambda_n(\cdot-t)\bigr)-h\right\|_{L^1}.
$$
Since $\lambda_n\to 1$, the last term above tends to zero by the uniform continuity of $h$, whereas the first term can be made arbitrarily small by the density of $C([t,T];\RR^d)$ in $L^1([t,T];\RR^d)$. Hence, $\dot\gamma^{\star,\theta_n}\to\dot\gamma^\star$ in $L^1([t,T];\RR^d)$. By the uniform convergence of the trajectories and the uniform continuity and boundedness of $\ell$, we deduce that $\ell\bigl(\cdot,
\gamma^{\star,\theta_n},\dot\gamma^{\star,\theta_n}\bigr)\to \ell\bigl(\cdot,\gamma^\star,\dot\gamma^\star\bigr)$ in $L^1([t,T])$. Moreover, $\left|\widehat x_n^n-
\gamma^{\star,\theta_n}(T)\right|\leq\Delta x_n$ and, hence, $g(\widehat x_n^n)\to g(\gamma^\star(T))$. Combining \eqref{eq:recovery-discrete-cost} and \eqref{eq:proof_3_1_step_2_ell}, we obtain
\begin{equation}
\limsup_{n\to\infty}V_{\widehat k_n}^n(\widehat x_{\widehat k_n}^n)\leq J_{t,x}(\gamma^\star)=v(t,x).
\label{eq:proof_3_1_limsup_ineq_part_sequence}
\end{equation}
Furthermore, since $|\widehat x_{\widehat k_n}^n-x|\leq |\widehat x_{\widehat k_n}^n-\gamma^{\star,\theta_n}(t_{\widehat k_n})|+|\gamma^{\star,\theta_n}(t_{\widehat k_n})-\gamma^{\star,\theta_n}(t)|\leq\Delta x_n+r_A\Delta t_n$, we deduce that $(t_{\widehat k_n},\widehat x_{\widehat k_n}^n)\to(t,x)$. Since Proposition~\ref{prop 3.1} implies that
$$
V_{k_n}^n(x_n)\leq V_{\widehat k_n}^n(\widehat x_{\widehat k_n}^n)+\omega\left(|x_n-\widehat x_{\widehat k_n}^n|+|t_{k_n}-t_{\widehat k_n}|+\Delta t_n\right),
$$
inequality~\eqref{eq:limsup_inequality} follows from~\eqref{eq:proof_3_1_limsup_ineq_part_sequence}.
\medskip\\
{\it Step 3.} Proof of~\eqref{eq:uniform_grid_convergence}. Note that combining~\eqref{eq:liminf_inequality} and~\eqref{eq:limsup_inequality}, one has
\begin{equation}
V_{k_n}^n(x_n)\to v(t,x)\quad\text{whenever}\quad (t_{k_n},x_n)\to(t,x).
\label{eq:sequential-value-convergence}
\end{equation} 

We next observe that $v$ is continuous. Indeed, fix $(t,x),(t',x')\in[0,T]\times\ov\Omega$. Choose $p_n,q_n\in\{0,\hdots,n\}$ and $z_n,w_n\in X_n$ such that
$$
\max\{|t_{p_n}-t|,|t_{q_n}-t'|\}\leq\Delta t_n\quad\text{and}\quad\max\{|z_n-x|,|w_n-x'|\}\leq\Delta x_n.
$$
By Proposition~\ref{prop 3.1} we have
$$
|V_{p_n}^n(z_n)-V_{q_n}^n(w_n)|\leq\omega\left(|z_n-w_n|+|t_{p_n}-t_{q_n}|+\Delta t_n\right).
$$
Passing to the limit and using \eqref{eq:sequential-value-convergence}, we obtain
\begin{equation}
|v(t,x)-v(t',x')|\leq \omega\left(|x-x'|+|t-t'|\right).
\label{eq:uniform_continuity_value_function}
\end{equation}
In particular, $v$ is continuous.

Suppose now, by contradiction, that~\eqref{eq:uniform_grid_convergence} does not hold. Then there exist $\varepsilon>0$ and sequences $n_j\to\infty$, $k_j\in\{0,\hdots,n_j\}$, and $y_j\in X_{n_j}$ such that
\begin{equation}
\left|V_{k_j}^{n_j}(y_j)-v(t_{k_j},y_j)\right|\geq\varepsilon\qquad\text{for every }j.
\label{eq:contradiction}
\end{equation}
Since $[0,T]\times\ov\Omega$ is compact, up to some subsequence, there exists $(t,x)\in[0,T]\times\ov\Omega$ such that $(t_{k_j},y_j)\to (t,x)$. Applying \eqref{eq:sequential-value-convergence} along this subsequence gives $V_{k_j}^{n_j}(y_j)\to v(t,x)$ and, by the continuity of $v$, $v(t_{k_j},y_j)\to v(t,x)$. Consequently, $|V_{k_j}^{n_j}(y_j)-v(t_{k_j},y_j)|\to 0$, which contradicts~\eqref{eq:contradiction}.
\medskip

{\rm(ii)} Let $k_n$, $x_n$, $\gamma^n$, and $\widetilde\gamma^n$ be as in the statement. Arguing as in Step 1 in the proof of {\rm(i)}, we deduce that, after extracting a subsequence $n_j\to\infty$, there exists $\gamma^\star\in\Gamma_{t,x}$ such that
\begin{equation}
\widetilde\gamma^{n_j}\to\gamma^{\star}\quad\text{uniformly on }[t,T],\qquad\dot{\widetilde\gamma}^{n_j}\rightharpoonup^*\dot\gamma^{\star}\quad\text{in }L^\infty([t,T];\RR^d),
\label{eq:proof_3_1_convergences_bis}
\end{equation}
and
$$
\int_t^T\ell\bigl(s,\gamma^\star(s),\dot\gamma^\star(s)\bigr)\dd s+g(\gamma^\star(T))\leq\liminf_{j\to\infty}V_{k_{n_j}}^{n_j}(x_{n_j}).
$$
By~\eqref{eq:sequential-value-convergence} and the admissibility of $\gamma^\star$, we obtain
$$
v(t,x)=\int_t^T\ell\bigl(s,\gamma^\star(s),\dot\gamma^\star(s)\bigr)\dd s+g(\gamma^\star(T)),
$$
i.e. $\gamma^\star$ is an optimal trajectory for \eqref{eq:continuous-value-function}.
\end{proof}

\begin{remark}
{\rm(i) (Continuity of the value function)}
The proof also establishes the continuity of $v$ on
$[0,T]\times\ov\Omega$
{\rm(}see~\eqref{eq:uniform_continuity_value_function}{\rm)}.
Moreover, if the running cost $\ell$
in~\eqref{eq:reduced_costs_ell_g} is Lipschitz continuous in
$(t,x)$, uniformly with respect to the admissible velocity,
and $g$ is Lipschitz continuous in $x$, then the modulus of
continuity in Proposition~\ref{prop 3.1} can be chosen linear.
By~\eqref{eq:uniform_continuity_value_function}, this implies
that $v$ is Lipschitz continuous.

{\rm(ii) (Convergence via viscosity solution methods)}
When the costs $\ell$ and $g$ do not depend on the measures,
Theorem~\ref{teo 3.1} provides a convergent approximation of
a state-constrained calculus of variations problem on a
domain with quasiconvex closure. On smoother domains where the constrained
HJB equation admits a comparison principle
{\rm(}see, e.g.,~\cite{CapuzzoDolcettaLions1990}{\rm)},
one may also establish~\eqref{eq:uniform_grid_convergence}
using the half-relaxed limits approach
of~\cite{MR1115933}, provided suitable consistency properties
hold at the constrained boundary.
The variational proof above works directly with admissible
trajectories and does not rely on a comparison principle
for the associated HJB equation.
\end{remark}

\section{Discretization of the constrained MFG problem}
\label{sec:finite_MFG_approximation}

We formulate the finite MFG in terms of probability measures on
admissible sequences of nodes and derive the associated dynamic
programming equations. We then study existence and uniqueness of
discrete equilibria and give an equivalent fixed point formulation
in terms of the best response mapping on marginal flows. Finally,
we prove the main convergence result of the paper
(Theorem~\ref{teo 4.2}): every accumulation point of the interpolated
discrete equilibria is a constrained MFG equilibrium, and along each
convergent subsequence the corresponding marginal flows and value
functions converge uniformly.

\subsection[Lagrangian formulation and dynamic programming]
{Lagrangian formulation and dynamic programming}
\label{subsect_lagrangian_discrete_MFG}

We return to the notation $\ell(t,x,a,\mu)$ and $g(x,\mu)$ of Section~\ref{sec:lagrangian_formulation}. Let $m_0\in\P(\ov\Omega)$ be the initial distribution and, for every
$n$, let $M_0^n\in\P(X_n)$ be such that
\begin{equation}
\dd_1(M_0^n,m_0)\to 0\quad\text{as }n\to+\infty.
\label{eq:initial-measure-convergence}
\end{equation}
There are several standard ways to construct such discrete
approximations. For instance, one may use a measurable Voronoi
partition associated with $X_n$ and assign to each node the $m_0$-mass
of its Voronoi cell; see, e.g.,~\cite{OkabeEtAl2000}.
By~\eqref{eq:3.5}, the resulting transport plan
moves each point by at most $\Delta x_n$, so that
$\dd_1(M_0^n,m_0)\leq\Delta x_n$. We identify any probability $p$ on a finite set $F$ with the vector $(p(x))_{x\in F}$, where $p(x):=p(\{x\})$. If $F\subset\ov\Omega$, we also identify $p$ with $\sum_{x\in F}p(x)\delta_x$.

Recall from~\eqref{eq:3.6} that $\SS^n(x)$ denotes the set of
admissible successors of $x\in X_n$. We define the sets $\SS_k^n$ of
states reachable at time $t_k$ recursively by
$$
\SS_0^n:=\operatorname{supp}(M_0^n),
\qquad
\SS_{k+1}^n:=\bigcup_{x\in\SS_k^n}\SS^n(x)
\quad\text{for }k=0,\hdots,n-1.
$$
Since $\SS_0^n$ is nonempty and $x\in\SS^n(x)$ for every $x\in X_n$,
all the sets $\SS_k^n$ are nonempty. We set
$a(x,y):=(y-x)/\Delta t_n$ for $y\in\SS^n(x)$ and
$\mathcal M_n:=\prod_{k=0}^n\P(\SS_k^n)$.

Let $\mathcal D_n$ be the set of sequences
$\mathbf x=(x_0,\hdots,x_n)\in X_n^{n+1}$ such that
$$
x_0\in\SS_0^n,
\qquad
x_{k+1}\in\SS^n(x_k)
\quad\text{for }k=0,\hdots,n-1.
$$
For each $\mathbf x\in\mathcal D_n$, the definition of $\SS_k^n$
gives $x_k\in\SS_k^n$ for $k=0,\hdots,n$. We denote by
$\pi_k\colon\mathcal D_n\to\SS_k^n$ the coordinate projection
$\pi_k(\mathbf x):=x_k$, and set
$$
\mathcal L_n:=\{\eta\in\P(\mathcal D_n)\,|\,(\pi_0)_{\#}\eta=M_0^n\}.
$$
This set is compact, convex, and, since the law
$\sum_{x\in\SS_0^n}M_0^n(x)\delta_{(x,\hdots,x)}$ belongs to
$\mathcal L_n$, it is also nonempty. For $\eta\in\mathcal L_n$, denote by $\eta(\mathbf x)$ its mass at $\mathbf x$. Its marginal flow $M^\eta=(M_k^\eta)_{k=0}^n\in\mathcal M_n$ is defined by $M_k^\eta=(\pi_k)_{\#}\eta$ for all $k=0,\hdots, n$, i.e.,
\begin{equation}
M_k^\eta(x):=\sum_{\substack{\mathbf x\in\mathcal D_n\\
\pi_k(\mathbf x)=x}}\eta(\mathbf x)\quad\text{for all }k=0,\hdots,n,\, x\in\SS_k^n.
\label{eq:discrete_marginal_definition}
\end{equation}

For a nonempty finite set $F$, define the nonpositive entropy by
$$
\mathcal E_F(p):=\sum_{z\in F}p(z)\log p(z)
\quad\text{for all }p\in\P(F),
$$
with the convention $0\log 0=0$. By convexity of $r\mapsto r\log r$
on $[0,1]$, we have
\begin{equation}
0\leq-\mathcal E_F(p)\leq\log|F|
\quad\text{for all }p\in\P(F).
\label{eq:entropy_bound}
\end{equation}
Given $b\colon F\to\RR$, $\varepsilon>0$, and $p\in \P(F)$, set
$$
\Phi_b(p):=\sum_{z\in F}b(z)p(z)+\varepsilon\mathcal E_F(p)\quad\text{and}\quad Z_b:=\sum_{z\in F}\exp(-b(z)/\varepsilon).
$$
A simple verification, using the strict convexity of $\Phi_b$, shows that the associated Gibbs distribution $p_b(z):=\exp(-b(z)/\varepsilon)/Z_b$ satisfies
\begin{equation}
\operatorname*{argmin}_{p\in\P(F)}\Phi_b(p)=\{p_b\}\quad\text{and}\quad \min_{p\in\P(F)}\Phi_b(p)=-\varepsilon\log Z_b.
\label{eq:elementary_entropy_formula}
\end{equation}

On $\mathcal L_n$, we use the nonpositive entropy conditional on
the initial node, defined by
\begin{equation}
\mathcal E_n^{\rm path}(\eta)
:=\sum_{\mathbf x\in\mathcal D_n}\eta(\mathbf x)
\log\left(\frac{\eta(\mathbf x)}{M_0^n(x_0)}\right)\quad\text{for all }\eta\in \L_n.
\label{eq:definition_path_entropy}
\end{equation}

For $x\in\SS_0^n$, let
$\mathcal D_n(x):=\{\mathbf x\in\mathcal D_n\,|\,\pi_0(\mathbf x)=x\}$
and, for $\eta\in\mathcal L_n$, set
$q_x^\eta(\mathbf x):=\eta(\mathbf x)/M_0^n(x)$ for
$\mathbf x\in\mathcal D_n(x)$. Then $q_x^\eta\in\P(\mathcal D_n(x))$
and
$$
\mathcal E_n^{\rm path}(\eta)
=\sum_{x\in\SS_0^n}M_0^n(x)\mathcal E_{\mathcal D_n(x)}(q_x^\eta).
$$
For each initial node $x$, there are at most $|X_n|^n$ choices of
the remaining nodes. Thus~\eqref{eq:entropy_bound} gives
\begin{equation}
0\leq-\mathcal E_n^{\rm path}(\eta)\leq n\log|X_n|
\quad\text{for all }\eta\in\mathcal L_n.
\label{eq:4-path-entropy-bound}
\end{equation}

Fix $\varepsilon_n>0$. Given $M\in\mathcal M_n$, set
$c_k^M(x,y):=\Delta t_n\ell(t_k,x,a(x,y),M_k)$ for
$k=0,\hdots,n-1$, $x\in\SS_k^n$, and $y\in\SS^n(x)$. For $\mathbf x\in\mathcal D_n$, its cost $C^M(\mathbf x)$ is
defined by
$$
C^M(\mathbf x):=
\sum_{k=0}^{n-1}c_k^M(x_k,x_{k+1})+g(x_n,M_n).
$$
The regularized cost of a law $\eta\in\mathcal L_n$ is defined by
\begin{equation}
\mathcal J^M(\eta):=
\sum_{\mathbf x\in\mathcal D_n}C^M(\mathbf x)\eta(\mathbf x)
+\varepsilon_n\mathcal E_n^{\rm path}(\eta).
\label{eq:min_J_M}
\end{equation}

We now give the Lagrangian formulation of the discrete MFG problem.
In Subsection~\ref{subsect_existence_uniqueness_discrete_MFG}, we
establish existence and give sufficient conditions for uniqueness.

\begin{problem}
\label{problem 4.1}
{\rm(Finite MFG problem)}
Find $\eta\in\mathcal L_n$ such that
\begin{equation}
\mathcal J^{M^\eta}(\eta)\leq \mathcal J^{M^\eta}(\zeta)
\quad\text{for all }\zeta\in\mathcal L_n.
\label{eq:4-lagrangian-equilibrium}
\end{equation}
\end{problem}

Given $M\in\mathcal M_n$, let us now consider the problem of minimizing $\J^{M}$ over $\L_n$. Set
\begin{equation}
Z_0^M(x):=\sum_{\mathbf x\in\mathcal D_n(x)}
\exp\left(-C^M(\mathbf x)/\varepsilon_n\right)\quad\text{for all } x\in \SS_0^n.
\label{eq:z_0}
\end{equation}

\begin{lemma}
\label{lem:fixed-flow-optimal-law}
The functional $\mathcal J^M$ has a
unique minimizer $\eta^M$ given by
\begin{equation}
\eta^M(\mathbf x)=
M_0^n(x_0)
\frac{\exp\left(-C^M(\mathbf x)/\varepsilon_n\right)}
{Z_0^M(x_0)}
\quad\text{for all }\mathbf x\in\mathcal D_n,
\label{eq:4-gibbs-law}
\end{equation}
and
\begin{equation}
\mathcal J^M(\eta^M)
=-\varepsilon_n\sum_{x\in\SS_0^n}M_0^n(x)\log Z_0^M(x).
\label{eq:4-frozen-minimum}
\end{equation}
\end{lemma}

\begin{proof}
By~\eqref{eq:min_J_M}, we have
$$
\mathcal J^M(\eta)
=\sum_{x\in\SS_0^n}M_0^n(x)
\left[
\sum_{\mathbf x\in\mathcal D_n(x)}C^M(\mathbf x)q_x^\eta(\mathbf x)
+\varepsilon_n\mathcal E_{\mathcal D_n(x)}(q_x^\eta)
\right].
$$
Since the weights $M_0^n(x)$ are positive on $\SS_0^n$ and the probabilities $q_x^\eta$ can be chosen independently, the minimization separates over the sets $\mathcal D_n(x)$. In turn, identities \eqref{eq:4-gibbs-law} and~\eqref{eq:4-frozen-minimum} follow directly from~\eqref{eq:elementary_entropy_formula}.
\end{proof}

We next show how to compute the value functions and the marginals
of the optimal law using backward and forward recursions. Note that in~\eqref{eq:4-path-measure} the law
itself is recovered in product form, without enumerating $\mathcal D_n$.

\begin{proposition}[Backward and forward recursions for a fixed flow]
\label{prop:fixed-flow-recursions}
Fix $M\in\mathcal M_n$ and define the value functions
$\mathcal V_k^M$ backwards by
\begin{equation}
\begin{aligned}
\mathcal V_k^M(x)
&=\min_{p\in\P(\SS^n(x))}\bigg\{
\sum_{y\in\SS^n(x)}p(y)
\bigl[c_k^M(x,y)+\mathcal V_{k+1}^M(y)\bigr]
+\varepsilon_n\mathcal E_{\SS^n(x)}(p)\bigg\},\\
\mathcal V_n^M(x)&=g(x,M_n).
\end{aligned}
\label{eq:4.2}
\end{equation}
The first equation holds for $k=0,\hdots,n-1$ and $x\in\SS_k^n$,
and the second for $x\in\SS_n^n$. Then the following assertions hold.
\begin{enumerate}
\item[{\rm(i)}] The minimizer in the first equation of~\eqref{eq:4.2}
is unique and is given, for every $y\in\SS^n(x)$, by
\begin{equation}
p_k^M(x,y)=
\frac{\exp\bigl(-[c_k^M(x,y)+\mathcal V_{k+1}^M(y)]/\varepsilon_n\bigr)}
{\displaystyle\sum_{z\in\SS^n(x)}
\exp\bigl(-[c_k^M(x,z)+\mathcal V_{k+1}^M(z)]/\varepsilon_n\bigr)}.
\label{eq:4.2-softmax}
\end{equation}
We set $p_k^M(x,y)=0$ for $y\in\SS_{k+1}^n\setminus\SS^n(x)$.

\item[{\rm(ii)}] The optimal law $\eta^M$ of
Lemma~\ref{lem:fixed-flow-optimal-law} satisfies
\begin{equation}
\eta^M(\mathbf x)
=M_0^n(x_0)\prod_{k=0}^{n-1}p_k^M(x_k,x_{k+1})
\quad\text{for all }\mathbf x=(x_0,\hdots,x_n)\in\mathcal D_n.
\label{eq:4-path-measure}
\end{equation}

\item[{\rm(iii)}] The marginal flow $M^{\eta^M}$ satisfies the forward recursion
\begin{equation}
M^{\eta^M}_0=M_0^n,\qquad
M^{\eta^M}_{k+1}(y)=\sum_{x\in\SS_k^n}M^{\eta^M}_k(x)p_k^M(x,y),
\label{eq:4-best-response}
\end{equation}
for all $k=0,\hdots,n-1$ and $y\in\SS_{k+1}^n$.
\item[{\rm(iv)}] The optimal cost and the path entropy satisfy
\begin{equation}
\begin{aligned}
\mathcal J^M(\eta^M)
&=\sum_{x\in\SS_0^n}M_0^n(x)\mathcal V_0^M(x),\\
\mathcal E_n^{\rm path}(\eta^M)
&=\sum_{\mathbf x\in\mathcal D_n}\eta^M(\mathbf x)
\sum_{k=0}^{n-1}\log p_k^M(x_k,x_{k+1}).
\end{aligned}
\label{eq:4-path-cost-value}
\end{equation}
\end{enumerate}
\end{proposition}

\begin{proof}

{\rm(i)} This assertion follows directly from~\eqref{eq:4.2} and~\eqref{eq:elementary_entropy_formula}.
\smallskip

\noindent{\rm(ii)}  Applying~\eqref{eq:elementary_entropy_formula}
to the minimum in~\eqref{eq:4.2} gives
$$
\mathcal V_k^M(x)=-\varepsilon_n\log\left(
\sum_{y\in\SS^n(x)}\exp\left(-\frac{c_k^M(x,y)+\mathcal V_{k+1}^M(y)}
{\varepsilon_n}\right)\right)
$$
for all $k=0,\hdots,n-1$ and $x\in\SS_k^n$.
Therefore, the denominator
in~\eqref{eq:4.2-softmax} is $\exp(-\mathcal V_k^M(x)/\varepsilon_n)$.
Consequently,
$$
p_k^M(x,y)=
\exp\left(
-\frac{c_k^M(x,y)+\mathcal V_{k+1}^M(y)-\mathcal V_k^M(x)}
{\varepsilon_n}
\right)\quad\text{for all }y\in\SS^n(x).
$$
Using the terminal condition in~\eqref{eq:4.2}, we obtain
\begin{equation}
\prod_{k=0}^{n-1}p_k^M(x_k,x_{k+1})
=\exp\left(
-\frac{C^M(\mathbf x)-\mathcal V_0^M(x_0)}{\varepsilon_n}
\right).
\label{eq:product_p_k}
\end{equation}
For any fixed admissible prefix $(x_0,\hdots,x_j)$, that is, the first
$j+1$ nodes of a sequence in $\mathcal D_n$, the products
$\prod_{k=j}^{n-1}p_k^M(x_k,x_{k+1})$ sum to one over all admissible
tails $(x_{j+1},\hdots,x_n)$, by successive summation starting from
the last node.
In particular, for $x\in\SS_0^n$, summing over $\mathcal D_n(x)$ in~\eqref{eq:product_p_k} gives
$$
1=\exp\bigl(\mathcal V_0^M(x)/\varepsilon_n\bigr)
\sum_{\mathbf x\in\mathcal D_n(x)}
\exp\bigl(-C^M(\mathbf x)/\varepsilon_n\bigr)
=\exp\bigl(\mathcal V_0^M(x)/\varepsilon_n\bigr)Z_0^M(x),
$$
where $Z_0^M(x)$ is given by~\eqref{eq:z_0}. Thus
$\mathcal V_0^M(x)=-\varepsilon_n\log Z_0^M(x)$, and hence
\eqref{eq:4-path-measure} follows from~\eqref{eq:4-gibbs-law} and~\eqref{eq:product_p_k}.
\smallskip

\noindent{\rm(iii)} This follows directly
from~\eqref{eq:discrete_marginal_definition} and~\eqref{eq:4-path-measure}.

\smallskip
\noindent
{\rm(iv)} The first identity in~\eqref{eq:4-path-cost-value} follows from~\eqref{eq:4-frozen-minimum} and the identity $\mathcal V_0^M=-\varepsilon_n\log Z_0^M$, while the second identity is a consequence of~\eqref{eq:definition_path_entropy} and~\eqref{eq:4-path-measure}.
\end{proof}

\subsection{Existence and uniqueness of discrete equilibria}
\label{subsect_existence_uniqueness_discrete_MFG}
We first prove existence and, under Lasry--Lions monotonicity,
uniqueness of the discrete Lagrangian equilibrium. We then relate
Problem~\ref{problem 4.1} to a fixed point problem on the marginal flows.

\begin{theorem}
\label{teo 4.1}
Assume that {\bf(H)} holds. Then, for every $n$ and every
$\varepsilon_n>0$, Problem~\ref{problem 4.1} has at least one
solution. If, in addition,~\eqref{eq:ell_separable} holds,
$f(t,\cdot,\cdot)$ is Lasry--Lions monotone for every $t\in[0,T]$,
and $g$ is Lasry--Lions monotone, then the solution is unique.
\end{theorem}

\begin{proof}
Let us first prove existence. The map $\L_n\ni\eta\mapsto M^\eta\in\M_n$ is
continuous, since each marginal weight is a finite sum of
weights of admissible sequences. By {\bf(H)}, for every $\mathbf x\in\mathcal D_n$ the map $\M_n\ni M\mapsto C^M(\mathbf x)\in\RR$ is continuous, and hence,
by~\eqref{eq:4-gibbs-law}, each weight of $\eta^M$ is continuous in
$M$. Consequently, $\L_n\ni \eta\mapsto\eta^{M^\eta}\in \L_n$ is continuous. Since $\mathcal L_n$ is nonempty, compact, and convex, Brouwer's fixed point theorem gives the existence of $\eta\in\L_n$ such that $\eta=\eta^{M^\eta}$, which is equivalent to~\eqref{eq:4-lagrangian-equilibrium}.

For uniqueness, let $\eta^1$ and $\eta^2$ be two solutions of
Problem~\ref{problem 4.1} and write $M^i:=M^{\eta^i}$ for
$i=1,2$. By~\eqref{eq:4-lagrangian-equilibrium},
\begin{equation}
\mathcal J^{M^1}(\eta^1)\leq \mathcal J^{M^1}(\eta^2)\quad\text{and}\quad
\mathcal J^{M^2}(\eta^2)\leq \mathcal J^{M^2}(\eta^1).
\label{eq:inequalities_unicite}
\end{equation}

On the other hand, for a fixed $j\in\{1,2\}$, it follows from~\eqref{eq:ell_separable} that
\begin{equation}
\begin{aligned}
\mathcal J^{M^1}(\eta^j)-\mathcal J^{M^2}(\eta^j)
={}&\Delta t_n\sum_{k=0}^{n-1}\sum_{x\in\SS_k^n}
\bigl(f(t_k,x,M_k^1)-f(t_k,x,M_k^2)\bigr)M_k^j(x)\\
&+\sum_{x\in\SS_n^n}
\bigl(g(x,M_n^1)-g(x,M_n^2)\bigr)M_n^j(x).
\end{aligned}
\label{eq:uniqueness_sum_inequality}
\end{equation}
Combining~\eqref{eq:inequalities_unicite},~\eqref{eq:uniqueness_sum_inequality}, and the monotonicity of the coupling terms yields
\begin{align*}
0\leq{}&
\bigl[\mathcal J^{M^1}(\eta^2)-\mathcal J^{M^2}(\eta^2)\bigr]
-\bigl[\mathcal J^{M^1}(\eta^1)-\mathcal J^{M^2}(\eta^1)\bigr]\\
={}&-\Delta t_n\sum_{k=0}^{n-1}\sum_{x\in\SS_k^n}
\bigl(f(t_k,x,M_k^1)-f(t_k,x,M_k^2)\bigr)
\bigl(M_k^1(x)-M_k^2(x)\bigr)\\
&-\sum_{x\in\SS_n^n}
\bigl(g(x,M_n^1)-g(x,M_n^2)\bigr)
\bigl(M_n^1(x)-M_n^2(x)\bigr)
\leq 0.
\end{align*}
Since the two nonnegative cost gaps in~\eqref{eq:inequalities_unicite} sum to zero, we have $\mathcal J^{M^1}(\eta^1)= \mathcal J^{M^1}(\eta^2)$ and $\mathcal J^{M^2}(\eta^2)=\mathcal J^{M^2}(\eta^1)$.  In particular, $\eta^2$ also
minimizes $\mathcal J^{M^1}$ on $\mathcal L_n$ and hence, since the minimizer
for $M^1$ is unique by Lemma~\ref{lem:fixed-flow-optimal-law}, we conclude that $\eta^1=\eta^2$.
\end{proof}

For $M\in\mathcal M_n$, we compute $\mathcal V^M$ backwards
by~\eqref{eq:4.2} and the transition probabilities $p^M$
by~\eqref{eq:4.2-softmax}. Let $\widehat M$ be the flow obtained
by propagating $M_0^n$ forward with these transition probabilities,
as in~\eqref{eq:4-best-response}. The {\it best response mapping}
$\operatorname{br}_n\colon\mathcal M_n\to\mathcal M_n$ is defined by
$\operatorname{br}_n(M):=\widehat M$. By
Proposition~\ref{prop:fixed-flow-recursions}{\rm(iii)},
$\operatorname{br}_n(M)=M^{\eta^M}$ for every $M\in\mathcal M_n$.
In particular, $\operatorname{br}_n$ is well defined and, as in the existence proof above, it is also continuous.

\begin{proposition}[Equivalence with the fixed point formulation]
\label{prop:fixed-point-equivalence}
The maps $\eta\mapsto M^\eta$ and $M\mapsto\eta^M$ are inverse
bijections between the solutions of Problem~\ref{problem 4.1}
and the flows $M\in\mathcal M_n$ satisfying
\begin{equation}
M=\operatorname{br}_n(M).
\label{eq:4-marginal-fixed-point}
\end{equation}
In particular, the existence and uniqueness conclusions of
Theorem~\ref{teo 4.1} apply to~\eqref{eq:4-marginal-fixed-point}.
\end{proposition}

\begin{proof}
If $\eta^*$ solves Problem~\ref{problem 4.1}, then
$\eta^*=\eta^{M^{\eta^*}}$. By definition of $\operatorname{br}_n$, we have
$\operatorname{br}_n(M^{\eta^*})=M^{\eta^{M^{\eta^*}}}$, from which we deduce that $\operatorname{br}_n(M^{\eta^*})=M^{\eta^*}$. Conversely, if $M^*$ satisfies~\eqref{eq:4-marginal-fixed-point}, we have $M^{\eta^{M^*}}=\operatorname{br}_n(M^{*})=M^{*}$. Since $\eta^{M^*}$ minimizes $\mathcal J^{M^*}$ on $\mathcal L_n$ and
$M^*=M^{\eta^{M^*}}$, it satisfies~\eqref{eq:4-lagrangian-equilibrium}.
The identities $\eta^*=\eta^{M^{\eta^*}}$ and $M^*=M^{\eta^{M^*}}$ show that
the two maps are inverse on the respective solution sets.
\end{proof}

\subsection{Convergence of the discretization}
\label{subsect_convergence_discrete_MFG}

For every $n$, let $\eta^n$ be a solution to Problem~\ref{problem 4.1}
and set $M^n:=M^{\eta^n}$. Thus $\eta^n=\eta^{M^n}$ and
$M^n=\operatorname{br}_n(M^n)$ by
Proposition~\ref{prop:fixed-point-equivalence}. We also write
$\mathcal V_k^n:=\mathcal V_k^{M^n}$ and $p_k^n:=p_k^{M^n}$.

For $\mathbf x\in\mathcal D_n$, let $I_n(\mathbf x)$ be its
piecewise affine interpolant, given by
$$
I_n(\mathbf x)(s):=x_k+(s-t_k)a(x_k,x_{k+1})
\quad\text{for }s\in[t_k,t_{k+1}],\quad k=0,\hdots,n-1.
$$
Set $\Gamma^n:=I_n(\mathcal D_n)$ and $\xi^n:=(I_n)_{\#}\eta^n$. The map $I_n\colon \mathcal D_n\to \Gamma^n$ is a bijection, since $(e_{t_0},\hdots,e_{t_n})$ is its inverse. In particular,
$$
(e_{t_k})_{\#}\xi^n
=(e_{t_k}\circ I_n)_{\#}\eta^n=(\pi_k)_{\#}\eta^n=M_k^n
\quad\text{for }k=0,\hdots,n.
$$
We extend the discrete marginal flow to $[0,T]$ by
\begin{equation}
M^n(t):=(e_t)_{\#}\xi^n\in\P(\operatorname{conv}(\ov\Omega)),
\label{eq:4.3}
\end{equation}
where $\operatorname{conv}(\ov\Omega)$ denotes the convex hull of $\ov\Omega$.
Set
$$
\mathcal K_A:=
\left\{\gamma\in W^{1,\infty}([0,T];\RR^d)\,\Big|\,
\begin{array}{l}
\gamma(t)\in\operatorname{conv}(\ov\Omega)
\text{ for all }t\in[0,T],\\
\dot\gamma(t)\in A\text{ for a.e. }t\in[0,T]
\end{array}
\right\}.
$$
The set $\mathcal K_A$ is convex and, as a consequence of a standard argument based on the Arzel\`a--Ascoli theorem (see, e.g.,~\cite{GS2022}), it is also compact  in $C([0,T];\RR^d)$. Moreover, since the affine interpolants take values
in $\operatorname{conv}(\ov\Omega)$ and have velocities in $A$, one has $\Gamma^n\subset\mathcal K_A$.

For $\gamma\in\Gamma^n$, set
$$
L_n(\gamma):=\Delta t_n\sum_{k=0}^{n-1}\ell\left(t_k,\gamma(t_k),\frac{\gamma(t_{k+1})-\gamma(t_k)}{\Delta t_n},M_k^n\right)\quad\text{and}\quad G_n(\gamma):=g(\gamma(T),M_n^n).
$$

\begin{lemma}
\label{coro 4.1}
For every discrete Lagrangian equilibrium $\eta^n$ and its
interpolated law $\xi^n$, one has
\begin{equation}
\begin{aligned}
\sum_{x\in\SS_0^n}M_0^n(x)\mathcal V_0^n(x)
=\int_{\Gamma^n}\bigg[ L_n(\gamma)+G_n(\gamma)
+\varepsilon_n\sum_{k=0}^{n-1}
\log p_k^n(\gamma(t_k),\gamma(t_{k+1}))\bigg]\,\dd\xi^n(\gamma).
\end{aligned}
\label{eq:4.5}
\end{equation}
\end{lemma}

\begin{proof}
The identity follows directly from $\xi^n=(I_n)_{\#}\eta^n$,~\eqref{eq:min_J_M}, and Proposition~\ref{prop:fixed-flow-recursions}{\rm(iv)}.

\end{proof}

The following theorem is the main result of the paper. It shows that
the laws of the interpolated discrete equilibria are relatively compact
and that every accumulation point is a constrained MFG equilibrium.
Along each convergent subsequence, the marginal flows converge uniformly
in time, and the value functions converge uniformly on the reachable
grid nodes.

\begin{theorem}[Convergence of the finite MFG approximation]
Assume that {\bf(H)} holds and that
\begin{equation}
\frac{\varepsilon_n\log|X_n|}{\Delta t_n}\to 0.
\label{eq:entropy-rate}
\end{equation}
Then $(\xi^n)_n$ is relatively compact in $\P(\mathcal K_A)$, and
every accumulation point $\xi^*$ is a constrained MFG
equilibrium with initial distribution $m_0$.

Moreover, suppose, along a subsequence which is not
relabeled, that $\xi^n\to\xi^*$ narrowly in $\P(\mathcal K_A)$,
and set $m^*(t):=(e_t)_{\#}\xi^*$. Then $m^*\in\operatorname{Lip}([0,T];\P(\ov\Omega))$
with $\operatorname{Lip}(m^*)\leq r_A$ and, denoting by $v^*$ the value function~\eqref{eq:continuous-value-function}
associated with $m^*$, we have
\begin{align}
&\max_{0\leq k\leq n}\dd_1(M_k^n,m^*(t_k))\to 0,
\label{eq:grid-marginal-convergence}\\
&\max_{0\leq k\leq n}\max_{x\in\SS_k^n}|\mathcal V_k^n(x)-v^*(t_k,x)|\to 0.
\label{eq:4-value-convergence}
\end{align}
\label{teo 4.2}
\end{theorem}

\begin{proof}
\emph{Step 1. Compactness and convergence of the marginals.}
Since $\mathcal K_A$ is compact and $\Gamma^n\subset\mathcal K_A$,
$(\xi^n)_n$ is relatively compact. Fix a converging subsequence
as in the statement and, for every $\gamma\in \K_A$, set $F(\gamma):=\max_{t\in[0,T]}\operatorname{dist}(\gamma(t),\ov\Omega)$. For $\gamma\in\Gamma^n$, we have
$$
\operatorname{dist}(\gamma(t),\ov\Omega)
\leq|\gamma(t)-\gamma(t_k)|\leq r_A\Delta t_n
\quad\text{for all }t\in[t_k,t_{k+1}].
$$
By continuity of $F$ and $e_0$,
$$
0\leq\int_{\mathcal K_A}F\,\dd\xi^*
=\lim_{n\to\infty}\int_{\Gamma^n}F\,\dd\xi^n=0,\qquad
m^*(0)=\lim_{n\to\infty}(e_0)_{\#}\xi^n
=\lim_{n\to\infty}M_0^n=m_0.
$$
Thus $\operatorname{supp}(\xi^*)\subset\Gamma_{\operatorname{Lip},A}$.
For $s,t\in[0,T]$, the coupling $(e_s,e_t)_{\#}\xi^n$ gives
\begin{equation}
\dd_1(M^n(s),M^n(t))
\leq\int_{\mathcal K_A}|\gamma(s)-\gamma(t)|\,\dd\xi^n(\gamma)
\leq r_A|s-t|.
\label{eq:final_proof_equicontinuity_M_n}
\end{equation}
For every $t\in [0,T]$, the continuity of $e_t$ gives
$M^n(t)\to m^*(t)$ narrowly, and hence in $\dd_1$, since the
measures are supported in the compact set
$\operatorname{conv}(\ov\Omega)$.
 Passing to the limit in~\eqref{eq:final_proof_equicontinuity_M_n}
gives $\operatorname{Lip}(m^*)\leq r_A$.
By~\eqref{eq:final_proof_equicontinuity_M_n} and compactness of
$\P(\operatorname{conv}(\ov\Omega))$, the Arzel\`a--Ascoli theorem
gives relative compactness of $(M^n)_{n\in\NN^*}$ in
$C([0,T];\P(\operatorname{conv}(\ov\Omega)))$. Since every
accumulation point must coincide with the pointwise limit $m^*$, we deduce that $M^n\to  m^*$ in $C([0,T];\P(\operatorname{conv}(\ov\Omega)))$, yielding~\eqref{eq:grid-marginal-convergence}.

\smallskip
\noindent
\emph{Step 2. Convergence of the value functions.}
Let $V_k^{*,n}$ be the non-entropic discrete value function
\eqref{eq:3.8} associated with the fixed flow $m^*$, and set
$$
\rho_n:=\max_{0\leq k\leq n}\dd_1(M_k^n,m^*(t_k))\quad\text{and}\quad D_k^n:=\max_{x\in\SS_k^n}|\mathcal V_k^n(x)-V_k^{*,n}(x)|.
$$
The minimum over successors in~\eqref{eq:3.8} equals the minimum
of its linear extension over $\P(\SS^n(x))$. Comparing it with
\eqref{eq:4.2} on the same simplex and using~\eqref{eq:ell-continuity},~\eqref{eq:g-continuity} and~\eqref{eq:entropy_bound},
we obtain
$$
D_n^n \leq\omega_g(\rho_n)\quad\text{and}\quad(\forall\, k=0,\hdots,n-1)\quad
D_k^n \leq D_{k+1}^n+\Delta t_n\omega_\ell(\rho_n)+\varepsilon_n\log|X_n|.
$$
Hence
$$
D_k^n\leq\omega_g(\rho_n)+(T-t_k)\omega_\ell(\rho_n)
+(n-k)\varepsilon_n\log|X_n|.
$$
By~\eqref{eq:grid-marginal-convergence}, \eqref{eq:entropy-rate},
and Theorem~\ref{teo 3.1}, it follows that
$$
\max_{0\leq k\leq n}\max_{x\in\SS_k^n}
|\mathcal V_k^n(x)-v^*(t_k,x)|
\leq\max_{0\leq k\leq n}D_k^n
+\max_{0\leq k\leq n}\max_{x\in X_n}|V_k^{*,n}(x)-v^*(t_k,x)|
\to 0.
$$

\smallskip
\noindent
\emph{Step 3. Optimality of the limiting trajectories.} The main point here is the passage to the limit in~\eqref{eq:4.5}. First, for the entropy term, by~\eqref{eq:4-path-measure} and~\eqref{eq:entropy_bound}, we have
\begin{equation}
\begin{aligned}
0&\leq{}-\varepsilon_n\int_{\Gamma^n}\sum_{k=0}^{n-1}
\log p_k^n(\gamma(t_k),\gamma(t_{k+1}))\,\dd\xi^n(\gamma)\\
&={}-\varepsilon_n\sum_{k=0}^{n-1}\sum_{x\in\SS_k^n}M_k^n(x)
\sum_{y\in\SS^n(x)}p_k^n(x,y)\log p_k^n(x,y)
\leq{}n\varepsilon_n\log|X_n|
=T\frac{\varepsilon_n\log|X_n|}{\Delta t_n}\to 0.
\end{aligned}
\label{eq:entropy_error}
\end{equation}
Next, for the terminal cost,~\eqref{eq:g-continuity} and $\dd_1(M_n^n,m^*(T))\to 0$ imply
\begin{equation}
\int_{\Gamma^n}G_n\,\dd\xi^n=\int_{\ov\Omega}g(x,M_n^n)\,\dd M_n^n(x)
\to \int_{\Gamma_{\operatorname{Lip},A}}g(\gamma(T),m^*(T))\,\dd\xi^*(\gamma).
\label{eq:terminal-cost-limit}
\end{equation}

In order to treat the term $\int_{\Gamma^n}L_n(\gamma)\dd\xi^n(\gamma)$ in~\eqref{eq:4.5}, we extend $L_n$ to $\mathcal K_A$ by setting $L_n=+\infty$ outside $\Gamma^n$. Note that, since $\Gamma^n$ is finite, $L_n$ is Borel.
Define also $L\colon \mathcal K_A\to \RR\cup\{+\infty\}$ by
$$
L(\gamma):=
\begin{cases}
\displaystyle\int_0^T
\ell(s,\gamma(s),\dot\gamma(s),m^*(s))\,\dd s,
&\gamma\in\Gamma_{\operatorname{Lip},A},\\
+\infty,&\gamma\notin\Gamma_{\operatorname{Lip},A}.
\end{cases}
$$

Extending
$\ell(s,z,a,m^*(s))+M_\ell$ by $+\infty$ if $(z,a)\notin \ov\Omega\times A$,
gives a Borel integrand that is lower
semicontinuous in $(z,a)$, convex in $a$ and, by~\eqref{eq:cost-bounds}, nonnegative. Moreover, uniform
convergence in $\K_A$ implies weak convergence of the derivatives in
$L^1([0,T];\RR^{d})$, by integration by parts and the uniform bound on
the derivatives. Thus, Ioffe's theorem (see, e.g.,~\cite[Theorem~5.8]{AmbrosioFuscoPallara2000})
shows that $L$ is lower semicontinuous on $\Gamma_{\operatorname{Lip},A}$.
Since this set is closed in $\K_A$, $L$ is lower semicontinuous on
$\K_A$ and hence Borel.

Let $(\gamma_{n})_{n\in\NN^*}$ in $\K_A$ and $\gamma\in\K_A$ be such that $\gamma_n\to \gamma$ uniformly on $[0,T]$. Let us show that
\begin{equation}
L(\gamma)\leq\liminf_{n\to\infty}L_n(\gamma_n).
\label{eq:L_L_n}
\end{equation}
If the lower limit is $+\infty$,~\eqref{eq:L_L_n} is immediate.
Otherwise, since $L_n(\gamma_n)=+\infty$ if $\gamma_n\notin\Gamma^n$,
we pass to a subsequence realizing the lower limit, not relabeled,
such that $\gamma_n\in\Gamma^n$ for all $n$.
By the preceding weak convergence property, we have $\dot{\gamma}_n\to \dot{\gamma}$ weakly in  $L^1([0,T];\RR^{d})$ and, from the bound $F(\gamma_n)\leq r_A\Delta t_n$, we deduce that $\gamma\in\Gamma_{\operatorname{Lip},A}$.
For $s\in[t_k,t_{k+1})$, set
$\tau_n(s):=t_k$ and $\bar\gamma_n(s):=\gamma_n(t_k)$. Then
$$
L_n(\gamma_n)=\int_0^T\ell\bigl(
\tau_n(s),\bar\gamma_n(s),\dot\gamma_n(s),M^n(\tau_n(s))
\bigr)\,\dd s.
$$
Since, for every $s\in [0,T)$, we have
$$
|\tau_n(s)-s|\leq\Delta t_n,\quad |\bar\gamma_n(s)-\gamma(s)|\leq r_A\Delta t_n+\|\gamma_n-\gamma\|_\infty,\quad
\dd_1(M^n(\tau_n(s)),m^*(s))
\leq\rho_n+r_A\Delta t_n,
$$
we deduce from {\bf (H)}{\rm(iii)} that
$$
L_n(\gamma_n)=\int_{0}^{T}\ell\bigl(s,\gamma(s),\dot\gamma_n(s),m^*(s)\bigr)\dd s+o(1).
$$
Therefore, inequality~\eqref{eq:L_L_n} follows from Ioffe's theorem and the previous equality. 

Since $\K_{A}$ is compact, $L_n$ and $L$ are Borel and bounded from below by $-TM_\ell$, and  $\operatorname{supp}(\xi^*)\subset\Gamma_{\operatorname{Lip},A}$ and  $\operatorname{supp}(\xi^n)\subset\Gamma^{n}$,  it follows from Lemma~\ref{lem:Portmanteau} that
\begin{equation}
\int_{\Gamma_{\operatorname{Lip},A}}L\,\dd\xi^*=\int_{\K_{A}}L\,\dd\xi^*
\leq \liminf_{n\to\infty}\int_{\K_{A}}L_n\,\dd\xi^n=\liminf_{n\to\infty}\int_{\Gamma^n}L_n\,\dd\xi^n.
\label{eq:running-cost-liminf}
\end{equation}

Finally, combining Lemma~\ref{coro 4.1} with~\eqref{eq:entropy_error},~\eqref{eq:terminal-cost-limit}, and
\eqref{eq:running-cost-liminf} yields
\begin{multline*}
\int_{\Gamma_{\operatorname{Lip},A}}
  \bigl[L(\gamma)+g(\gamma(T),m^*(T))\bigr]\,\dd\xi^*(\gamma)\leq \liminf_{n\to\infty}\int_{\Gamma^n}(L_n+G_n)\,\dd\xi^n
\\
=\lim_{n\to\infty}\sum_{x\in\SS_0^n}M_0^n(x)\mathcal V_0^n(x)=\int_{\Gamma_{\operatorname{Lip},A}} v^*(0,\gamma(0))\,\dd\xi^*(\gamma),
\end{multline*}
where, in the last equality, we have used~\eqref{eq:4-value-convergence},
\eqref{eq:initial-measure-convergence}, and the continuity of $v^*$. Since, by definition, $v^*(0,\gamma(0))\leq L(\gamma)+g(\gamma(T),m^*(T))$ for all $\gamma\in\Gamma_{\operatorname{Lip},A}$, we obtain that the nonnegative cost gap has zero integral with respect to $\xi^*$. Hence,

$$
v^*(0,\gamma(0))=L(\gamma)+g(\gamma(T),m^*(T))
\quad\text{for }\xi^*\text{-a.e. }\gamma,
$$
which, together with $m^*(0)=m_0$, proves that $\xi^*$ is a constrained MFG equilibrium.
\end{proof}

We conclude this section by discussing convergence of the whole
sequence under uniqueness assumptions and the relation between
the limiting equilibrium and the PDE formulation.
\begin{remark}
\label{rm:convergence_unique_marginals}
\label{rm:convergence_Cardaliaguet_et_al_equilibria}
Assume the hypotheses of Theorem~\ref{teo 4.2}.
\begin{enumerate}
\item[{\rm(i)}] {\rm (Uniqueness and convergence of the whole sequence)}
If the constrained MFG equilibrium with initial distribution $m_0$
is unique as a law on trajectories, then the whole sequence
$(\xi^n)_n$ converges narrowly to it in $\P(\mathcal K_A)$, and hence
in $\P(C([0,T];\RR^d))$. More generally, if all such equilibria
induce the same marginal flow $m$, then
\eqref{eq:grid-marginal-convergence} and~\eqref{eq:4-value-convergence}
hold along the whole sequence, with $m^*=m$ and $v^*$ the value
function associated with $m$.

\item[{\rm(ii)}] {\rm (Relation with the PDE formulation)}
If a limiting Lagrangian equilibrium satisfies the hypotheses of
the PDE characterization in~\cite{CannarsaCapuaniCardaliaguet2021},
then its marginal flow $m^*$ and its value function $v^*$ solve
\eqref{eq:constained_HJB}--\eqref{eq:continuity_equation} in the
sense of that characterization. Thus
\eqref{eq:grid-marginal-convergence} and~\eqref{eq:4-value-convergence}
give convergence to this PDE solution along the corresponding
subsequence, and along the whole sequence if the marginal flow is
unique as in~{\rm(i)}. Note that Theorem~\ref{teo 4.2} does not require this characterization: it identifies the limiting equilibrium through the optimality of $\xi^*$-almost every trajectory.
\end{enumerate}
\end{remark}

\section{Numerical Results}\label{sec:numerical_results}

In this section, we illustrate the results of Sections~\ref{sec:control_approximation} and~\ref{sec:finite_MFG_approximation} with three sets of examples. We start by considering an optimal control problem on the cusp of Example~\ref{ex:examples_of_domains} with $\alpha=3/2$, whose boundary is not Lipschitz and whose closure is not uniformly prox-regular. The value function and the optimal trajectories are explicit, which allows us to measure the errors in Theorem~\ref{teo 3.1}. In Subsection~\ref{ssec:monotone}, we consider separable couplings which are monotone in the sense of Lasry--Lions. For every $n$, the discrete equilibrium is then unique by Theorem~\ref{teo 4.1}, and it can be computed by the {\it fictitious play} algorithm. We first consider a one-dimensional example whose equilibrium is explicit, in which the population concentrates on the boundary, and then a two-dimensional problem with an obstacle, for which no explicit solution is available. Finally, in Subsection~\ref{ssec:displacement}, we consider a displacement monotone coupling which is antimonotone in the sense of Lasry--Lions. The continuous equilibrium is unique by Theorem~\ref{prop:uniqueness}(iii), but this does not imply uniqueness of the discrete equilibrium. We show that, in this example, discrete equilibria can be computed by a convergent iteration, so that, by Remark~\ref{rm:convergence_unique_marginals}{\rm(i)}, the interpolated laws of the resulting equilibria converge to the continuous equilibrium as $n\to\infty$.

In the numerical examples, we compute $\mathcal V_k^M$ on all of $X_n$ by~\eqref{eq:4.2}. This does not change its values on $\SS_k^n$, since $\SS^n(x)\subset\SS_{k+1}^n$ for every $x\in\SS_k^n$ and $k<n$. In the definition of the errors, $\max_{k,x}$ stands for $\max_{0\leq k\leq n}\max_{x\in X_n}$.
\subsection{Constrained optimal control problem with an explicit solution}
\label{subsec:num_cusp}
In this test, we set $T=2$, $A=\overline B(0,3)$, and  we consider the domain defined in Example~\ref{ex:examples_of_domains} for $\alpha=3/2$:
\[
\Omega_{3/2}
   =\{(x_1,x_2):0< x_1< 1,\ |x_2|< x_1^{3/2}\}.
\]
This is an example of a domain whose boundary is
not Lipschitz and whose closure is not uniformly prox-regular.

Define the continuous vector field
\[
 b(x)=\left(-\sqrt{x_1},-\frac{3x_2}{2\sqrt{x_1}}\right)
 \quad (x_1>0),\qquad b(0,0)=0,
\]
and set
\begin{equation}
 \ell(x,a)=\frac12|a-b(x)|^2+1-a_1-2x_2a_2,
 \qquad g(x)=x_1+x_2^2.
 \label{eq:num_cusp_cost}
\end{equation}
Clearly, Assumption {\bf (H)} holds.  Setting $\Phi(t,x)=2-t+x_1+x_2^2$, the chain rule gives, for every
admissible trajectory,
\begin{equation}
 J_{t,x}(\gamma)=\Phi(t,x)+
       \frac12\int_t^2|\dot\gamma(s)-b(\gamma(s))|^2\,\dd s.
 \label{eq:num_cusp_certificate}
\end{equation}
Consequently, any admissible solution of $\dot\gamma=b(\gamma)$ is optimal. Defining $r(s)=(\sqrt{x_1}-(s-t)/2)_+$, it is easy to verify that for $(t,x)\in [0,T]\times \overline{\Omega}_{3/2}$ with $x_1>0$, the optimal trajectory and the value function are given by
\begin{equation}
 \gamma^*_{t,x}(s)=
 \left(r(s)^2,\ x_2\left(\frac{r(s)}{\sqrt{x_1}}\right)^3\right)\qquad \text{and}
 \qquad v(t,x)=2-t+x_1+x_2^2.
 \label{eq:num_cusp_exact}
\end{equation}
If $x=(0,0)$, the optimal trajectory is constant and $v(t,0)=2-t$. If $x_1>0$, \eqref{eq:num_cusp_exact}
shows that, as long as $\gamma_1>0$, $\sqrt{\gamma_1}$ decreases with slope $-1/2$
and the ratio
$
  {\gamma_2}/{\gamma_1^{3/2}} = {x_2}/{x_1^{3/2}} \in [-1,1]
$
is constant. If $t+2\sqrt{x_1}\leq2$, the trajectory reaches the tip at time
$t+2\sqrt{x_1}$ and remains there. In particular, $\gamma^*_{t,x}$ takes values
in $\overline{\Omega}_{3/2}$, and trajectories starting on either curved side remain on that side until they reach the tip or the final time. The optimizer starting from $(1,1)$
follows the upper boundary,
$$
 \gamma^*_{0,(1,1)}(s)=((1-s/2)^2,(1-s/2)^3),\qquad 0\leq s\leq2\qquad \text{and}\qquad
 \quad v(0,(1,1))=4.
$$
Moreover, since $|b(x)|\leq\sqrt{1+(3/2)^2}<3$ for every $x\in \overline{\Omega}_{3/2}$, the velocity
constraint is also satisfied, and hence $\gamma^*_{t,x}\in\Gamma_{t,x}$. Conversely, by~\eqref{eq:num_cusp_certificate}, $J_{t,x}(\gamma)=\Phi(t,x)$ forces $\dot\gamma=b(\gamma)$ a.e. The preceding formulas determine this solution uniquely until it reaches the tip, from which it cannot leave since its first coordinate is nonincreasing.

Given $n\in \NN^*$, set $\Delta t_n=2/n$, $L_n=\lceil(\Delta t_n)^{-3/2}\rceil$ and $h_n=1/L_n$. Here and below, the indices $i,j$ of the spatial nodes are integers.
We define the set of nodes $X_n$ as
\begin{equation}
 X_n=\{(ih_n,jh_n):0\leq i\leq L_n,\ 
                         |jh_n|\leq(ih_n)^{3/2}\}
       \ \cup\ \{(ih_n,\pm(ih_n)^{3/2}):0\leq i\leq L_n\}.
 \label{eq:num_cusp_grid}
\end{equation}
Thus the tip, the vertical side, and both curved boundaries are explicitly
represented; we do not simply discard Cartesian nodes outside $\overline\Omega_{3/2}$.
For any $x\in \overline\Omega_{3/2}$, choose the first grid column to its right. That column
contains $x_2$ in its vertical interval, and two consecutive nodes in the
column are at distance at most $h_n$. Hence a node lies within
$\sqrt5h_n/2$ of $x$. We may take
$\Delta x_n=\sqrt5h_n/2$, and $\Delta x_n/\Delta t_n\to0$. More precisely, since $L_n\ge(n/2)^{3/2}$, we have $2\Delta x_n/\Delta t_n\le\sqrt{10/n}$, so that \eqref{eq:mesh-interior-control} holds, with $\delta_A=4\sqrt{5}/3<3$, for every $n\ge18$. The discrete value functions are computed by the dynamic programming principle \eqref{eq:3.8}, without entropy.

We report the grid maximum error and the nodal trajectory error
\[
 E_v^n=\max_{0\leq k\leq n}\max_{x\in X_n}
             |V_k^n(x)-v(t_k,x)|,\quad\quad E_\gamma^n=\max_k|\gamma_k^n-\gamma^*_{0,(1,1)}(t_k)|
\]
where $(\gamma_k^n)_{k=0}^n$ is a discrete optimal trajectory starting from $(1,1)$. Since $\gamma^*_{0,(1,1)}$ is the unique optimal trajectory, Theorem~\ref{teo 3.1}(ii), applied to every subsequence, shows that $E_\gamma^n\to 0$.

For two successive values $n<n'$, the observed order of $E^n_v$ is $\log(E^n_v/E^{n'}_v)/\log(\Delta t_n/\Delta t_{n'})$. It describes this joint space-time refinement; it is not a general convergence-rate assertion for all data satisfying \textbf{(H)}.

\begin{table}[ht]
\centering
\caption{$\Delta t_n=2/n$ and $h_n=1/L_n$.}\label{tab:cusp}
\begin{tabular}{rrrccc}
\toprule
$n$ & $L_n$ & $|X_n|$ & $E_v^n$ & Order & $E_\gamma^n$\\
\midrule
27 & 50 & 2151 & $7.684\times 10^{-2}$ & -- & $2.491\times 10^{-2}$\\
54 & 141 & 16334 & $3.793\times 10^{-2}$ & 1.02 & $1.435\times 10^{-2}$\\
108 & 397 & 127290 & $1.896\times 10^{-2}$ & 1.00 & $6.494\times 10^{-3}$\\
162 & 729 & 427386 & $1.266\times 10^{-2}$ & 1.00 & $4.819\times 10^{-3}$\\
216 & 1123 & 1012268 & $9.481\times 10^{-3}$ & 1.01 & $3.716\times 10^{-3}$\\
\bottomrule
\end{tabular}
\end{table}

\begin{figure}[ht]
\centering
\includegraphics[width=\textwidth]{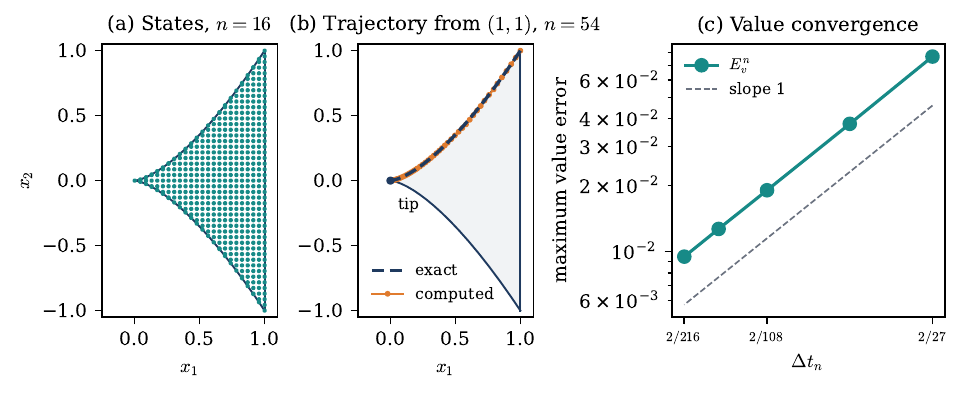}
\caption{Left: the discrete state set $X_n$ for $n=16$, including the two curved boundaries. Middle: the exact boundary trajectory and the computed trajectory for $n=54$, with the same initial point $(1,1)$. Right: the uniform value errors for $n=27,54,108,162,216$ and a reference line of slope one.}\label{fig:cusp}
\end{figure}

Table~\ref{tab:cusp} and Figure~\ref{fig:cusp} show that the observed order of $E^n_v$ is close to $1$. From $n=27$ to $n=216$, the value error decreases from $7.684\times10^{-2}$ to $9.481\times10^{-3}$. A useful check specific to this example is the discrete analogue of \eqref{eq:num_cusp_certificate},
\begin{equation}\label{eq:cusp-discrete-identity}
J^n_{k,x}(\gamma)-v(t_k,x)=\frac{\Delta t_n}{2}\sum_{q=k}^{n-1}|a_q-b(\gamma_q)|^2+(\Delta t_n)^2\sum_{q=k}^{n-1}a_{q,2}^2,
\qquad a_q=(a_{q,1},a_{q,2})=\frac{\gamma_{q+1}-\gamma_q}{\Delta t_n}.
\end{equation}
In particular, $V^n_k\ge v(t_k,\cdot)$ on $X_n$, i.e.\ the scheme approximates the value function from above. The second sum in \eqref{eq:cusp-discrete-identity} comes from evaluating the term $-2x_2a_2$ of the running cost at the left endpoint of each time interval. The trajectory errors are smaller than the value errors, but their decay is less regular. Theorem~\ref{teo 3.1}(ii) gives their convergence but no rate, and the selected discrete velocities may change from one grid to the next.

\subsection{Mean field games with Lasry--Lions monotone couplings}\label{ssec:monotone}
In this subsection, $\ell$ has the separable form \eqref{eq:ell_separable}, and $f(t,\cdot,\cdot)$ and $g$ are monotone in the sense of Lasry--Lions and Lipschitz continuous in the measure variable, uniformly in the other variables. For every $n\in\NN^*$, by Theorem~\ref{teo 4.1} and Proposition~\ref{prop:fixed-point-equivalence}, the fixed point problem~\eqref{eq:4-marginal-fixed-point} has a unique solution $M^n\in\mathcal M_n$, which can be approximated by the {\it fictitious play} algorithm: given $\overline {\mathsf{M}}^1\in\mathcal{M}_n$, we set
\begin{equation}\label{eq:fp}
{\mathsf{M}}^{q+1}=\operatorname{br}_n(\overline {\mathsf{M}}^q),\qquad \overline {\mathsf{M}}^{q+1}=\frac{q}{q+1}\overline {\mathsf{M}}^q+\frac1{q+1}{\mathsf{M}}^{q+1},\qquad q\geq1.
\end{equation}
The convergence of \eqref{eq:fp} for finite mean field games with monotone separable couplings, Lipschitz with respect to the measure, and with unique minimizers in the one-step problems has been proved in \cite[Theorem~3.2]{MR4030259} (see also \cite{GS2022}). In our setting, uniqueness is ensured by the entropy term in \eqref{eq:4.2}, and the proof in \cite{MR4030259} applies to the sets $\P(\SS^n(x))$, which are compact, convex, and independent of the population. Hence, for every $n$ and every $\overline {\mathsf{M}}^1$, we have $\overline {\mathsf M}^q\to M^n$ as $q\to\infty$. By Proposition~\ref{prop:fixed-point-equivalence}, $M^n$ determines the discrete equilibrium to which Theorem~\ref{teo 4.2} and Remark~\ref{rm:convergence_unique_marginals}{\rm(i)} apply. We stop \eqref{eq:fp} when the residual
\begin{equation}\label{eq:residual}
\mathcal R(\overline {\mathsf M}^q):=\max_{0\leq k\leq n}\sum_{x\in\SS_k^n}\big|\operatorname{br}_n(\overline {\mathsf M}^q)_k(x)-\overline {\mathsf M}^q_k(x)\big|
\end{equation}
is below a given tolerance. The iteration \eqref{eq:fp} converges for every initial belief $\overline{\mathsf M}^1$. However, since $\overline{\mathsf M}^1/q$ is involved in the computation of $\overline{\mathsf M}^q$, the convergence may be slow if $\overline{\mathsf M}^1$ is far from the equilibrium. We accelerate the iteration by warm restarts. Given decreasing tolerances, we run \eqref{eq:fp} until the residual is below the first one. Then we run \eqref{eq:fp} again, with the last average as an initial belief and with the weights reset, until the residual is below the next tolerance, and so on. Since \eqref{eq:fp} converges for every initial belief, each run terminates.

\smallskip
\noindent\emph{A one-dimensional example with concentration on the boundary.} Let $\Omega=(0,1)$, $T=1$, $A=[-\frac{5}{2},\frac{5}{2}]$, $\kappa=2$, and let $m_0$ be the uniform distribution on $[0,\frac{1}{2}]$. We set
\begin{equation}\label{eq:wall_costs}
\ell(t,x,a,\mu)=\tfrac{1}{2}a^2-\beta(t)x+\kappa\,\langle \mu \rangle\,x,\qquad g\equiv0,
\end{equation}
where $\langle \mu \rangle:=\int_{\ov\Omega}y\,\dd\mu(y)$, $\beta(t):=2+\kappa \varphi(t)$, and
\[
\varphi(t):=\begin{cases}\frac{1}{4}+\frac{8-2\sqrt{2}}{3}\,t-t^2&\text{if }0\leq t\leq2^{-1/2},\\[3pt]
\frac{8}{3}t-2t^2+\frac{1}{3}t^4&\text{if }2^{-1/2}<t\leq1.\end{cases}
\]
This cost is as in Example~\ref{ex:2.1}(ii), with $N=1$, $a_1=1$, $b_1=0$, $h_1(s)=\kappa s$ and $\ell_0(t,x,a)=\frac{1}{2}a^2-\beta(t)x$, which is convex in $(x,a)$ and strictly convex in $a$. By Theorem~\ref{prop:uniqueness}(ii), there exists a unique constrained mean field game equilibrium. The function $\beta$ has been chosen so that this equilibrium is explicit.

For $x_0\in[0,\frac12]$, let $\tau(x_0):=(1-x_0)^{1/2}$ and $\gamma_{x_0}(t):=1-[(\tau(x_0)-t)_+]^2$ for $t\in[0,T]$, and let $m^*(t)$ be the pushforward of $m_0$ under the map $x_0\mapsto\gamma_{x_0}(t)$. A direct computation gives $\langle m^*(t)\rangle=\varphi(t)$, so that, for the flow $m^*$, the running cost reduces to $\frac12a^2-2x$. It remains to show that the curves $\gamma_{x_0}$ are the optimal trajectories of this reduced problem.

Let $(t,x)\in[0,1)\times[0,1]$. Without the state constraint, the Euler--Lagrange equation $\ddot\gamma=-2$ and the natural terminal condition $\dot\gamma(1)=0$ give the trajectory $s\mapsto x+(1-t)^2-(1-s)^2$, which remains in $[0,1]$ if and only if $x\le1-(1-t)^2$. Accordingly, set $\tau:=1$ in this case and $\tau:=t+(1-x)^{1/2}<1$ otherwise, and
\[
\gamma(s):=
\begin{cases}
x+(1-t)^2-(1-s)^2 & \text{if } \tau=1,\\
1-[(\tau-s)_+]^2 & \text{if } \tau<1.
\end{cases}
\]
In the second case, $\gamma$ satisfies the same Euler--Lagrange equation until it reaches the boundary at time $\tau$, and then remains at $x=1$. In both cases, $0\le\gamma\le1$ and $|\dot\gamma|\le2<\frac52$, so that $\gamma\in\Gamma_{t,x}$. Given $\tilde\gamma\in\Gamma_{t,x}$ and $\phi:=\tilde\gamma-\gamma$, expanding the kinetic term gives
\[
J_{t,m^*}(\tilde\gamma)-J_{t,m^*}(\gamma)=\int_t^1\big(\dot\gamma\dot\phi-2\phi\big)\,\mathrm{d}s+\frac12\int_t^1|\dot\phi|^2\,\mathrm{d}s.
\]
Since $\phi(t)=0$, $\ddot\gamma=-2$ on $(t,\tau)$, $\dot\gamma(\tau)=0$ and $\dot\gamma=0$ on $[\tau,1]$, an integration by parts shows that the first integral equals $-2\int_\tau^1\phi\,\mathrm{d}s$, which is zero if $\tau=1$ and nonnegative otherwise, since in the latter case $\phi=\tilde\gamma-1\le0$ on $[\tau,1]$. Hence $J_{t,m^*}(\tilde\gamma)-J_{t,m^*}(\gamma)\ge\frac12\int_t^1|\dot\phi|^2\,\mathrm{d}s$, and equality of the two costs implies $\phi\equiv0$. Thus $\gamma$ is the unique optimal trajectory, and its cost is
\begin{equation}\label{eq:1d-value}
v(t,x)=
\begin{cases}
-2x(1-t)-\frac23(1-t)^3 & \text{if } x\le1-(1-t)^2,\\[2pt]
\frac43(1-x)^{3/2}-2(1-t) & \text{otherwise.}
\end{cases}
\end{equation}
For $(t,x)=(0,x_0)$, we obtain $\gamma=\gamma_{x_0}$. Therefore, $m^*$ is the equilibrium marginal flow, and $v$ is the corresponding value function.

In the second case of \eqref{eq:1d-value}, the trajectory $x+(1-t)^2-(1-s)^2$, which is optimal without the state constraint, leaves $\overline{\Omega}$. Thus, the constraint is active, and the agents reach $x=1$ with zero velocity, in agreement with the $C^{1,1}$ regularity of constrained optimal trajectories~\cite{CannarsaCapuaniCardaliaguet2018}. Moreover, $m^*(t)(\{1\})=m_0(\{x_0 : \tau(x_0)\le t\})=(2t^2-1)_+$. Hence, although $m_0$ has a density, $m^*(t)$ has an atom at $x=1$ for $t>2^{-1/2}$, and $m^*(1)=\delta_1$.

We take $\Delta t_n=1/n$, $L_n=\lceil n^{3/2}\rceil$, $h_n=1/L_n$, $X_n=\{ih_n\,|\,0\leq i\leq L_n\}$, $\SS^n(x)=\{y\in X_n\,|\,|y-x|\leq\frac{5}{2}\Delta t_n\}$ and $\varepsilon_n=0.03(\Delta t_n)^2$, so that \eqref{eq:3.5} holds with $\Delta x_n=h_n/2$ and \eqref{eq:entropy-rate} holds. We let $M_0^n(x)$ be the $m_0$-measure of $[x-h_n/2,x+h_n/2]$, and we use the tolerances $10^{-1}, 10^{-3}$, and $10^{-5}$ in the fictitious play algorithm with warm restarts. Denoting by $\overline{M}$ the last average, we report
\[
E_v^n:=\max_{0\leq k\leq n}\max_{x\in X_n}\big|\mathcal V^{\overline{M}}_k(x)-v(t_k,x)\big|,\qquad E_m^n:=\max_{0\leq k\leq n}\dd_1\big(\overline{M}_k,m^*(t_k)\big).
\]

\begin{table}[ht]
\caption{One-dimensional example with monotone coupling. We set $d_n:=\max_x|\SS^n(x)|$, $N_{\rm br}$ the total number of best responses in the three stages of fictitious play, and $\mathcal{R}^n$ the final residual \eqref{eq:residual}.}
\label{tab:wall}
\centering\footnotesize
\begin{tabular}{rrrrccccc}
\toprule
$n$ & $|X_n|$ & $d_n$ & $N_{\rm br}$ & $\mathcal R^n$ & $E_v^n$ & Order & $E_m^n$ & Order\\
\midrule
20 & 91 & 23 & 443 & $1.0\times 10^{-5}$ & $5.022\times 10^{-2}$ & -- & $4.471\times 10^{-3}$ & --\\
40 & 254 & 31 & 515 & $1.0\times 10^{-5}$ & $2.548\times 10^{-2}$ & 0.98 & $1.877\times 10^{-3}$ & 1.25\\
80 & 717 & 45 & 545 & $9.9\times 10^{-6}$ & $1.298\times 10^{-2}$ & 0.97 & $5.440\times 10^{-4}$ & 1.79\\
160 & 2025 & 63 & 519 & $1.0\times 10^{-5}$ & $6.532\times 10^{-3}$ & 0.99 & $2.168\times 10^{-4}$ & 1.33\\
320 & 5726 & 89 & 579 & $1.0\times 10^{-5}$ & $3.277\times 10^{-3}$ & 1.00 & $9.951\times 10^{-5}$ & 1.12\\
\bottomrule
\end{tabular}
\end{table}

\begin{figure}[ht]
\centering
\includegraphics[width=\textwidth]{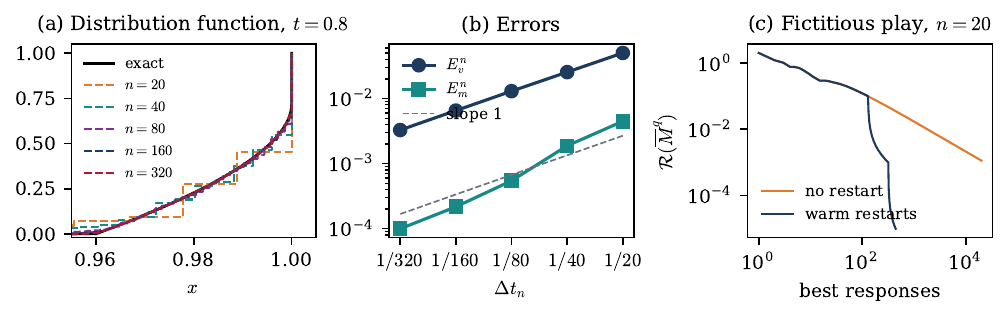}
\caption{One-dimensional example with monotone coupling. (a) Distribution functions of $\overline{M}_k$ at $t_k=0.8$ (dashed) and of $m^*(0.8)$ (solid). (b) Errors $E_v^n$ and $E_m^n$. (c) Residual \eqref{eq:residual} along fictitious play with and without warm restarts, for $n=20$.}
\label{fig:wall}
\end{figure}

By Table~\ref{tab:wall}, the three stages of fictitious play require between $443$ and $579$ best responses in all cases. For $n=20$, a single run of \eqref{eq:fp} still has residual $1.1\times 10^{-3}$ after $20000$ best responses (Figure~\ref{fig:wall}(c)). The observed orders between $n=20$ and $n=320$ are $0.98$ for $E_v^n$ and $1.37$ for $E_m^n$. Figure~\ref{fig:wall}(a) shows that the computed distributions capture both the absolutely continuous part and the atom at $x=1$. The mass of the boundary node converges more slowly: at $t=0.8$, it equals
$0.546$, $0.450$, $0.392$, $0.354$ and $0.330$ for $n=20,40,80,160,320$, while
$m^*(0.8)(\{1\})=0.28$. This is consistent with the discretization of the velocities.
The exact trajectories reach $x=1$ with zero velocity, whereas the nonzero
discrete speeds are at least $h_n/\Delta t_n\approx(\Delta t_n)^{1/2}$. Thus some
agents close to $x=1$ may reach the boundary too early but, since they are already
close to $x=1$, this has a small effect on $E^n_m$.

\smallskip
\noindent\emph{Two destinations and an obstacle.} Let $T=1$, $A=\overline B(0,3)$, and
\[
\Omega=(-1,1)^2\setminus\overline B(c,r),\qquad c=(0.4,0),\quad r=0.4,
\]
which has a Lipschitz boundary, so that \textbf{(H)}(i) holds by Lemma~\ref{lem:Lipschitz_is_quasiconvex}. Let $z_\pm=(\pm1,1)$, $U(x)=|x-z_-|^2|x-z_+|^2$, $G_\sigma(z)=(2\pi\sigma^2)^{-1}e^{-|z|^2/(2\sigma^2)}$ with $\sigma=0.2$, and, for $\theta_\ell,\theta_g\geq0$,
\begin{equation}\label{eq:obstacle_costs}
\ell(x,a,\mu)=\tfrac{1}{2}|a|^2+U(x)+\theta_\ell(G_\sigma*\mu)(x),\qquad g(x,\mu)=U(x)+\theta_g(G_\sigma*\mu)(x).
\end{equation}
The initial law $m_0$ has a density proportional to $e^{-|x-y_-|^2/(2s_0^2)}+e^{-|x-y_+|^2/(2s_0^2)}$ on $\Omega$, with $y_\pm=(\pm0.4,-0.7)$ and $s_0=0.07$. The potential $U$ favours the two upper corners, and the obstacle makes the route towards $z_+$ less direct. The coupling terms penalize crowded regions, and the weights $\theta_\ell$ and $\theta_g$ measure the aversion to crowding during the motion and at the final time, respectively.
Since $G_\sigma=G_{\sigma/\sqrt{2}}*G_{\sigma/\sqrt{2}}$, the interaction terms are of the form considered in Example~\ref{ex:2.1}(i) with $h(r)=r$, up to the nonnegative factors $\theta_\ell$ and $\theta_g$. For $\theta_\ell>0$, the running coupling is strictly Lasry--Lions monotone. Hence, by Theorem~\ref{prop:uniqueness}(i) and Remark~\ref{rm:convergence_unique_marginals}{\rm(i)}, the equilibrium marginal flow is unique and the whole sequence of discrete marginals converges to it. For $\theta_\ell=\theta_g=0$, our results only guarantee subsequential convergence.

We take $n=30$, $\Delta t_n=1/n$, $h=0.008$, $X_n=\{x\in h\mathbb{Z}^2\cap[-1,1]^2\,|\,|x-c|\geq r\}$,
and $\varepsilon_n=(\Delta t_n)^2$, so that \eqref{eq:3.5} holds with $\Delta x_n=\sqrt{2}h$.   Then $|X_n|=55176$, each $\SS^n(x)$ has at most $489$ elements, and $\varepsilon_n\log|X_n|/\Delta t_n\approx0.36$.
We let $M_0^n(x)$ be proportional to the density of $m_0$ at $x$, and we use the tolerances $10^{-1}$, $10^{-2}$, $10^{-3}$ in fictitious play with warm restarts.  Denoting by $\overline{M}$ the last average at the final time, we report the terminal crowding, the mean terminal distance to the nearest destination, the terminal mass on the left and the terminal mass close to each destination,
\[
\begin{aligned}
&Q_T=\int\!\!\int G_\sigma(x-y)\,\dd\overline{M}(x)\,\dd\overline{M}(y),\qquad D_T=\int\min_\pm|x-z_\pm|\,\dd\overline{M}(x),\\
&P_-=\overline{M}(\{x_1<0\}),\qquad P_{z_\pm}=\overline{M}\big(B(z_\pm,0.05)\big).
\end{aligned}
\]

\begin{figure}[ht]
\centering
\includegraphics[width=\textwidth]{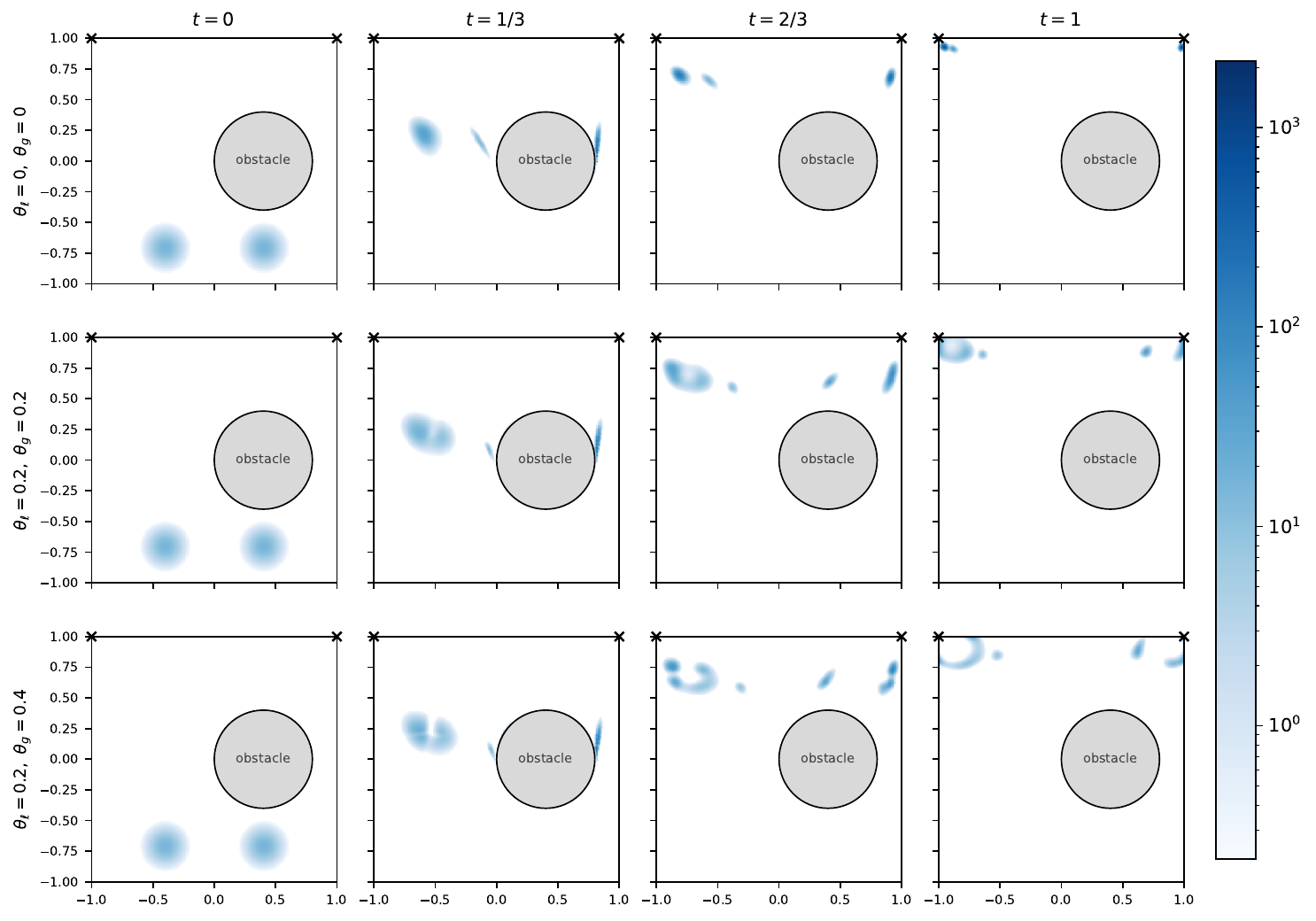}
\caption{Computed densities
 at $t_k=0,\frac{1}{3},\frac{2}{3},1$  for the three pairs $(\theta_\ell,\theta_g)$, in logarithmic scale. The crosses are the destinations $z_\pm$.}
\label{fig:obstacle}
\end{figure}

We consider three pairs $(\theta_\ell,\theta_g)$: $(0,0)$, without interaction, $(0.2,0.2)$, and $(0.2,0.4)$, with a stronger aversion to crowding at the final time. Table~\ref{tab:obstacle} reports the above quantities, and Figure~\ref{fig:obstacle} shows the computed densities at times $0,\frac13,\frac23,1$.

\begin{table}[ht]
\caption{Two destinations and an obstacle. $N_{\rm br}$ is the total number of best responses in the three stages of fictitious play, and $\mathcal{R}$ is the final residual \eqref{eq:residual}.}
\label{tab:obstacle}
\centering\footnotesize
\begin{tabular}{ccrcccccc}
\toprule
$\theta_\ell$ & $\theta_g$ & $N_{\rm br}$ & $\mathcal{R}$ & $P_-$ & $P_{z_-}$ & $P_{z_+}$ & $Q_T$ & $D_T$\\
\midrule
$0$ & $0$ & 41 & $9.52\times 10^{-4}$ & 0.547 & 0.001 & 0.003 & 1.980 & 0.086\\
$0.2$ & $0.2$ & 105 & $9.92\times 10^{-4}$ & 0.522 & 0.185 & 0.144 & 1.522 & 0.120\\
$0.2$ & $0.4$ & 899 & $9.99\times 10^{-4}$ & 0.520 & 0.224 & 0.226 & 1.178 & 0.156\\
\bottomrule
\end{tabular}
\end{table}

For $\theta_\ell=\theta_g=0$, the agents starting near $y_+$ go around the obstacle on both sides, and some of them end close to $z_-$, so that $P_->\frac{1}{2}$.
For $\theta_\ell,\theta_g>0$, a positive fraction of the population ends close to $z_\pm$, mostly at the corner nodes, where this mass is hardly visible in Figure~\ref{fig:obstacle}.
Moreover, since $\nabla G_\sigma(0)=0$, the coupling hardly distinguishes positions at distances much smaller than $\sigma$, and the computed terminal distributions concentrate on a few clusters and rings, separated by distances of order $\sigma$. Recall that Theorem~\ref{teo 4.2} gives the convergence of the marginals in $\dd_1$, and the limit may be singular.
Finally, we see that the number of fictitious play iterations increases with the interaction.

\subsection{A displacement monotone coupling}\label{ssec:displacement}

In Subsection~\ref{ssec:monotone}, for Lasry--Lions monotone couplings, the discrete equilibrium is unique for every $n$ and fictitious play converges to it. Under the displacement monotonicity assumptions of Theorem~\ref{prop:uniqueness}(iii), the continuous equilibrium is unique, but, in general, neither the uniqueness of the discrete equilibria nor the convergence of fictitious play is guaranteed. To our knowledge, the available convergence results for learning procedures in finite mean field games rely on Lasry--Lions monotonicity, on a potential structure, or on a contraction property, none of which holds for general displacement monotone couplings. Uniqueness of the discrete equilibria is not needed for the convergence as $n\to\infty$, since Remark~\ref{rm:convergence_unique_marginals}{\rm(i)} applies to any choice of discrete equilibria. In this subsection, we show that two algorithms, the Picard iteration $\mathsf{M}^{q+1}=\operatorname{br}_n(\mathsf{M}^q)$ and fictitious play \eqref{eq:fp}, converge to discrete equilibria for a particular class of displacement monotone couplings.

Let $\Omega$ be convex, let $\ell$ have the separable form \eqref{eq:ell_separable}, with $\ell_0$ as in Theorem~\ref{prop:uniqueness}(iii), and let
\begin{equation}\label{eq:dm-cost}
f(t,x,\mu)=U(t,x)+\frac{\kappa_\ell}{2}\big|x-\langle\mu\rangle\big|^2,\qquad g(x,\mu)=U_T(x)+\frac{\kappa_g}{2}\big|x-\langle\mu\rangle\big|^2,
\end{equation}
where $\langle\mu\rangle:=\int_{\overline{\Omega}}y\,\mathrm{d}\mu(y)$, $\kappa_\ell,\kappa_g\ge0$, $\kappa_\ell+\kappa_g>0$, and $U(t,\cdot)$ and $U_T$ are convex and admit $C^1$ extensions to a neighborhood of $\ov\Omega$, with $D_xU$ continuous in $(t,x)$. Each agent is attracted by the mean of the population, during the motion if $\kappa_\ell>0$ and at the final time if $\kappa_g>0$. Since $\int|x-y|^2\,\mathrm{d}\mu(y)=|x-\langle\mu\rangle|^2+\int|y-\langle\mu\rangle|^2\,\mathrm{d}\mu(y)$, the couplings in \eqref{eq:dm-cost} coincide, up to terms which do not depend on $x$, with those of Example~\ref{ex:2.1}(iii) with $K(z)=\frac{\kappa_\ell}{2}|z|^2$ and $K_T(z)=\frac{\kappa_g}{2}|z|^2$ for the running and terminal costs, respectively. Directly, given $\mu_1,\mu_2\in\mathcal{P}(\overline{\Omega})$ and $\pi\in\C(\mu_1,\mu_2)$, the convexity of $U(t,\cdot)$ and Jensen's inequality yield
\[
\int\big(D_xf(t,x_1,\mu_1)-D_xf(t,x_2,\mu_2)\big)\cdot(x_1-x_2)\,\mathrm{d}\pi\ge\kappa_\ell\int|x_1-x_2|^2\,\mathrm{d}\pi-\kappa_\ell\big|\langle\mu_1\rangle-\langle\mu_2\rangle\big|^2\ge0,
\]
and similarly for $g$, i.e.\ $f(t,\cdot,\cdot)$ and $g$ are displacement monotone. By Theorem~\ref{prop:uniqueness}(iii), there exists a unique constrained MFG equilibrium. On the other hand, $\int(f(t,x,\mu_1)-f(t,x,\mu_2))\,\mathrm{d}(\mu_1-\mu_2)(x)=-\kappa_\ell|\langle\mu_1\rangle-\langle\mu_2\rangle|^2$, and similarly for $g$, so that the couplings are Lasry--Lions antimonotone, and Theorem~\ref{prop:uniqueness}(i)--(ii) and the uniqueness part of Theorem~\ref{teo 4.1} do not apply.

Since $f(t,x,\mu)=U(t,x)+\frac{\kappa_\ell}{2}|x|^2-\kappa_\ell\langle\mu\rangle\cdot x+\frac{\kappa_\ell}{2}|\langle\mu\rangle|^2$, $g$ has the same structure, and the last term does not depend on $x$, $\operatorname{br}_n(M)$ depends on $M$ only through the means $\langle M_k\rangle$, $k\in I$, where $I:=\{0,\dots,n-1\}$ if $\kappa_g=0$, $I:=\{n\}$ if $\kappa_\ell=0$, and $I:=\{0,\dots,n\}$ otherwise. For $c=(c_k)_{k\in I}\in(\mathbb{R}^d)^{|I|}$, let $\mathcal{V}^c$ and $M^c$ be given by \eqref{eq:4.2}--\eqref{eq:4-best-response} with $f(t_k,x,M_k)$ replaced by $U(t_k,x)+\frac{\kappa_\ell}{2}|x|^2-\kappa_\ell c_k\cdot x$ and $g(x,M_n)$ replaced by $U_T(x)+\frac{\kappa_g}{2}|x|^2-\kappa_gc_n\cdot x$, where the terms involving $c_k$ are omitted if $k\notin I$, and set $\Psi(c)_k:=\langle M^c_k\rangle$ for $k\in I$. In other words, $M^c$ is the best response when the mean $\langle\mu\rangle$ in \eqref{eq:dm-cost} is replaced by the prescribed vectors $c_k$. Since each $\Psi(c)_k$ is the mean of a probability measure on $X_n\subset\overline{\Omega}$ and $\overline{\Omega}$ is convex, $\Psi$ takes values in $\overline{\Omega}^{|I|}$. Moreover, by Proposition~\ref{prop:fixed-point-equivalence}, $M$ is an equilibrium marginal flow if and only if $M=M^c$ with $\Psi(c)=c$.

Set $w_k:=\kappa_\ell\Delta t_n$ for $k\in I\setminus\{n\}$, $w_n:=\kappa_g$ if $n\in I$, and $W(c):=\sum_xM^n_0(x)\mathcal{V}^c_0(x)$. By Lemma~\ref{lem:fixed-flow-optimal-law} and Proposition~\ref{prop:fixed-flow-recursions}{\rm(iv)}, $W(c)$ is the minimum over $\mathcal L_n$ of the regularized cost with the above replacements. For each $\eta\in\mathcal L_n$ this cost is affine in $c$, with linear part $-\sum_{k\in I}w_kc_k\cdot\langle M_k^\eta\rangle$. Its unique minimizer has marginal flow $M^c$. Hence $W$ is concave and, by Danskin's theorem~\cite{Danskin66}, $\nabla_{c_k}W(c)=-w_k\Psi(c)_k$. Therefore, the discrete equilibria are in one-to-one correspondence with the critical points of
\begin{equation}\label{eq:dm-G}
G(c):=\frac12\sum_{k\in I}w_k|c_k|^2+W(c),\qquad \nabla_{c_k}G(c)=w_k\big(c_k-\Psi(c)_k\big),\quad k\in I.
\end{equation}
Moreover, $G$ and $\Psi$ are real analytic on $(\mathbb{R}^d)^{|I|}$, since $\mathcal{V}^c$ and $M^c$ are obtained from affine functions of $c$ by finitely many sums, products, quotients, exponentials and logarithms of positive quantities.

Let $D$ be the diagonal operator $(Dc)_k:=w_kc_k$, and let $\underline{w}$ and $\overline{w}$ be the minimum and the maximum of the weights $w_k$, $k\in I$. The Picard iteration $c^{q+1}:=\Psi(c^q)$ is the iteration $\mathsf{M}^{q+1}=\operatorname{br}_n(\mathsf{M}^q)$ written on the means. By \eqref{eq:dm-G}, it is the gradient method $c^{q+1}=c^q-D^{-1}\nabla G(c^q)$. We now turn to fictitious play. Recall that, given $\overline{\mathsf{M}}^1\in\mathcal{M}_n$, \eqref{eq:fp} defines $\mathsf{M}^{q+1}=\operatorname{br}_n(\overline{\mathsf{M}}^q)$ and $\overline{\mathsf{M}}^{q+1}=\frac{q}{q+1}\overline{\mathsf{M}}^q+\frac1{q+1}\mathsf{M}^{q+1}$. Since $\operatorname{br}_n(\overline{\mathsf{M}}^q)=M^{\bar c^q}$, with $\bar c^q_k:=\langle\overline{\mathsf{M}}^q_k\rangle$ for $k\in I$, and the mean is linear, the means $\bar c^q$ satisfy
\begin{equation}\label{eq:dm-FP}
\bar c^{q+1}=\frac{q}{q+1}\bar c^q+\frac1{q+1}\Psi(\bar c^q)=\bar c^q-\beta_qD^{-1}\nabla G(\bar c^q),\qquad \beta_q:=\frac{1}{q+1},
\end{equation}
i.e.\ it is a gradient method whose steps $\beta_q$ decrease like $1/q$. The sequences $(c^q)_q$, generated by the Picard iteration, and $(\bar c^q)_q$, generated by fictitious play, stay in the convex set $\overline{\Omega}^{|I|}$ from $q=1$ on. To prove their convergence, we use \cite[Theorem~3.2]{AMA2005}: if $\mathcal{G}$ is real analytic and a sequence $(x_q)$ satisfies, for some $\sigma>0$ and all $q$ large enough,
\begin{equation}\label{eq:dm-AMA}
\mathcal{G}(x_q)-\mathcal{G}(x_{q+1})\ge\sigma|\nabla\mathcal{G}(x_q)|\,|x_{q+1}-x_q|,\qquad \mathcal{G}(x_{q+1})=\mathcal{G}(x_q)\ \Rightarrow\ x_{q+1}=x_q,
\end{equation}
then either $|x_q|\to\infty$ or $(x_q)$ converges.

For the Picard iteration, the concavity of $W$ and $\nabla_{c_k}W(c^q)=-w_kc^{q+1}_k$ give $W(c^{q+1})\le W(c^q)-\sum_kw_k\,c^{q+1}_k\cdot(c^{q+1}_k-c^q_k)$, and therefore
\[
G(c^{q+1})\le G(c^q)-\frac12\sum_{k\in I}w_k|c^{q+1}_k-c^q_k|^2\le G(c^q)-\frac{\underline{w}}{2}|c^{q+1}-c^q|^2\le G(c^q)-\frac{\underline{w}}{2\overline{w}}|\nabla G(c^q)|\,|c^{q+1}-c^q|,
\]
since $|\nabla G(c^q)|=|D(c^q-c^{q+1})|\le\overline{w}|c^{q+1}-c^q|$. Thus the first condition in \eqref{eq:dm-AMA} holds with $\sigma=\underline{w}/(2\overline{w})$, and the second one follows from the first inequality, since all the weights $w_k$ are positive. Since $(c^q)_{q\ge1}$ is bounded, $c^q\to\hat c$, and $\nabla G(c^q)=D(c^q-c^{q+1})\to0$ gives $\nabla G(\hat c)=0$.

For fictitious play, $\nabla G$ is Lipschitz on $\overline{\Omega}^{|I|}$, with some constant $L$, and the descent lemma (see, e.g.,~\cite[Lemma~1.2.3]{Nesterov}), together with $\nabla G\cdot D^{-1}\nabla G\ge|\nabla G|^2/\overline{w}$ and $|D^{-1}\nabla G|\le|\nabla G|/\underline{w}$, gives
\[
G(\bar c^{q+1})\le G(\bar c^q)-\beta_q\Big(\frac{1}{\overline{w}}-\frac{L\beta_q}{2\underline{w}^2}\Big)|\nabla G(\bar c^q)|^2 .
\]
For $q$ large enough that $L\beta_q\overline{w}\le\underline{w}^2$, using $|\bar c^{q+1}-\bar c^q|\le\beta_q|\nabla G(\bar c^q)|/\underline{w}$, we obtain
\[
G(\bar c^q)-G(\bar c^{q+1})\ge\frac{\beta_q}{2\overline{w}}|\nabla G(\bar c^q)|^2\ge\frac{\underline{w}}{2\overline{w}}|\nabla G(\bar c^q)|\,|\bar c^{q+1}-\bar c^q|,
\]
and equality $G(\bar c^{q+1})=G(\bar c^q)$ forces $\nabla G(\bar c^q)=0$, i.e.\ $\bar c^{q+1}=\bar c^q$. Hence $\bar c^q\to\hat c$ for some $\hat c$. Summing the previous inequality, we get $\sum_q\beta_q|\nabla G(\bar c^q)|^2<\infty$. Since $\sum_q\beta_q=\infty$ and, by continuity, $|\nabla G(\bar c^q)|\to|\nabla G(\hat c)|$, we deduce that $\nabla G(\hat c)=0$.

In each case, denoting the corresponding limit by $\hat c$, we have $\Psi(\hat c)=\hat c$. Hence $M^{\hat c}$ solves~\eqref{eq:4-marginal-fixed-point}, and the continuity of $c\mapsto M^c$ gives $M^{c^q}\to M^{\hat c}$ for the Picard iteration and $M^{\bar c^q}\to M^{\hat c}$ for fictitious play, possibly with different limits. Since $\overline{\mathsf{M}}^q$ is a Ces\`aro average of $\overline{\mathsf{M}}^1$ and of the flows $M^{\bar c^j}$, it also converges to $M^{\hat c}$. Under the hypotheses of Theorem~\ref{teo 4.2}, uniqueness of the continuous equilibrium and Remark~\ref{rm:convergence_unique_marginals}{\rm(i)} imply that the interpolated laws of these discrete equilibria converge to the continuous equilibrium as $n\to\infty$.

We present two examples within this framework. In the first one, the coupling acts on the running cost ($\kappa_\ell>0$, $\kappa_g=0$), the equilibrium is explicit, and we use it to measure the errors and to compare the Picard iteration with fictitious play. In the second one, the coupling acts only on the terminal cost ($\kappa_\ell=0$, $\kappa_g>0$), and the discretization is chosen so that Problem~\ref{problem 4.1} has at least $n+1$ solutions for every $n\geq6$. The Picard iteration then converges to different discrete equilibria depending on the initial guess while, by Remark~\ref{rm:convergence_unique_marginals}{\rm(i)}, all of them converge to the unique continuous equilibrium as $n\to\infty$.

\smallskip

\noindent\emph{A two-dimensional example.}
Let $\Omega=B(0,1)\subset\mathbb{R}^2$, $T=1$, $A=\overline{B}(0,2)$, let $m_0$ be the uniform distribution on $B(c_0,\rho_0)$, with $c_0=(-0.3,0.2)$ and $\rho_0=\frac12$, and consider \eqref{eq:dm-cost} with $\ell_0(t,x,a)=\frac12|a|^2$, $U\equiv0$, $U_T\equiv0$, $\kappa_\ell=\kappa=2$ and $\kappa_g=0$, i.e.
\[
\ell(t,x,a,\mu)=\frac12|a|^2+\frac{\kappa}{2}\big|x-\langle\mu\rangle\big|^2,\qquad g\equiv0 .
\]
Here $I=\{0,\dots,n-1\}$ and $w_k=\kappa\Delta t_n$ for all $k$, so that the Picard iteration is the gradient method $c^{q+1}=c^q-(\kappa\Delta t_n)^{-1}\nabla G(c^q)$, and $\beta_qD^{-1}=((q+1)\kappa\Delta t_n)^{-1}\operatorname{Id}$ in \eqref{eq:dm-FP}, where $\operatorname{Id}$ denotes the identity matrix.

The equilibrium is explicit. Set
\[
\varphi(t):=\frac{\cosh(\sqrt{\kappa}(T-t))}{\cosh(\sqrt{\kappa} T)},\qquad
P(t):=\sqrt{\kappa}\tanh(\sqrt{\kappa}(T-t)),
\]
and let $m$ be such that $\langle m(t)\rangle=c_0$ for all $t$. Given $(t,x)\in[0,T)\times\ov\Omega$, the curve
$\gamma_{t,x}(s)=c_0+\frac{\varphi(s)}{\varphi(t)}(x-c_0)$ satisfies $\gamma_{t,x}(t)=x$,
$\ddot\gamma_{t,x}=\kappa(\gamma_{t,x}-c_0)$ and $\dot\gamma_{t,x}(T)=0$. An
integration by parts, using the same quadratic cost on $\RR^2\times\RR^2$, gives
$J_{t,m}(\gamma_{t,x}+\eta)-J_{t,m}(\gamma_{t,x})=\int_t^T(\frac{1}{2}|\dot\eta|^2+\frac{\kappa}{2}|\eta|^2)\dd s$
for every Lipschitz $\eta$ with $\eta(t)=0$, so that $\gamma_{t,x}$ is the unique
minimizer among Lipschitz curves in $\mathbb{R}^2$. Since $\gamma_{t,x}$ takes values
in the segment $[x,c_0]$ and $|\dot\gamma_{t,x}|\leq P(t)|x-c_0|<1.71$, we have
$\gamma_{t,x}\in\Gamma_{t,x}$, and, since $\varphi'/\varphi=-P$, its cost is
$\frac{1}{2}P(t)|x-c_0|^2$. Since $\varphi(0)=1$, the optimal trajectories starting
at time $0$ are $\gamma_{0,y}(s)=c_0+\varphi(s)(y-c_0)$, and these homotheties preserve
the mean of $m_0$. Hence the flow $m^*(s):=(c_0+\varphi(s)(\cdot-c_0))_{\#}m_0$ has mean
$c_0$ and is generated by optimal trajectories, so that $(y\mapsto\gamma_{0,y})_{\#}m_0$ is an equilibrium. By
uniqueness, $m^*(s)$ is the uniform distribution on $B(c_0,\rho_0\varphi(s))$ and
$v^{m^*}(t,x)=\frac{1}{2}P(t)|x-c_0|^2$. The state and velocity constraints are
inactive, so that this example concerns the monotonicity structure rather than the
geometry.

We take $\Delta t_n=1/n$, $L_n=2\lceil n^{3/2}/4\rceil$, $h_n=1/L_n$, $X_n=(h_n\mathbb{Z}^2)\cap\overline{\Omega}$,
and $\varepsilon_n=0.03(\Delta t_n)^2$. Rounding the coordinates of $(1-h_n/\sqrt2)x$ to the closest multiples of $h_n$, we see that \eqref{eq:3.5} holds with $\Delta x_n=\sqrt2h_n$, so that $\Delta x_n/\Delta t_n\to0$, and \eqref{eq:entropy-rate} holds. For the grids considered here, since $\operatorname{supp}(m_0)$ lies at a positive distance from $\partial\Omega$, the Voronoi cells of the nodes charged by $m_0$ are the squares $x+[-h_n/2,h_n/2]^2$, whose $m_0$-masses are approximated using $16\times16$ midpoints and then normalized to give $M_0^n$. We run the Picard iteration from the constant initial guess $c^0_k\equiv(0.6,-0.5)$ until $\max_k|\Psi(c^q)_k-c^q_k|\le10^{-12}$, and we report the residual \eqref{eq:residual} of the computed flow $M$ and the errors
\[
E^n_v:=\max_{k,x}\Big|\mathcal V^M_k(x)-\frac12P(t_k)|x-c_0|^2\Big|,\qquad
E^n_s:=\max_k\Big|s(M_k)-\frac{\rho_0\varphi(t_k)}{\sqrt2}\Big|,
\]
where $s(\mu):=(\int|x-\langle\mu\rangle|^2\,\mathrm{d}\mu)^{1/2}$, so that $s(m^*(t))=\rho_0\varphi(t)/\sqrt2$. Since $s$ is continuous with respect to $\dd_1$, Remark~\ref{rm:convergence_unique_marginals}{\rm(i)} and \eqref{eq:grid-marginal-convergence} show that $E^n_s\to0$ for exact discrete equilibria, and $E^n_v\to0$ by \eqref{eq:4-value-convergence}, whose proof applies on $X_n$.

\begin{table}[ht]
\centering
\caption{Displacement monotone coupling. $d_n:=\max_x|\SS^n(x)|$, $N_{\rm it}$ is the number of Picard iterations, and $\mathcal{R}^n$ is the residual \eqref{eq:residual}.}\label{tab:dm}
\begin{tabular}{rrrrccccc}
\toprule
$n$ & $|X_n|$ & $d_n$ & $N_{\rm it}$ & $\mathcal{R}^n$ & $E^n_v$ & Order & $E^n_s$ & Order\\
\midrule
27 & 16241 & 89 & 33 & $1.6\times10^{-11}$ & $3.919\times10^{-2}$ & -- & $3.219\times10^{-2}$ & --\\
54 & 125629 & 177 & 33 & $3.4\times10^{-11}$ & $1.969\times10^{-2}$ & 0.99 & $1.775\times10^{-2}$ & 0.86\\
81 & 420801 & 253 & 34 & $1.7\times10^{-11}$ & $1.318\times10^{-2}$ & 0.99 & $1.247\times10^{-2}$ & 0.87\\
108 & 992173 & 341 & 34 & $2.1\times10^{-11}$ & $9.881\times10^{-3}$ & 1.00 & $9.509\times10^{-3}$ & 0.94\\
\bottomrule
\end{tabular}
\end{table}

\begin{figure}[ht]
\centering
\includegraphics[width=\textwidth]{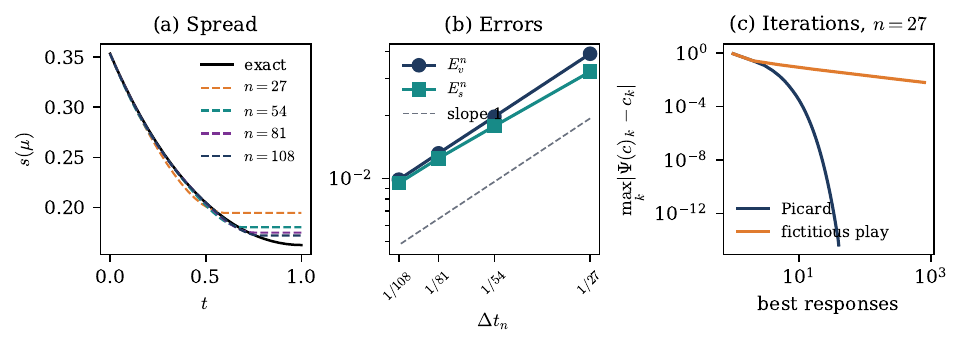}
\caption{ (a) Spread $s(M_k)$ of the computed equilibria (dashed) and $s(m^*(t))$ (solid). (b) Errors $E_v^n$ and $E_s^n$. (c) $\max_k|\Psi(c)_k-c_k|$ along the Picard iteration and along fictitious play, for $n=27$.}
\label{fig:attraction}
\end{figure}

By Table~\ref{tab:dm}, the Picard iteration meets the stopping criterion in at most $34$ iterations, and the residual is at most $3.4\times10^{-11}$. The observed orders between $n=27$ and $n=108$ are $0.99$ for $E^n_v$ and $0.88$ for $E^n_s$. Figure~\ref{fig:attraction}(a) shows that $s(M_k)$ stops decreasing before $T$: the exact speeds $|\varphi'(t)||x-c_0|$ tend to zero as $t\to T$, while the nonzero discrete speeds are at least $h_n/\Delta t_n\approx2(\Delta t_n)^{1/2}$. Finally, for $n=27$, the Picard iteration reaches $\max_k|\Psi(c^q)_k-c^q_k|\le10^{-10}$ after $29$ best responses, whereas fictitious play still has $\max_k|\Psi(\bar c^q)_k-\bar c^q_k|\approx6.4\times10^{-3}$ after $800$ best responses (Figure~\ref{fig:attraction}(c)).

\smallskip
\noindent\emph{An example with multiple discrete equilibria.}
Let $\Omega=(-1,1)$, $T=1$, $A=[-1,1]$, $m_0=\delta_0$, and consider \eqref{eq:dm-cost} with $\ell_0(t,x,a)=\frac12a^2$, $U\equiv0$, $\kappa_\ell=0$, $U_T(x)=-\lambda x$ and $\kappa_g=\kappa$, i.e.
\[
\ell(t,x,a,\mu)=\frac12a^2,\qquad g(x,\mu)=-\lambda x+\frac{\kappa}{2}\big|x-\langle\mu\rangle\big|^2,\qquad \lambda=\frac12,\quad\kappa=1 .
\]
Each agent is rewarded for ending on the right, and is attracted at the final time by the mean of the population. Given a flow $m$ with $\langle m(1)\rangle=c$, Jensen's inequality shows that the optimal trajectory starting at $0$ is $t\mapsto ty$, where $y=(\lambda+\kappa c)/(1+\kappa)$ minimizes $\frac12y^2+g(y,m(1))$; it is admissible, since $|y|\le\frac34$. The consistency condition $c=y$ gives $c=\lambda$. Hence the unique equilibrium is $\xi^*=\delta_{\gamma^*}$, with $\gamma^*(t)=t/2$, and, in the same way, its value function is
\[
v(t,x)=\frac{1-t}{2}\,a^2+g\big(x+(1-t)a,\delta_{1/2}\big),\qquad a:=\min\Big\{\frac{1-x}{2-t},1\Big\},\quad t<1 .
\]

We take $\Delta t_n=1/n$, $q_n=1/(2n+1)$, $h_n=q_n\Delta t_n$, $X_n=h_n\mathbb{Z}\cap[-1,1]$, $\SS^n(x)=\{y\in X_n : |y-x|\le\Delta t_n\}$, $\varepsilon_n=h_n^2/n^2$ and $M^n_0=\delta_0$. Then \eqref{eq:3.5} holds with $\Delta x_n=h_n/2$, $\Delta x_n/\Delta t_n=q_n/2\to0$, and \eqref{eq:entropy-rate} holds. The discrete velocities are the multiples of $q_n$, and $\lambda=(n+\frac12)q_n$, i.e.\ the optimal velocity $\frac12$ lies exactly halfway between the discrete velocities $nq_n$ and $(n+1)q_n$. Since $\frac12a^2-\lambda a=-\frac{\lambda^2}{2}+\frac12(a-\lambda)^2$, all the discrete paths which only use these two velocities have the same cost, apart from the coupling term $\frac\kappa2|\gamma_n-c|^2$, and they end at the $n+1$ nodes
\[
y_k:=\frac12-\frac{q_n}{2}+kh_n,\qquad k=0,\dots,n .
\]
One can prove that, for $n\ge6$, Problem~\ref{problem 4.1} has at least $n+1$ solutions, whose terminal distributions concentrate at the nodes $y_k$ (see Proposition~\ref{prop:multiple} in Appendix~\ref{app:multiple}).

\begin{figure}[ht]
\centering
\includegraphics[width=0.72\textwidth]{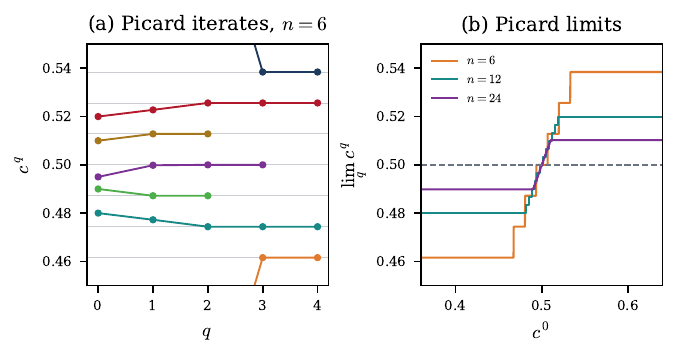}
\caption{Subsection~\ref{ssec:displacement}: example with multiple discrete equilibria. (a) Picard iterates for $n=6$, from $c^0=0$, $0.48$, $0.49$, $0.495$, $0.51$, $0.52$ and $1$ (from bottom to top). The horizontal lines mark the nodes $y_0,\dots,y_6$, and the iterates from $c^0=0$ and $c^0=1$ enter the window at $q=3$. (b) Limit of the Picard iteration as a function of the initial guess $c^0$, for $n=6,12,24$. The dashed line marks the terminal position $\frac12$ of the continuous equilibrium.}\label{fig:multi}
\end{figure}

Here $I=\{n\}$, so that $\Psi$ is a real function, which can be computed exactly as in Step~1 of the proof of Proposition~\ref{prop:multiple}, and its fixed points correspond to the discrete equilibria. We run the Picard iteration from different initial guesses $c^0$, until $|\Psi(c^q)-c^q|\le10^{-12}$. In all the cases, the limit belongs to one of the intervals $I_k$ of the proof of Proposition~\ref{prop:multiple}, so that, by Step~3 of that proof, the corresponding terminal distribution is almost entirely concentrated at the node $y_k$, and different initial guesses lead to different equilibria. Figure~\ref{fig:multi}(a) shows the iterates for $n=6$ from seven initial guesses, whose limits belong to the seven intervals $I_0,\dots,I_6$, and Figure~\ref{fig:multi}(b) shows the limit of the Picard iteration as a function of the initial guess, for $n=6,12,24$. For $n=24$, Table~\ref{tab:multi} reports, for several initial guesses, the index $k$ of the equilibrium reached, the number of Picard iterations, and the errors
\[
E^n_m:=\max_{0\le k\le n}\dd_1\big(M_k,\delta_{t_k/2}\big),\qquad E^n_v:=\max_{k,x}\big|\mathcal{V}^M_k(x)-v(t_k,x)\big| .
\]
Up to round-off errors, the terminal distributions of the computed equilibria are the Dirac masses $\delta_{y_k}$, so that $\dd_1(M_n,\delta_{1/2})=|y_k-\frac12|$, and $E^n_m$ coincides with this distance except for the two equilibria closest to $\frac12$. In agreement with Remark~\ref{rm:convergence_unique_marginals}{\rm(i)}, all these equilibria converge to the continuous one as $n\to\infty$. In particular, by the proof of Proposition~\ref{prop:multiple}, every equilibrium whose terminal mean belongs to $I_k$ satisfies $\dd_1(M_n,\delta_{1/2})\le|y_k-\frac12|+2\zeta_n\le\frac{q_n}2+2\zeta_n$.

\begin{table}[ht]
\centering
\caption{Subsection~\ref{ssec:displacement}: example with multiple discrete equilibria, $n=24$. For each initial guess $c^0$, $k$ is the index of the node $y_k$ at which the terminal distribution obtained by Picard iteration is almost entirely concentrated, and $N_{\rm it}$ is the number of Picard iterations.}\label{tab:multi}
\begin{tabular}{lrcrcc}
\toprule
$c^0$ & $k$ & $|y_k-\frac12|$ & $N_{\rm it}$ & $E^n_m$ & $E^n_v$\\
\midrule
0 & 0 & $1.020\times 10^{-2}$ & 5 & $1.020\times 10^{-2}$ & $1.525\times 10^{-2}$\\
0.491 & 1 & $9.354\times 10^{-3}$ & 1 & $9.354\times 10^{-3}$ & $1.399\times 10^{-2}$\\
0.494 & 5 & $5.952\times 10^{-3}$ & 1 & $5.952\times 10^{-3}$ & $8.911\times 10^{-3}$\\
0.497 & 8 & $3.401\times 10^{-3}$ & 2 & $3.401\times 10^{-3}$ & $5.096\times 10^{-3}$\\
0.4995 & 11 & $8.503\times 10^{-4}$ & 1 & $9.490\times 10^{-4}$ & $1.275\times 10^{-3}$\\
0.5005 & 13 & $8.503\times 10^{-4}$ & 1 & $9.490\times 10^{-4}$ & $1.276\times 10^{-3}$\\
0.503 & 16 & $3.401\times 10^{-3}$ & 2 & $3.401\times 10^{-3}$ & $5.108\times 10^{-3}$\\
0.506 & 19 & $5.952\times 10^{-3}$ & 1 & $5.952\times 10^{-3}$ & $8.946\times 10^{-3}$\\
0.509 & 23 & $9.354\times 10^{-3}$ & 1 & $9.354\times 10^{-3}$ & $1.407\times 10^{-2}$\\
1 & 24 & $1.020\times 10^{-2}$ & 5 & $1.020\times 10^{-2}$ & $1.536\times 10^{-2}$\\
\bottomrule
\end{tabular}
\end{table}

\appendix\section{Auxiliary results}
\subsection{Uniqueness by displacement monotonicity}
In this section, we establish a uniqueness result for constrained
Lagrangian equilibria under a displacement monotonicity condition
that allows for nonseparable running costs.

For the running cost, we need the following phase-space version of
displacement monotonicity. Set $E:=\ov\Omega\times A$ and let
$\mathrm p_x\colon E\to\ov\Omega$ be the projection onto the state variable.
We assume that $\ell$ and $g$ admit $C^1$ extensions with
respect to $(x,a)$ and $x$, respectively, to open neighborhoods of the relevant
compact sets, that their derivatives are continuous with respect to all their
variables, and that there exists $c_{\ell}>0$ such that, for every
$t\in[0,T]$, $\nu_1,\nu_2\in\P(E)$, and
$\boldsymbol\pi\in\C(\nu_1,\nu_2)$, setting
$\mu_i:=(\mathrm p_x)_{\#}\nu_i$, one has
\begin{multline}
\int_{E^2}
\Big[
\bigl(D_x\ell(t,x_1,a_1,\mu_1)
      -D_x\ell(t,x_2,a_2,\mu_2)\bigr)\cdot(x_1-x_2)
\\
+\bigl(D_{a}\ell(t,x_1,a_1,\mu_1)
      -D_{a}\ell(t,x_2,a_2,\mu_2)\bigr)\cdot(a_1-a_2)
\Big]
\dd\boldsymbol\pi\geq c_{\ell}\int_{E^2}|a_1-a_2|^2 \dd\boldsymbol\pi.
\label{eq:strong_lagrangian_displacement_monotonicity}
\end{multline}
We also assume that $g$ is displacement monotone, i.e.,
\begin{equation}
\int_{\ov\Omega\times\ov\Omega}
\bigl(D_xg(x_1,\mu_1)-D_xg(x_2,\mu_2)\bigr)
\cdot(x_1-x_2)\dd\pi(x_1,x_2)\geq0
\label{eq:terminal_displacement_monotonicity}
\end{equation}
for every $\mu_1,\mu_2\in\P(\ov\Omega)$ and every
$\pi\in\C(\mu_1,\mu_2)$.

We assume in the following theorem that $\Omega$ is
convex, so that the linear interpolation of two admissible trajectories
with the same initial point preserves the state constraint.

\begin{theorem}
Assume \textbf{(H)} and suppose, in addition, that $\Omega$ is convex, that
the regularity conditions stated above hold, and that
\eqref{eq:strong_lagrangian_displacement_monotonicity} and
\eqref{eq:terminal_displacement_monotonicity} hold. Then there exists at most
one constrained mean field game equilibrium for each initial distribution $m_0\in\P(\ov\Omega)$.
\label{th:uniqueness_displacement_monotonicity}
\end{theorem}

\begin{proof}
Let $\xi^1,\xi^2\in\P(\Gamma_{\operatorname{Lip},A})$ be two equilibria with
initial distribution $m_0$, and set
$$
m_i(t):=(e_t)_{\#}\xi^i,
\qquad i=1,2,\quad t\in[0,T],
$$
where $e_t(\gamma):=\gamma(t)$. Since
$(e_0)_{\#}\xi^1=(e_0)_{\#}\xi^2=m_0$, the disintegration theorem yields
Borel families $\{\xi_x^i\}_{x\in\ov\Omega}$ such that $\xi^i=\displaystyle\int_{\ov\Omega}\xi_x^i\dd m_0(x)$ and $
\xi_x^i\{\gamma\,|\,\gamma(0)=x\}=1$ for $m_0$-a.e. $x$. Define a transport plan between the two equilibrium measures by
\begin{equation}
\boldsymbol\eta(\dd\gamma_1,\dd\gamma_2)
:=\int_{\ov\Omega}
\xi_x^1(\dd\gamma_1)\xi_x^2(\dd\gamma_2)\dd m_0(x).
\label{eq:coupling_equilibrium_trajectories}
\end{equation}
Its marginals are $\xi^1$ and $\xi^2$, and
\begin{equation}
\gamma_1(0)=\gamma_2(0)
\quad\text{for $\boldsymbol\eta$-a.e. }(\gamma_1,\gamma_2).
\label{eq:coupled_same_initial_position}
\end{equation}

For $\eps\in[0,1]$, let $\gamma_1^{\eps}:=(1-\eps)\gamma_1+\eps\gamma_2$. Since $\ov\Omega$ and $A$ are convex,~\eqref{eq:coupled_same_initial_position}
implies that $\gamma_1^{\eps}$ is an admissible competitor for $\gamma_1$.
Indeed, its initial point is $\gamma_1(0)$, its values belong to
$\ov\Omega$, and $\dot\gamma_1^{\eps}=(1-\eps)\dot\gamma_1+\eps\dot\gamma_2\in A$ a.e. in $[0,T]$. Since $\gamma_1$ is optimal for the flow $m_1$, differentiating the
corresponding cost at $\eps=0^+$ gives, for
$\boldsymbol\eta$-a.e. $(\gamma_1,\gamma_2)$,
\begin{multline}
0\leq \int_0^TD_x\ell(t,\gamma_1(t),\dot\gamma_1(t),m_1(t)) \cdot(\gamma_2(t)-\gamma_1(t))\dd t\\
+\int_0^T
D_{a}\ell(t,\gamma_1(t),\dot\gamma_1(t),m_1(t))\cdot(\dot\gamma_2(t)-\dot\gamma_1(t))\dd t
+D_xg(\gamma_1(T),m_1(T))
\cdot(\gamma_2(T)-\gamma_1(T)).
\label{eq:first_variation_displacement_one}
\end{multline}
Interchanging the indices gives the analogous inequality for $\gamma_2$.
For $i=1,2$, set
\[
L_x^i(t):=D_x\ell(t,\gamma_i(t),\dot\gamma_i(t),m_i(t)),
\qquad
L_{a}^i(t):=D_{a}\ell(t,\gamma_i(t),\dot\gamma_i(t),m_i(t)),
\]
and $G_x^i:=D_xg(\gamma_i(T),m_i(T))$. Adding the two inequalities and
integrating with respect to $\boldsymbol\eta$ yields
\begin{multline}
0\leq-\int_0^T\int_{\Gamma_{\operatorname{Lip},A}^2} \Big[
\bigl(L_x^1(t)-L_x^2(t)\bigr)\cdot(\gamma_1(t)-\gamma_2(t))+
\bigl(L_{a}^1(t)-L_{a}^2(t)\bigr)\cdot(\dot\gamma_1(t)-\dot\gamma_2(t))
\Big]
\dd\boldsymbol\eta\dd t\\
-
\int_{\Gamma_{\operatorname{Lip},A}^2}
\bigl(G_x^1-G_x^2\bigr)
\cdot(\gamma_1(T)-\gamma_2(T))
\dd\boldsymbol\eta,
\label{eq:sum_first_variations_displacement}
\end{multline}
where the velocities are evaluated using a jointly Borel
representative of $(t,\gamma)\mapsto\dot\gamma(t)$. To construct
this representative, fix a sequence $h_j\downarrow0$ and take
the pointwise limit of the continuous maps
$$
(t,\gamma)\longmapsto
\frac{\gamma((t+h_j)\wedge T)-\gamma(t)}{h_j}
$$
wherever the limit exists, setting the representative to $0$
elsewhere. Each difference quotient belongs to $A$, since it is an average of admissible velocities, completed by $0$ beyond $T$. Thus the representative takes values in $A$. For each admissible trajectory $\gamma$, this
representative agrees with $\dot\gamma(t)$ for a.e.\ $t$.
The running integrand is thus Borel and bounded, so Fubini's
theorem justifies the order of integration
in~\eqref{eq:sum_first_variations_displacement}.

Using the representative chosen above, we push $\boldsymbol\eta$
forward under the map
$$
(\gamma_1,\gamma_2)
\longmapsto
\bigl((\gamma_1(t),\dot\gamma_1(t)),
      (\gamma_2(t),\dot\gamma_2(t))\bigr).
$$
For a.e.\ $t$, the resulting measure is a transport plan between
two probability measures on $E$. Their state
marginals are $m_1(t)$ and $m_2(t)$, respectively, since the
marginals of $\boldsymbol\eta$ are $\xi^1$ and $\xi^2$.
Thus~\eqref{eq:strong_lagrangian_displacement_monotonicity} applies
to the inner integral in~\eqref{eq:sum_first_variations_displacement}
for a.e.\ $t\in (0,T)$. Similarly,
$(e_T,e_T)_{\#}\boldsymbol\eta\in\C(m_1(T),m_2(T))$, so
\eqref{eq:terminal_displacement_monotonicity} applies to the terminal
term. We obtain
$$
0\leq
-c_{\ell}\int_0^T
\int_{\Gamma_{\operatorname{Lip},A}^2}
|\dot\gamma_1(t)-\dot\gamma_2(t)|^2
\dd\boldsymbol\eta\dd t
\leq0.
$$
It follows that, for $\boldsymbol\eta$-a.e.\ $(\gamma_1,\gamma_2)$,
$\dot\gamma_1=\dot\gamma_2$ a.e.\ on $[0,T]$. Together with
\eqref{eq:coupled_same_initial_position}, this gives
$\gamma_1=\gamma_2$ on $[0,T]$ for $\boldsymbol\eta$-a.e.\ pair.
Hence $\boldsymbol\eta$ is concentrated on the diagonal of
$\Gamma_{\operatorname{Lip},A}^2$, and its marginals coincide, i.e. $\xi^1=\xi^2$.
\end{proof}

The condition on the running cost has a simpler sufficient form in the
separable case considered in~\eqref{eq:ell_separable}.

\begin{corollary}
Assume \textbf{(H)} and~\eqref{eq:ell_separable}, and suppose that $\Omega$ is
convex. Assume that $\ell_0$, $f$, and $g$ satisfy the $C^1$ extension and joint continuity assumptions of Theorem~\ref{prop:uniqueness}{\rm(iii)}.
Suppose also that, for some $c_{\ell}>0$ and every $t\in[0,T]$,
$$
\overline{\Omega}\times A\ni (x,a)\mapsto
\ell_0(t,x,a)-\frac{c_{\ell}}{2}|a|^2\in\RR
$$
is convex. If $f(t,\cdot,\cdot)$ is displacement monotone for every $t\in[0,T]$ and $g$ is displacement monotone, then
there exists a unique constrained mean field game equilibrium with initial
distribution $m_0\in\P(\ov\Omega)$.
\label{coro:uniqueness_separable_displacement_monotonicity}
\end{corollary}

\begin{proof}
The convexity of
$(x,a)\mapsto\ell_0(t,x,a)-c_{\ell}|a|^2/2$ implies
\begin{multline}
\bigl(D_x\ell_0(t,x_1,a_1)-D_x\ell_0(t,x_2,a_2)\bigr)
\cdot(x_1-x_2)
\\
+\bigl(D_{a}\ell_0(t,x_1,a_1)-D_{a}\ell_0(t,x_2,a_2)\bigr)
\cdot(a_1-a_2)
\geq c_{\ell}|a_1-a_2|^2.
\end{multline}
Let $\nu_1,\nu_2\in\P(E)$, set
$\mu_i=(\mathrm p_x)_{\#}\nu_i$, and let
$\boldsymbol\pi\in\C(\nu_1,\nu_2)$. After integrating this inequality with
respect to $\boldsymbol\pi$, let $\pi_x$ denote the image of
$\boldsymbol\pi$ under the map $((x_1,a_1),(x_2,a_2))\longmapsto(x_1,x_2)$. Then $\pi_x\in\C(\mu_1,\mu_2)$. Using the displacement monotonicity of
$f(t,\cdot,\cdot)$ with the plan $\pi_x$ gives
\eqref{eq:strong_lagrangian_displacement_monotonicity}. The conclusion follows
from Theorems~\ref{th:exitence_of_eq} and~\ref{th:uniqueness_displacement_monotonicity}.
\end{proof}

\begin{remark}
[Comparison with the approach of M\'esz\'aros and Mou~\cite{MeszarosMou2024}]
Conditions~\eqref{eq:strong_lagrangian_displacement_monotonicity}
and~\eqref{eq:terminal_displacement_monotonicity} are the counterparts,
on the admissible sets, of the phase-space and terminal displacement
monotonicity conditions in~\cite[(H7)--(H8) and Remark~2.2]{MeszarosMou2024},
written in terms of transport plans. For the running cost, we impose in
addition a quadratic lower bound in the velocity difference.

In~\cite[Section~4]{MeszarosMou2024}, uniqueness is proved by comparing
the forward--backward systems associated with two MFG solutions on
$\RR^d$. Their results allow for possibly degenerate idiosyncratic noise
and include quantitative stability estimates with respect to the
initial distribution. In our deterministic setting, we compare two
optimal trajectories with the same initial point by taking one-sided
first variations along the segment joining them, with the respective
marginal flows held fixed. The convexity of $\ov\Omega$ and $A$ ensures
that the interpolated trajectories remain admissible even when the state
or velocity constraint is active. This direct Lagrangian argument yields
uniqueness of the equilibrium law on trajectories without using
differentiability of the value function or a state-constrained adjoint
equation.
\label{rem:comparison_approach_Meszaros_Mou}
\end{remark}

\subsection{Multiple discrete equilibria}\label{app:multiple}
We prove here the multiplicity result stated in Subsection~\ref{ssec:displacement}. Recall that $\Omega=(-1,1)$, $A=[-1,1]$, $T=1$, $m_0=\delta_0$, $\ell(t,x,a,\mu)=\frac12a^2$, $g(x,\mu)=-\lambda x+\frac\kappa2|x-\langle\mu\rangle|^2$, with $\lambda=\frac12$ and $\kappa=1$, and that
\[
\Delta t_n=\frac1n,\quad q_n=\frac1{2n+1},\quad h_n=q_n\Delta t_n,\quad X_n=h_n\mathbb{Z}\cap[-1,1],\quad \varepsilon_n=\frac{h_n^2}{n^2},\quad M^n_0=\delta_0 .
\]

\begin{proposition}\label{prop:multiple}
For every $n\ge6$, Problem~\ref{problem 4.1} has at least $n+1$ solutions.
\end{proposition}

\begin{proof}
\emph{Step 1: the best response as a Gibbs measure.} Let $M\in\mathcal{M}_n$ and $c:=\langle M_n\rangle$. The running cost does not depend on $M$, and $\mathcal{V}^M_n=g(\cdot,M_n)$. By \eqref{eq:4.2}--\eqref{eq:4.2-softmax},
\[
p^M_k(x,y)=\exp\Big(-\frac1{\varepsilon_n}\Big[\Delta t_n\frac12\Big(\frac{y-x}{\Delta t_n}\Big)^2+\mathcal{V}^M_{k+1}(y)-\mathcal{V}^M_k(x)\Big]\Big),\qquad y\in \SS^n(x).
\]
For a discrete path $\gamma=(\gamma_0,\dots,\gamma_n)\in\Gamma^n_{0,0}$, set $a_k:=(\gamma_{k+1}-\gamma_k)/\Delta t_n$. The product of the transition probabilities along $\gamma$ telescopes, so that $\prod_kp^M_k(\gamma_k,\gamma_{k+1})=P_c(\gamma)$, where
\[
P_c(\gamma):=\frac{e^{-J_c(\gamma)/\varepsilon_n}}{\sum_{\eta\in\Gamma^n_{0,0}}e^{-J_c(\eta)/\varepsilon_n}},\qquad J_c(\gamma):=\sum_{k=0}^{n-1}\Delta t_n\frac12a_k^2-\lambda\gamma_n+\frac\kappa2(\gamma_n-c)^2 .
\]
By \eqref{eq:4-best-response}, $\operatorname{br}_n(M)_k$ is the law of $\gamma_k$ under $P_c$. Thus, with the notation of Subsection~\ref{ssec:displacement}, $\Psi(c)=\sum_\gamma\gamma_nP_c(\gamma)$, and, by Proposition~\ref{prop:fixed-point-equivalence}, Problem~\ref{problem 4.1} has as many solutions as $\Psi$ has fixed points. The function $\Psi$ is continuous.

\emph{Step 2: the band.} Every discrete velocity is of the form $a=jq_n$, with $j\in\mathbb{Z}$ and $|j|\le2n+1$, so that every node has at most $d_n:=4n+3$ successors. Since $\lambda=(n+\frac12)q_n$, we write $a=\lambda+q_nw$, with $w=j-n-\frac12\in\mathbb{Z}+\frac12$, and $\frac12a^2-\lambda a=-\frac{\lambda^2}{2}+\frac{q_n^2}{2}w^2$. Since $\gamma_n=\sum_k\Delta t_na_k$ and $n\Delta t_n=1$,
\begin{equation}\label{eq:band-cost}
J_c(\gamma)=C_n+\frac{q_n^2\Delta t_n}{2}\sum_{k=0}^{n-1}\Big(w_k^2-\frac14\Big)+\frac\kappa2(\gamma_n-c)^2,\qquad C_n:=-\frac{\lambda^2}{2}+\frac{q_n^2}{8}.
\end{equation}
We have $w^2=\frac14$ if $a\in\{nq_n,(n+1)q_n\}$, and $w^2-\frac14\ge2$ otherwise. We call band paths the paths whose velocities belong to $\{nq_n,(n+1)q_n\}$. A band path with $k$ steps of velocity $(n+1)q_n$ ends at $y_k=h_n(n^2+k)=\frac12-\frac{q_n}2+kh_n$, and there are $\binom nk$ such paths. By \eqref{eq:band-cost}, since $q_n^2\Delta t_n=nh_n^2$, a path with $m\ge1$ steps outside the band satisfies $J_c(\gamma)\ge C_n+mnh_n^2$. Recall also that $h_n^2/\varepsilon_n=n^2$.

\emph{Step 3: $\Psi$ maps $I_k:=[y_k-\frac{h_n}4,y_k+\frac{h_n}4]$ into itself.} Let $k\in\{0,\dots,n\}$, $c\in I_k$, and let $Z_k$ be the total weight $\sum e^{-J_c(\gamma)/\varepsilon_n}$ of the band paths ending at $y_k$. Since $|y_k-c|\le h_n/4$, we have $Z_k\ge e^{-(C_n+\kappa h_n^2/32)/\varepsilon_n}$.

Let $j\neq k$ and $r:=|j-k|$. Writing $c=y_k+s$, with $|s|\le h_n/4$, we get $(y_j-c)^2-(y_k-c)^2=r^2h_n^2-2(j-k)h_ns\ge h_n^2r(r-\frac12)\ge\frac r2h_n^2$. Moreover, $\binom nj/\binom nk\le n^r$, since the ratio of two consecutive binomial coefficients is at most $n$. Hence the total weight of the band paths ending at $y_j$ is at most $Z_k\alpha_n^r$, with $\alpha_n:=ne^{-\kappa n^2/4}$, and the total weight of the band paths which do not end at $y_k$ is at most $2Z_k\alpha_n/(1-\alpha_n)$.

There are at most $\binom nmd_n^m2^n$ paths with $m\ge1$ steps outside the band, and, by Step~2, each of them has weight at most $e^{-C_n/\varepsilon_n}e^{-mn^3}$. Comparing with the lower bound of $Z_k$ and summing over $m$, their total weight is at most $Z_k\beta_n$, with $\beta_n:=2^ne^{\kappa n^2/32}[(1+d_ne^{-n^3})^n-1]$.

Since the total weight is at least $Z_k$, we obtain $P_c(\gamma_n\neq y_k)\le\zeta_n:=2\alpha_n/(1-\alpha_n)+\beta_n$ and, since $|\gamma_n-y_k|\le2$, $|\Psi(c)-y_k|\le2\zeta_n$. It remains to check that $2\zeta_n\le h_n/4$, i.e.\ $8n(2n+1)\zeta_n\le1$, for $n\ge6$. The sequence $\alpha_n$ is decreasing for $n\ge2$, and $\alpha_6=6e^{-9}<7.5\cdot10^{-4}$, so that $2\alpha_n/(1-\alpha_n)\le2.002\,\alpha_n$. The function $n\mapsto16.016\,n^2(2n+1)e^{-n^2/4}$ is decreasing for $n\ge3$ and its value at $n=6$ is smaller than $0.926$. Finally, since $(1+x)^n-1\le2nx$ for $nx\le1$, we have $\beta_n\le2^{n+1}n(4n+3)e^{n^2/32-n^3}$, and $8n(2n+1)\beta_n<10^{-80}$ for $n\ge6$. Hence $8n(2n+1)\zeta_n<0.93$.

\emph{Step 4: conclusion.} By Step~3 and the intermediate value theorem, $\Psi$ has a fixed point $c_k\in I_k$ for every $k=0,\dots,n$. The intervals $I_0,\dots,I_n$ are disjoint, since their centers are at distance $h_n$ and their length is $h_n/2$. By Step~1, Problem~\ref{problem 4.1} has at least $n+1$ solutions.
\end{proof}

By the estimates for the band and non-band paths in Step~3, in every solution whose terminal mean belongs to $I_k$, in particular in the one associated with $c_k$, at least a fraction $1-\zeta_n$ of the agents follows band paths and ends at $y_k$. Since $|\gamma_n-\frac12|\le2$, its terminal distribution $M_n$ satisfies $\dd_1(M_n,\delta_{1/2})\le|y_k-\frac12|+2\zeta_n\le\frac{q_n}{2}+2\zeta_n$. The bound $n\ge6$ comes from the proof and is not sharp.

\section*{Acknowledgments}
The first author was partially supported by MATH AmSud 23-MATH-17 project (VIPS), PICT-2021-I-INVI00834 (ANPCyT), and 80020240200045UR (FCEIA, UNR). The third author was partially supported by l'Agence
Nationale de la Recherche (ANR), project ANR-22-CE40-0010, by KAUST through the subaward agreement ORA-2021-CRG10-4674.6, and by Minist\`ere de l'Europe et des Affaires \'etrang\`eres (MEAE), project MATH AmSud 23-MATH-17.

\bibliographystyle{abbrv}
\bibliography{bib_MFG}

\end{document}